\documentclass[11pt,a4paper]{amsart}
\usepackage[T1]{fontenc}
\usepackage{lmodern}
\usepackage[utf8]{inputenc}
\usepackage{amsmath,amssymb,amsthm}
\usepackage[colorlinks=true,linkcolor=blue,citecolor=blue,urlcolor=blue]{hyperref}
\usepackage{tikz}
\usetikzlibrary{calc}
\newcommand{\C}{\mathbb C}
\newcommand{\R}{\mathbb R}
\newcommand{\Z}{\mathbb Z}
\newcommand{\cA}{\mathcal A}
\newcommand{\cF}{\mathcal F}
\DeclareMathOperator{\cone}{cone}
\DeclareMathOperator{\conv}{conv}
\DeclareMathOperator{\supp}{supp}
\newtheorem{theorem}{Theorem}[section]
\newtheorem{lemma}[theorem]{Lemma}
\newtheorem{proposition}[theorem]{Proposition}
\newtheorem{corollary}[theorem]{Corollary}

\newtheorem*{theoremA}{Theorem A}
\newtheorem*{theoremB}{Theorem B}
\newtheorem*{theoremC}{Theorem C}
\theoremstyle{definition}

\theoremstyle{remark}
\newtheorem{remark}[theorem]{Remark}
\newtheorem{example}[theorem]{Example}
\newtheorem{question}[theorem]{Question}

\title[Siegel flows, Milnor fibres and LVM manifolds]{Milnor fibres of Siegel flows: complex vanishing spines and LVM compactifications}
\author{Jos\'e Seade}
\address{Instituto de Matem\'aticas, Universidad Nacional Aut\'onoma de
M\'exico, Unidad Cuernavaca, Apartado Postal 273, Administraci\'on de
Correos No.~3, C.P.~62251 Cuernavaca, Morelos, M\'exico}
\email{jseade@im.unam.mx}
\subjclass[2020]{Primary 32S55, 32M25, 32J18; Secondary 32Q55, 37F75,
57S12, 55P15, 57R45, 14M25}
\keywords{Milnor fibration, mixed singularities, holomorphic foliations,
Siegel domain, vanishing polyhedron, non-K\"ahler manifolds, LVM manifolds, Loeb--Nicolau
manifolds, moment-angle complexes}
\date{December 30, 2026}

\begin{document}
\begin{abstract}
A generic linear holomorphic flow on $\C^n$ in the Siegel domain has two
kinds of leaves: the Siegel leaves, which have a point closest to the origin, and
the Poincar\'e leaves, which accumulate at it. The Siegel leaves form
a dense open set, and the space of these leaves, modulo dilations, is a
compact complex manifold, in general not K\"ahler, of the family known as
LVM manifolds. We show that the Poincar\'e leaves
also have a geometric meaning, and that singularity theory assembles both
kinds. The map $\Phi(z)=\langle X(z),z\rangle$, which measures the tangency
of the flow of $X$ with the spheres, is a real analytic singularity. Its
discriminant is a finite union of rays, and it has a Milnor fibration over
each of the sectors they bound; hence there are several Milnor fibres, in
general of different topological types. Each of them is transverse to the
leaves and meets each leaf at most once; it is thus a complex manifold, which
parametrizes a family of leaves. In every sector its Siegel leaves form a
biholomorphic copy of the punctured special fibre. Its Poincar\'e leaves,
which depend on the sector, form a compact complex analytic subset, a
union of manifolds diffeomorphic to products of two odd-dimensional
spheres, which is a deformation retract of the fibre and collapses to the
origin with the parameter. This determines the homotopy type of each
fibre: a bouquet of spheres, possibly of different dimensions, or a
product of two spheres. Adding the LVM manifold of the flow as a divisor at
infinity compactifies each fibre to an LVM manifold, and crossing a ray of
the discriminant is a holomorphic surgery between these compactifications.
The compact analytic subsets persist under non-linear perturbations of the
flow, linearizable or not.
\end{abstract}
\maketitle

\section{Introduction}

Let $X=\sum_{j=1}^n\lambda_jz_j\partial_{z_j}$ be a diagonal linear vector
field on $\C^n$, $n\geq3$, such that $0$ is an interior point of
$\conv(\lambda_1,\ldots,\lambda_n)$ and lies on no segment
$[\lambda_i,\lambda_j]$. The leaves of the foliation $\cF_X$ by the
complex orbits of its flow are of two kinds. On a \emph{Siegel leaf} the
distance to $0\in\C^n$ attains its minimum, at a single point \cite{CKP}; a
\emph{Poincar\'e leaf} accumulates at the origin. The Siegel leaves form a
dense open set, and the space of these leaves, modulo the complex
dilations, is a compact complex manifold $N_\Lambda$, which is not
symplectic for $n\geq4$. This is the construction of L\'opez de Medrano and
Verjovsky \cite{LdMV}, extended by Meersseman \cite{Meersseman}; the
resulting LVM manifolds are a basic source of compact non-K\"ahler
manifolds, linked to convex polytopes and to toric topology \cite{BM,BP}.
The Poincar\'e leaves play no role in it: together with the origin they fill a finite
union of coordinate subspaces, which is removed from the start. This paper
is about what they contribute.

The answer comes from the map
\[
 \Phi:\C^n\to\C,\qquad
 \Phi(z)=\langle X(z),z\rangle=\sum_{j=1}^n\lambda_j|z_j|^2 ,
\]
which vanishes at the origin and at the points where the leaves are tangent
to the spheres centred at it. Write $V_t=\Phi^{-1}(t)$ and
$V_0^*=V_0\setminus\{0\}$. The points of $V_0^*$ are the points of minimal
distance of the Siegel leaves, so $V_0^*$ is the space of these leaves. The
other fibres of $\Phi$ see the Poincar\'e leaves too. The discriminant
$\Delta$ of $\Phi$ is the union of the rays $\R_{\geq0}\lambda_j$. It
divides the plane into finitely many \emph{sectors}, the components of
$\C\setminus\Delta$, and $\Phi$ has a Milnor fibration over each of them
\cite{CMMS}. We show that for $t$ in a sector $C$ the fibre $V_t$ meets
exactly once every Siegel leaf and every Poincar\'e leaf whose nonzero
coordinates have eigenvalues spanning a cone that contains $C$, and meets
no other leaf. Moreover $V_t$, which is a smooth manifold because $t$ is a
regular value, is transverse to $\cF_X$, so the transverse holomorphic
structure of the foliation makes it a complex manifold \cite{Haefliger}.
The space of the leaves which meet $V_t$ is therefore Hausdorff, which is
not the case for spaces of leaves in general, and it is biholomorphic to
$V_t$. This gives a decomposition
\begin{equation}\label{eq:splitting}
 V_t\;=\;\underbrace{(V_t\setminus\Sigma_C)}_{\text{Siegel leaves}}
 \ \sqcup\ \underbrace{\Sigma_C}_{\text{Poincar\'e leaves}},
 \qquad V_t\setminus\Sigma_C\,\cong\,V_0^*\ \text{ holomorphically}.
\end{equation}
The first part is the same for all sectors. The second one, the
\emph{spine}, depends on the sector: it is a compact complex analytic
subset, a deformation retract of $V_t$, and it shrinks to the origin as
$t\to0$. The Siegel leaves carry what survives in the special fibre, and
the Poincar\'e leaves what vanishes.

The simplest case is already instructive. For $n=3$ there are three
sectors. In each of them $V_t$ is a line bundle over an elliptic curve
$\Sigma_C$, and adding a second elliptic curve $N_\Lambda$ at infinity
compactifies it to a Hopf surface; removing both curves leaves $V_0^*$. We
thus obtain three Hopf surfaces, all of them compactifications of the same
line bundle over $N_\Lambda$, each by a different elliptic curve in the
place of the origin of $V_0$ (Example~\ref{ex:n3}).

From the point of view of singularity theory, \eqref{eq:splitting} is a
statement about vanishing cycles. The Milnor fibre of a holomorphic
function with an isolated critical point has the homotopy type of a
bouquet of spheres of middle dimension \cite{Milnor}, and it collapses onto
the special fibre, carrying a polyhedron of half dimension to the singular
point \cite{Le,Le-Menegon}. For real analytic maps much less is known about
the fibres. Here they are complex manifolds, the vanishing polyhedron is
replaced by a complex analytic set, and the collapse is holomorphic off it.
From the point of view of complex geometry, \eqref{eq:splitting} presents a
family of compact non-K\"ahler manifolds as compactifications of one fixed
line bundle by unions of simpler manifolds. As in the variation of
symplectic and algebraic quotients \cite{GuilleminSternberg,Thaddeus}, they
change by surgery when the parameter crosses a wall; here the walls are the
rays of the discriminant.

To state the results, let $F_t=V_t\cap\overline B_\varepsilon$, with $|t|$
small, be the compact Milnor fibre and $K=V_0\cap S_\varepsilon$ the link,
so that $N_\Lambda=K/S^1$ for the diagonal circle action. We denote by
$J_X$ the complex structure on $V_t$ and $V_0^*$ given, as above, by the
transverse holomorphic structure of $\cF_X$.

\begin{theoremA}
Let $C$ be a sector of $\C\setminus\Delta$, $t\in C$, and let $U_C$
be the saturation of $\Phi^{-1}(C)$ by $\cF_X$, that is, the union of
the leaves which meet $\Phi^{-1}(C)$.
\begin{enumerate}
\item Every leaf in $U_C$ meets $V_t$ exactly once and transversally,
and $(V_t,J_X)$ is the space of leaves $U_C/\cF_X$. The points representing Poincar\'e leaves
form a compact analytic subset $\Sigma_C$ whose irreducible components
are Loeb--Nicolau manifolds, compact complex manifolds diffeomorphic
to products $S^{2p-1}\times S^{2q-1}$, and $\Sigma_C$ is a strong
deformation retract of $V_t$ and of $F_t$
(Theorems~\ref{thm:leaf-space}, \ref{thm:cycles}
and~\ref{thm:retraction}).
\item The map $c_t:V_t\to V_0$ which sends each point on a Siegel leaf
to the point of minimal distance of that leaf, and $\Sigma_C$ to the
origin, is continuous and proper, and restricts to a biholomorphism
$(V_t\setminus\Sigma_C,J_X)\cong(V_0^*,J_X)$. The spine shrinks to the
origin as $t\to0$, and for $|t|$ small $c_t$ induces a collapsing map
$F_t\to F_0$ which is a diffeomorphism off $\Sigma_C$
(Theorem~\ref{thm:collapse}).
\item The fibre $F_t$ has the homotopy type of a product of two
odd-dimensional spheres or of a bouquet of $2k+1$ spheres, in general
of different dimensions, determined by the circular arrangement of the
weights. Its integral homology is torsion-free, its Euler
characteristic is zero, and its Betti numbers determine its homotopy
type (Theorem~\ref{thm:bouquet} and
Corollary~\ref{cor:homotopy-classification}).
\end{enumerate}
\end{theoremA}

The mechanism is leafwise Morse theory, an idea that goes back to Thom
\cite{Thom} and is developed in \cite{Book}: $V_t$ is the critical locus of
the squared norm on the leaves, tilted by a harmonic function which moves
the minima of the Siegel leaves and creates minima on the Poincar\'e
leaves of $\Sigma_C$ (Remark~\ref{rem:tilted}). The combinatorial datum in part (3), the
\emph{staircase} of the sector, determines together with $n$ the
diffeomorphism type of $F_t$ (Corollary~\ref{cor:staircase-diffeo}). For
$n$ large with respect to the staircase the Betti numbers suffice, and
different staircases can give diffeomorphic fibres
(Proposition~\ref{prop:stable-range}, Example~\ref{ex:two-staircases}).
This complements the classification of intersections of quadrics and their
halves by L\'opez de Medrano \cite{LdMbook}. The fibre is K\"ahler exactly
when its spine $\Sigma_C$ is an elliptic curve
(Corollary~\ref{cor:kahler}).

\begin{theoremB}
For each sector $C$ there is a compact complex manifold
$N_C=V_t\sqcup N_\Lambda$, the LVM manifold of the configuration
$(\lambda_1-a,\ldots,\lambda_n-a,-a)$ for sufficiently small $a\in C$,
which contains $(V_t,J_X)$ as an
open dense subset and $N_\Lambda$ as a hypersurface. Topologically it
is obtained by gluing $F_t$ to a disc bundle over $N_\Lambda$ along
$K$. The normal bundle $\mathcal L_\Lambda$ of $N_\Lambda$ is the same
for all sectors, and $N_C\setminus\Sigma_C\cong
\operatorname{Tot}(\mathcal L_\Lambda)$ holomorphically
(Theorems~\ref{thm:closure} and~\ref{thm:common-open},
Proposition~\ref{prop:gluing}).
\end{theoremB}

The compactification adds one coordinate to the flow, with an eigenvalue
which turns the Poincar\'e leaves of $\Sigma_C$ into Siegel leaves
(Remark~\ref{rem:augmented}). In intrinsic terms, Theorem~B is a structure
theorem for LV manifolds: if a point of the configuration lies in the
interior of the convex hull of the others, on no segment joining two of
them, and in the closure of the chamber of the origin, then the manifold is
the union of a line bundle over a smaller LV manifold and finitely many
Loeb--Nicolau manifolds (Corollary~\ref{cor:LV-structure}). The irreducible
compact analytic subsets of $V_t$ of positive dimension not contained in
the spine are elliptic curves, which exist only under an arithmetic condition on the
eigenvalues (Proposition~\ref{prop:rational-planes}).

When $t$ crosses a ray of $\Delta$, the fibre and its compactification
undergo a holomorphic surgery which replaces one explicit Loeb--Nicolau
manifold by another and leaves the geometry at infinity unchanged
(Theorems~\ref{thm:holomorphic-surgery} and~\ref{thm:wall-surgery}). This
realizes the wall-crossing theory of Bosio and Meersseman \cite{BM} by the
parameter of a Milnor fibration. The singular fibres over the rays, and
the specialization maps to them, have moment-angle models which make the
variation of the homology combinatorial (Theorems~\ref{thm:singular-ma}
and~\ref{thm:specialization}, Corollary~\ref{cor:hom-wall}); compare
\cite{LdM2017,LdMbook}. Transport along the leaves around the origin is
defined exactly on the complement of the spine, where it is the identity.
This answers, in the present setting, a question suggested by Artal
(Theorem~\ref{thm:partial-holonomy}, Corollary~\ref{cor:cyclic-relation}).

The compact analytic subsets are not an artefact of linearity.

\begin{theoremC}
Let $Y=X+O(|z|^2)$ be a holomorphic vector field with linear part $X$,
possibly resonant and non-linearizable, and let $C'$ be a closed
subcone of a sector. For $t\in C'$ small, the fibre $F_t(Y)$ of
$\Phi_Y(z)=\langle Y(z),z\rangle$ is transverse to $\cF_Y$ and
diffeomorphic to $F_t$. It contains compact complex submanifolds, the
traces of invariant manifolds of $Y$ tangent to the coordinate
subspaces of the maximal cycles, whose union is a strong deformation
retract of $F_t(Y)$, and the pair it forms with $F_t(Y)$ is
homeomorphic to $(F_t,\Sigma_C)$ (Proposition~\ref{prop:nonlinear}
and Theorem~\ref{thm:persistence}).
\end{theoremC}

The invariant manifolds come from spectral separation, not from a
linearization (Lemma~\ref{lem:stable-support}). Each discriminant ray
unfolds inside a thin horn, governed by a function on a sphere
(Proposition~\ref{prop:horn}, Theorem~\ref{thm:wall-unfolding}). Whether
the non-linear fibres have complex compactifications, possibly outside the
LVM class, remains open (Question~\ref{q:compact}).

The maps $\langle X(z),z\rangle$ were introduced in
\cite{Seade96,Seade97} to produce real analytic singularities from
holomorphic vector fields. Together with the singularities $f\bar g$
\cite{RSV,Pichon,PS2008}, they were the starting point of what Oka later
developed as the theory of mixed singularities \cite{OkaPolar,OkaND}; see
\cite[Chapters~VI and~VII]{SeadeBook} and \cite[Chapter~10]{Book}. The
guiding idea was that singularities defined via complex geometry should
share the remarkable properties of complex singularities
\cite[Preface]{SeadeBook}. The linear case was then set aside, since the
origin is not an isolated critical value; the fibration theorems of
\cite{CMMS} make it available. It is the case in which that idea works in
full.

\section{Background and setting}\label{sec:setting}

\subsection*{Milnor fibrations with non-isolated critical points}

For a holomorphic germ $f:(\C^n,0)\to(\C,0)$ with an isolated
critical point, Milnor proved that its nearby fibre has the
homotopy type of a bouquet of $(n-1)$-spheres \cite{Milnor}.
For real analytic maps $f:(\R^m,0)\to(\R^2,0)$ there is by now
an extensive theory of Milnor fibrations (see \cite{CMMS} and
references therein). Important developments include the work of
Ruas--Seade--Verjovsky on real singularities \cite{RSV},
Pichon and Pichon--Seade on functions of the form $f\bar g$
\cite{Pichon,PS2008,PS2011,PSerratum}, and Oka on polar weighted
homogeneous and Newton non-degenerate mixed functions
\cite{OkaPolar,OkaND,OkaThom}. The topology of the fibres themselves
is less well understood in the general real analytic setting.
Milnor's original real
fibration theorem assumes that $0$ is an isolated critical point;
examples with non-disc fibres were given by Looijenga and by
Church and Lamotke \cite{Looijenga,ChurchLamotke}. The hypothesis
is restrictive, since generically the critical set $\mathcal C$
is a curve.

A natural generic condition is instead
\[
 \mathcal C\cap f^{-1}(0)=\{0\}
\]
as germs. It holds whenever the complexification of $f$ is
$\mathcal K$-finite, a condition whose failure has infinite
codimension \cite{Wall}. Since $f$ is a submersion along
$V\setminus\{0\}$, where $V=f^{-1}(0)$, Thom's $a_f$ condition
holds along the stratification $\{V\setminus\{0\},\{0\}\}$.
The theorem of Cisneros-Molina, Menegon, Seade and Snoussi
\cite{CMMS} then gives, for $0<\delta\ll\varepsilon$, a smooth
locally trivial fibration
\[
 f:\overline B_\varepsilon\cap f^{-1}(D_\delta\setminus\Delta)
       \longrightarrow D_\delta\setminus\Delta,
\]
where $\Delta=f(\mathcal C)$ is the discriminant and $D_\delta$
is the disc of radius $\delta$. Its fibres may differ from
one component of the base to another.

For the linear Siegel flows considered here, the diagonal quadratic maps
$\Phi(z)=\sum_j\lambda_j|z_j|^2$
of L\'opez de Medrano \cite{LdM2014,LdMbook} provide a
particularly simple family. Their discriminant is the union
of the rays $\R_{\geq0}\lambda_j$, and the above condition
is equivalent to weak hyperbolicity:
$0\notin\conv(\lambda_i,\lambda_j)$ for all $i,j$.
Yet their complexifications are not $\mathcal K$-finite,
since the complex zero fibre has non-isolated singularities
along the loci $x_j^2+y_j^2=0$ with all other pairs zero.
Nor are these maps polar weighted homogeneous of nonzero
polar degree or strongly Newton non-degenerate in Oka's
sense \cite{OkaPolar,OkaND}: each vertex face function $\lambda_j z_j\bar z_j$
has real rank one on the complex torus.

\subsection*{Spectral configuration and notation}

Throughout, $\lambda_1,\ldots,\lambda_n\in\C^*$, $n\ge3$, satisfy the Siegel condition, $0$ lies in the interior of $\conv(\lambda_1,\ldots,\lambda_n)$, and weak hyperbolicity, $0\notin\conv(\lambda_i,\lambda_j)$ for all $i,j$. For $I\subset[n]=\{1,\ldots,n\}$ we write $\lambda_I=\{\lambda_i\}_{i\in I}$, and $\cone^\circ(\lambda_I)$ for the interior in $\C=\R^2$ of the cone of nonnegative combinations of $\lambda_I$. This interior is empty unless $\lambda_I$ spans $\R^2$, and it equals $\C$ when $0$ lies in the interior of $\conv(\lambda_I)$. For $z\in\C^n$, $\supp z=\{j:z_j\ne0\}$.

\begin{figure}[ht]
\centering
\begin{tikzpicture}[scale=1.05, >=stealth]

\coordinate (O)  at (0,0);
\coordinate (L1) at (2,1);
\coordinate (L2) at (1,3);
\coordinate (L3) at (-2,2);
\coordinate (L4) at (-3,-.2);
\coordinate (L5) at (.4,-1);

\begin{scope}
  \clip (-4,-4) rectangle (4.5,4);
  \fill[blue!12]
    (O) -- ($(O)!10!(L1)$)
        -- ($(O)!10!(L3)$) -- cycle;
\end{scope}

\draw[->,gray] (-4,0) -- (4.5,0)
  node[right] {$\operatorname{Re}$};
\draw[->,gray] (0,-2) -- (0,4.2)
  node[above] {$\operatorname{Im}$};

\draw[gray,densely dashed]
  (L1) -- (L2) -- (L3) -- (L4) -- (L5) -- cycle;

\draw[blue!65!black,thick,dashed]
  (O) -- ($(O)!2.2!(L1)$);
\draw[blue!65!black,thick,dashed]
  (O) -- ($(O)!2!(L3)$);

\draw[gray,dotted] (O) -- ($(O)!1.33!(L2)$);
\draw[gray,dotted] (O) -- ($(O)!1.25!(L4)$);
\draw[gray,dotted] (O) -- ($(O)!1.9!(L5)$);

\fill[blue!65!black] (L1) circle (2pt)
  node[below right] {$\lambda_1$};
\fill[blue!65!black] (L2) circle (2pt)
  node[right] {$\lambda_2$};
\fill[blue!65!black] (L3) circle (2pt)
  node[left=3pt] {$\lambda_3$};

\fill (L4) circle (2pt)
  node[below left] {$\lambda_4$};
\fill (L5) circle (2pt)
  node[below right] {$\lambda_5$};

\fill (O) circle (1.5pt)
  node[below left] {$0$};

\node[blue!65!black] at (-1.25,3.2)
  {$\operatorname{cone}^{\circ}(\lambda_I)$};
\coordinate (T) at (2,2);
\fill[red!80!black] (T) circle (2pt)
  node[above right] {$t$};
\end{tikzpicture}
\vspace{-20mm}
\caption{The open cone $\operatorname{cone}^{\circ}(\lambda_I)$
for $I=\{1,2,3\}$ in a configuration of five eigenvalues
satisfying the Siegel condition and weak hyperbolicity.
The dashed polygon is the convex hull of the full configuration.}
\label{fig:open-cone}
\end{figure}
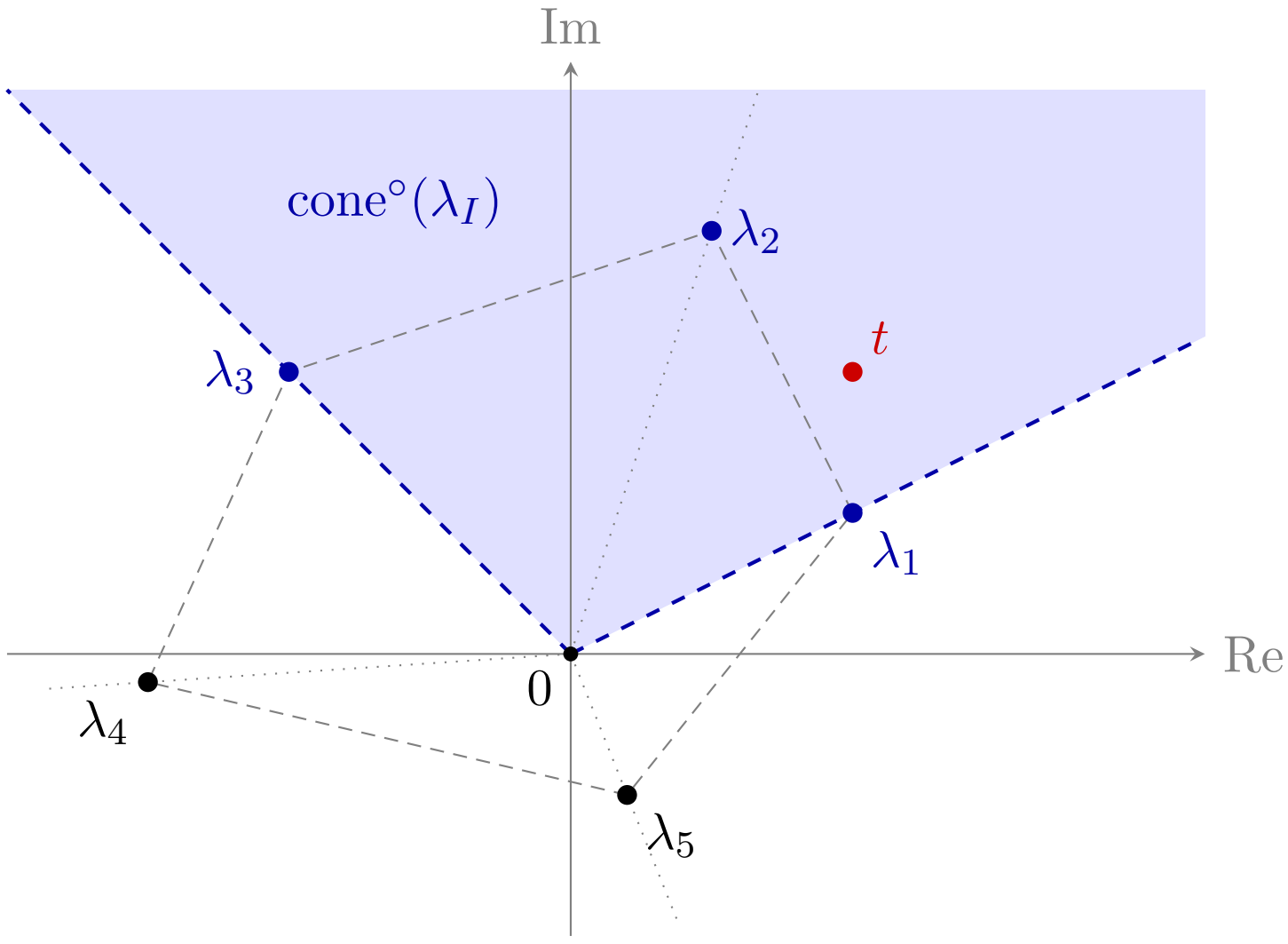

\medskip
For $t\in\C\setminus\Delta$ put
\[
\cA_t=\{I\subset[n]:\ t\in\cone^\circ(\lambda_I)\},\qquad
U_t=\{z\in\C^n:\ \supp z\in\cA_t\}.
\]
\medskip
For instance, for the point $t$ in Figure~\ref{fig:open-cone},
the sets $\{1,2\}$, $\{1,3\}$ and $\{1,2,3\}$
belong to $\mathcal A_t$, whereas $\{2,3\}$ does not.
Thus $(1,1,0,0,0)\in U_t$, while
$(0,1,1,0,0)\notin U_t$.

If $I\in\cA_t$ and $I\subset J$, then $J\in\cA_t$, so $U_t$ is the complement of a finite union of coordinate subspaces; it is open and invariant under $(\C^*)^n$. The boundary rays of every nonempty $\cone^\circ(\lambda_I)$ are among the rays of $\Delta$, so $\cA_t$, and hence $U_t$, depend only on the connected component $C$ of $\C\setminus\Delta$ containing $t$. We write $\cA_C$ and $U_C$. By the Siegel condition $[n]\in\cA_C$, so $(\C^*)^n\subset U_C$.

\medskip
The leaf of $\cF_X$ through $z$ is the orbit $\{e^{\tau\lambda}z:\tau\in\C\}$, where $$e^{\tau\lambda}z=(e^{\tau\lambda_1}z_1,\ldots,e^{\tau\lambda_n}z_n) \,.$$

\begin{figure}[htbp]
\centering
\begin{tikzpicture}[scale=.86,>=stealth]
\begin{scope}
 \fill[teal!12] (0,0) circle (1.6);
 \fill[blue!24] (0,0) -- (26.565:1.6)
    arc (26.565:71.565:1.6) -- cycle;
 \draw[gray!65] (0,0) circle (1.6);
 \draw[->,gray!65] (-1.72,0)--(1.77,0);
 \draw[->,gray!65] (0,-1.72)--(0,1.77);
 \foreach \a in {26.565,71.565}
   \draw[blue!65!black,dashed] (0,0)--(\a:1.6);
 \fill (0,0) circle (1.25pt);
 \fill[blue!75!black] (45:.72) circle (1.65pt) node[right] {$t$};
 \node[blue!65!black] at (50:1.28) {$C$};
 \node[align=center] at (0,-2.08) {\small Siegel leaf};
 \node at (0,-2.48) {\small $L\subset U_C$};
\end{scope}
\begin{scope}[xshift=4.45cm]
 \fill[teal!12] (0,0)--(26.565:1.6) arc (26.565:135:1.6)--cycle;
 \fill[blue!24] (0,0)--(26.565:1.6) arc (26.565:71.565:1.6)--cycle;
 \draw[gray!65] (0,0) circle (1.6);
 \draw[->,gray!65] (-1.72,0)--(1.77,0);
 \draw[->,gray!65] (0,-1.72)--(0,1.77);
 \draw[teal!70!black,densely dotted,thick] (0,0)--(135:1.6);
 \foreach \a in {26.565,71.565}
   \draw[blue!65!black,dashed] (0,0)--(\a:1.6);
 \fill (0,0) circle (1.25pt);
 \fill[blue!75!black] (45:.72) circle (1.65pt) node[right] {$t$};
 \node[blue!65!black] at (50:1.28) {$C$};
 \node[align=center] at (0,-2.08) {\small Poincar\'e leaf};
 \node at (0,-2.48) {\small $L\subset U_C$};
\end{scope}
\begin{scope}[xshift=8.9cm]
 \fill[teal!12] (0,0)--(71.565:1.6) arc (71.565:135:1.6)--cycle;
 \draw[gray!65] (0,0) circle (1.6);
 \draw[->,gray!65] (-1.72,0)--(1.77,0);
 \draw[->,gray!65] (0,-1.72)--(0,1.77);
 \draw[teal!70!black,densely dotted,thick] (0,0)--(135:1.6);
 \foreach \a in {26.565,71.565}
   \draw[blue!65!black,dashed] (0,0)--(\a:1.6);
 \fill (0,0) circle (1.25pt);
 \fill[blue!75!black] (45:.72) circle (1.65pt) node[right] {$t$};
 \node[blue!65!black] at (50:1.28) {$C$};
 \node[align=center] at (0,-2.08) {\small Poincar\'e leaf};
 \node at (0,-2.48) {\small $L\cap U_C=\varnothing$};
\end{scope}
\end{tikzpicture}
\caption{The image of a leaf under $\Phi$ (shaded), for three
possible supports in the configuration of
Figure~\ref{fig:open-cone}: $[n]$, $\{1,3\}$ and $\{2,3\}$,
respectively. The dashed rays bound the sector $C$; the blue
region is the image of $L\cap\Phi^{-1}(C)$. The entire leaf
belongs to $U_C$ as soon as its image contains $C$, whether
or not all its points map into $C$. The circles merely
truncate the unbounded images for the drawing.}
\label{fig:leaf-cones}
\end{figure}
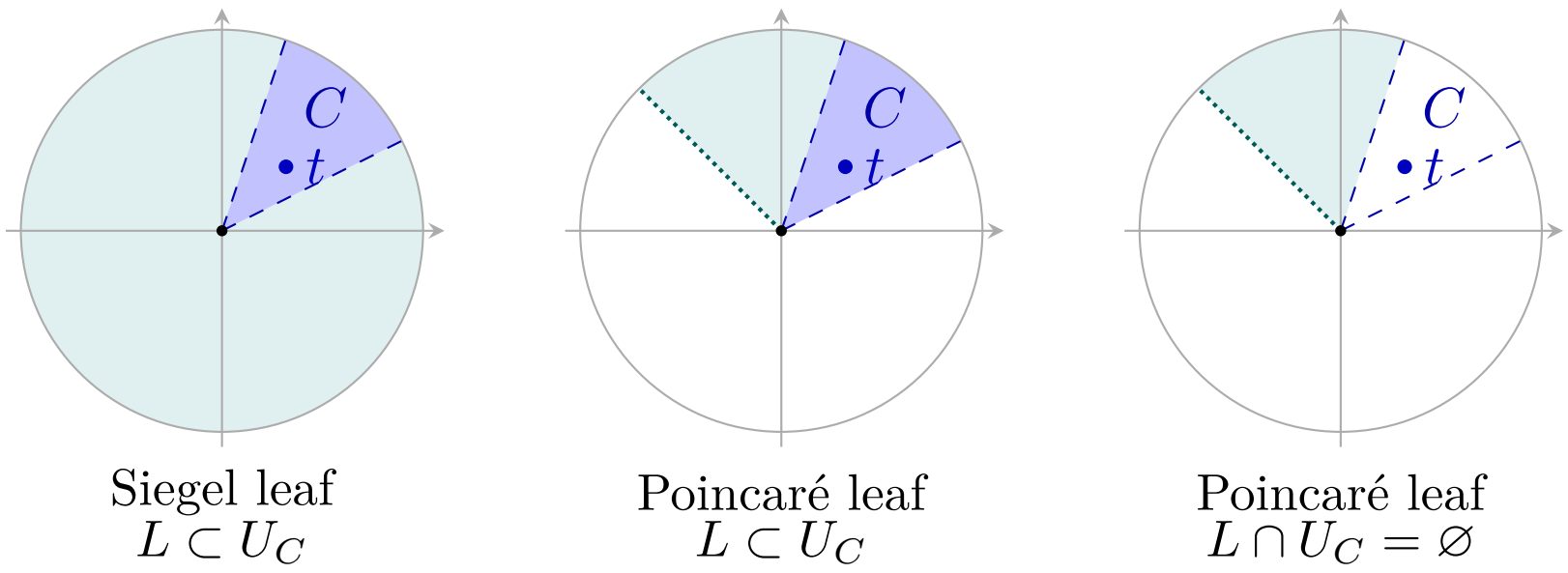

\medskip
Geometrically, $U_C$ should be distinguished from the inverse
image $\Phi^{-1}(C)$. As we prove in Lemma~\ref{lem:convexity},
if $L$ is a leaf with support $I$ and $\lambda_I$ spans $\R^2$,
then the restriction of $\Phi$ to $L$ is a diffeomorphism onto
$\cone^\circ(\lambda_I)$. Therefore a leaf either meets every
regular fibre over $C$ exactly once or misses all of them.
In particular,
\[
 \Phi^{-1}(C)\subsetneq U_C
   =\bigcup_{\tau\in\C}e^{\tau\lambda}\Phi^{-1}(C)
   =\bigcup_{\tau\in\C}e^{\tau\lambda}V_t,
 \qquad t\in C.
\]
Thus $U_C$ is the saturation of $\Phi^{-1}(C)$ (or of any
one fibre $V_t$) by the holomorphic foliation. It contains
all the Siegel leaves, including their points in $V_0^*$,
and precisely those Poincar\'e leaves whose open cones
contain $C$. Its complement is thus the origin together with
precisely those Poincar\'e leaves whose images under $\Phi$
miss $C$. Equivalently,
\[
 \C^n\setminus U_C=\bigcup_{I\notin\cA_C}\C^I,
 \qquad
 I\notin\cA_C\ \Longleftrightarrow\ 
 t\notin\cone(\lambda_I),\quad t\in C.
\]
In particular, the complement is a closed analytic subset,
a finite union of invariant coordinate linear subspaces.
The inclusion is strict since $V_0^*\subset U_C$
but $0\notin C$. Figure~\ref{fig:leaf-cones} depicts the
three possibilities, using the tangency map as a real
coordinate on leaves with two-dimensional cones.

There is also a simple description of $U_C$ in ambient
coordinates. By the planar conic version of Carath\'eodory's
theorem, an admissible support contains an admissible pair:
since $t$ is on no spectral ray, a representation of $t$ by
at most two weights with nonnegative coefficients must use
two independent weights with positive coefficients. Hence
\[
 U_C=\bigcup_{\{i,j\}\in\cA_C}
          \{z\in\C^n:z_i z_j\ne0\},
\]
where the union runs over the two-element members of $\cA_C$.
Thus $U_C$ is a union of elementary coordinate open sets,
rather than an inverse image defined by inequalities on
the values of $\Phi$.

\subsection*{The two Milnor fibrations}
The critical set of $\Phi$ consists of points whose nonzero coordinates have collinear weights. Indeed, 
since
\[
d\Phi_z(v)=2\sum_{j=1}^n
\lambda_j\operatorname{Re}(\overline{z_j}v_j),
\]
we have
\[
\operatorname{Im}(d\Phi_z)
=\operatorname{span}_{\mathbb R}
\{\lambda_j:j\in\operatorname{supp}z\}.
\]
Hence $z$ is a critical point of $\Phi$ if and only if
the weights corresponding to its nonzero coordinates
lie in a common real line through the origin.

By weak hyperbolicity, these weights lie on a single ray, so the critical set meets $V_0$ only at the origin. Thom's $a_\Phi$ condition along $V_0$ follows from submersivity at every nonzero point of $V_0$ and is vacuous along the origin stratum. The discriminant of $\Phi$ is linear in the terminology of \cite{CMMS}, and the map is $d$-regular: for a regular direction $u\in S^1$, the inverse image of $\R_+u$ is a smooth cone without its vertex, so its radial vector is tangent to the cone and transverse to every centered sphere. The transversality property also holds. Indeed, failure of submersivity of $\Phi$ on $S_\varepsilon$ at $z$ implies that the weights indexed by $\supp z$ lie on an affine line. Consequently $\Phi(z)/\varepsilon^2$ lies in a segment joining two weights (possibly a single weight). All such segments are a positive distance from $0$, by weak hyperbolicity. This gives uniform transversality near the zero fibre, including on the sphere. Thus the tube and sphere fibrations of \cite[Section~2]{CMMS} apply. In this homogeneous case their equivalence has an explicit radial realization.

\begin{proposition}\label{prop:page}
Let $u\in S^1$ be a regular direction, and write $t=\rho u$, $\rho>0$. The open fibre of
\[
 \frac{\Phi}{|\Phi|}:S_\varepsilon\setminus\Phi^{-1}(\Delta)
 \longrightarrow S^1\setminus(\Delta\cap S^1)
\]
over $u$ is diffeomorphic to $V_t$. Its closure in $S_\varepsilon$ is a smooth compact manifold with boundary $K$, diffeomorphic to $F_t$ for sufficiently small $\rho$.
\end{proposition}
\begin{proof}
The radial map $z\mapsto\varepsilon z/\|z\|$ from $V_t$ to the open sphere fibre has inverse
\[
 w\longmapsto\sqrt{\rho/|\Phi(w)|}\,w .
\]
It identifies $F_t$ with the part of the sphere fibre on which $|\Phi(w)|\geq\rho$. The closure of the sphere fibre is obtained by adjoining $K=S_\varepsilon\cap\Phi^{-1}(0)$: near $K$ the restriction of $\Phi$ to the sphere is a proper submersion over a small disc, by the transversality argument above. A product trivialization over the closed ray segment from $0$ to $\rho u$ yields a collar of $K$ in the closed fibre. Removing a sufficiently short open collar leaves a diffeomorphic compact manifold with boundary.
\end{proof}

\subsection*{Loeb--Nicolau manifolds and holomorphic surgery}
\label{subsec:LN-surgery}

We recall the diagonal case of the construction of Loeb and
Nicolau \cite{LN}. Consider the action of $\C$ on
$(\C^p\setminus\{0\})\times(\C^q\setminus\{0\})$ given by
\[
 \tau\cdot(x,y)=
 \big((e^{\tau\alpha_i}x_i)_i,(e^{\tau\beta_j}y_j)_j\big).
\]
The two blocks of eigenvalues are required to be contained in
an open half-plane and strictly separated by a ray from the
origin. Equivalently, after a rotation and, if necessary,
interchanging the two blocks, one has
\[
 0<\arg\alpha_i<\arg\beta_j<\pi
 \qquad\text{for all }i,j.
\]
The action is free and proper and its orbit space is a
compact complex manifold of dimension $p+q-1$, diffeomorphic
to $S^{2p-1}\times S^{2q-1}$. Indeed, the product of unit
spheres is a global smooth transversal to the flow.
When the eigenvalues are constant within each block this
recovers the classical Calabi--Eckmann construction
(with the elliptic curve and Hopf cases when one or both
blocks have size one). The term Loeb--Nicolau manifold will
refer here to these diagonal examples.

\begin{figure}[htbp]
\centering
\begin{tikzpicture}[scale=0.95,>=stealth]
\coordinate (O) at (0,0);
\coordinate (A) at (2.9,1.5);
\coordinate (B) at (1.1,2.25);
\coordinate (C) at (-1.95,1.9);
\coordinate (D) at (-2.5,-1.2);
\coordinate (E) at (1.15,-2.15);
\coordinate (F) at (2.85,-1.5);
\coordinate (G) at (1.8,0);
\coordinate (H) at (3.45,0);
\fill[blue!9] (O) -- (3.85,0) -- (3.85,1.99) -- cycle;
\fill[orange!12] (O) -- (3.85,0) -- (3.85,-2.026) -- cycle;
\draw[->,gray] (-3.05,0) -- (4.1,0) node[right] {$\Re$};
\draw[->,gray] (0,-2.75) -- (0,2.75) node[above] {$\Im$};
\foreach \x in {A,B,C}
  {\draw[blue!65!black,densely dotted] (O) -- ($(O)!1.15!(\x)$);
   \fill[blue!65!black] (\x) circle (2.1pt);}
\foreach \x in {D,E,F}
  {\draw[orange!85!black,densely dotted] (O) -- ($(O)!1.13!(\x)$);
   \fill[orange!85!black] (\x) circle (2.1pt);}
\draw[violet,very thick] (O) -- (3.9,0);
\fill[violet] (G) circle (2.4pt);
\fill[violet] (H) circle (2.4pt);
\node[violet,above] at (3.35,0) {$J_0$};
\node[blue!65!black] at (-1.7,2.35) {$J_+$};
\node[orange!85!black] at (-2.25,-1.75) {$J_-$};
\node[blue!65!black] at (3.45,1.12) {$C_+$};
\node[orange!85!black] at (3.45,-1.12) {$C_-$};
\draw[gray!70,dashed] (1.15,-.32) -- (1.15,.32);
\fill[black] (1.15,.32) circle (1.65pt)
  node[above left] {$t_+$};
\fill[black] (1.15,-.32) circle (1.65pt)
  node[below left] {$t_-$};
\fill (O) circle (1.5pt) node[below left] {$0$};
\end{tikzpicture}
\caption{Crossing a discriminant ray. The weights split into
$J_0$ on the ray and $J_+$, $J_-$ on either side.
The adjacent sectors are $C_+$ and $C_-$. The drawing
illustrates a ray carrying two weights.}
\label{fig:LN-wall}
\end{figure}
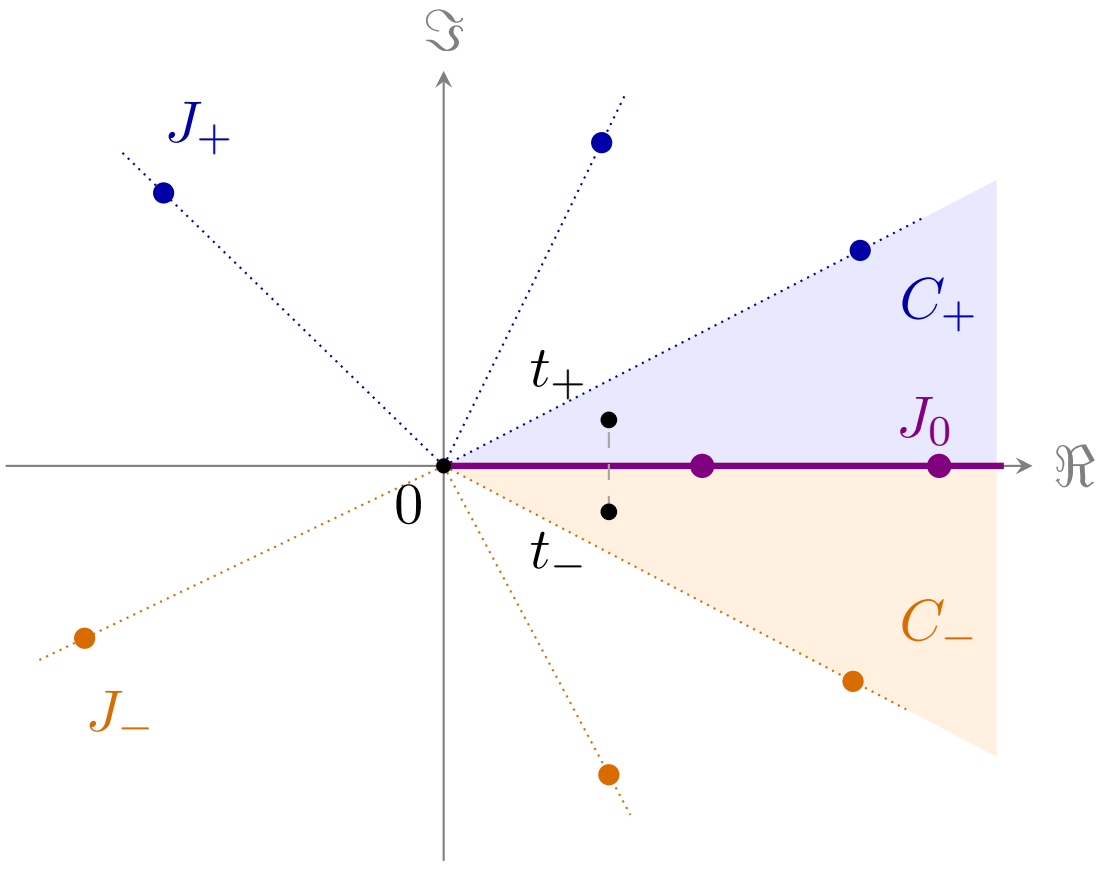

The following model explains the holomorphic surgery that
will occur across a discriminant ray. Rotate the spectral
configuration so that the ray is $\R_+$ and split the indices
into three blocks $J_0,J_+,J_-$, according as the eigenvalues
are on the positive real axis, above it, or below it
(Figure~\ref{fig:LN-wall}). Put
$r=|J_0|$, $p=|J_+|$, $q=|J_-|$, and
\[
 P_0=\C^{J_0}\setminus\{0\},\qquad
 P_\pm=\C^{J_\pm}\setminus\{0\}.
\]
All three blocks are nonempty. Weak hyperbolicity excludes
weights on the negative real axis, so each of the two pairs
of blocks $(J_0,J_-)$ and $(J_0,J_+)$ satisfies the
Loeb--Nicolau spectral condition.

The quotient spaces
\[
 Z_-=(P_0\times P_-)/\C_X,\qquad
 Z_+=(P_0\times P_+)/\C_X
\]
are thus Loeb--Nicolau manifolds, diffeomorphic respectively to
$S^{2r-1}\times S^{2q-1}$ and $S^{2r-1}\times S^{2p-1}$.
There are natural holomorphic vector bundles over them:
\[
 E_-=(P_0\times\C^{J_+}\times P_-)/\C_X,\qquad
 E_+=(P_0\times P_+\times\C^{J_-})/\C_X .
\]
Here the action on each complementary coordinate block is
the corresponding diagonal representation of the flow.
These bundles have ranks $p$ and $q$, and their zero sections
are $Z_-$ and $Z_+$. On removing the zero sections both total
spaces become the same complex manifold,
\[
 E_-\setminus Z_-\cong
 (P_0\times P_+\times P_-)/\C_X
 \cong E_+\setminus Z_+.
\]
Consequently, whenever these bundles occur as neighbourhoods
in two complex manifolds and their punctured neighbourhoods
are identified by a biholomorphism of the complements of the
zero sections, the passage from one manifold to the other is
a holomorphic surgery in the sense of Bosio and Meersseman
\cite[Definition~13.2]{BM}: one replaces the zero section
and its normal-bundle neighbourhood by the other.

In Section~\ref{sec:wall} we prove that precisely this surgery
takes place in the Milnor fibres and in their compactifications
as the parameter crosses the ray (Theorem~\ref{thm:holomorphic-surgery}).
The surgery is induced by the identity on the common flow
domain: the flow is fixed, but the invariant open set whose
leaves are represented in the fibre changes. The common line bundle at infinity is
left unchanged. Since the two vector bundles are smoothly
trivial (their structure group is induced by the contractible
group $\C$), the corresponding smooth surgery exchanges
\[
 S^{2r-1}\times D^{2p}\times S^{2q-1}
 \quad\longleftrightarrow\quad
 S^{2r-1}\times S^{2p-1}\times D^{2q}
\]
along the common boundary. This relative surgery on the
compact Milnor fibres is proved in
Theorem~\ref{thm:wall-surgery}.

\subsection*{LV and LVM manifolds}\label{subsec:LV}

The construction of L\'opez de Medrano and Verjovsky
\cite{LdMV} starts with an admissible configuration
$\Lambda=(\lambda_1,\ldots,\lambda_n)$ in $\C$, that is,
one satisfying the Siegel condition and weak hyperbolicity.
Consider the Siegel domain of the corresponding diagonal flow,
\[
 S_\Lambda=\{z\in\C^n:
          0\in\conv^\circ(\lambda_{\supp z})\}.
\]
This is an invariant open subset of $\C^n$, consisting of
precisely those leaves on which the squared distance to the
origin attains a minimum. The action of $\C\times\C^*$ on
$S_\Lambda$ is given by the flow and the complex dilations:
\[
 (\tau,c)\cdot z=(c e^{\tau\lambda_j}z_j)_{j=1}^n.
\]
It is free and proper, and the quotient
\[
 N_\Lambda=S_\Lambda/(\C\times\C^*)
\]
is a compact complex manifold of dimension $n-2$, called
an LV manifold. Equivalently, it is the space of leaves of
the projectivized flow on the image of $S_\Lambda$ in
$\mathbb{CP}^{n-1}$.

There is a useful geometric realization of this quotient.
Each Siegel leaf meets $V_0^*$ at its unique point of minimum
distance to the origin. Normalizing these points to have
norm one gives the compact smooth intersection of real quadrics
\[
 K_\Lambda=\left\{z\in\C^n:
      \sum_j\lambda_j|z_j|^2=0,\quad
      \sum_j|z_j|^2=1\right\}.
\]
The residual action is the free diagonal circle action, and
\[
 N_\Lambda\cong_{\mathrm{diff}}K_\Lambda/S^1.
\]
The complex structure on this quotient is the one induced
by the holomorphic foliation. In our setting $K_\Lambda$ is
precisely the link $K$ of the special fibre after rescaling
the sphere to radius one. Thus the LV manifold is the quotient
of the space of Siegel leaves by complex dilations.

Meersseman \cite{Meersseman} extended this construction to
diagonal actions of $\C^m$, replacing the eigenvalues by
vectors $\lambda_j\in\C^m$. The admissibility conditions are
$0\in\conv^\circ(\lambda_1,\ldots,\lambda_n)$ and
$0\notin\conv(\lambda_I)$ for every subset $I$ with
$1\leq |I|\leq 2m$. The Siegel domain is defined as above,
now with convex hulls in $\R^{2m}$, and one takes the
quotient by the action of $\C^m\times\C^*$ given by
\[
 (\tau,c)\cdot z=
 \left(c\exp\left(\sum_{k=1}^m\tau_k\lambda_j^{(k)}
                         \right)z_j\right)_{j=1}^n.
\]
The resulting LVM manifold has complex dimension $n-m-1$
and is again diffeomorphic to the quotient by the diagonal
circle of the smooth intersection of real quadrics
$\sum_j\lambda_j|z_j|^2=0$, $\sum_j|z_j|^2=1$.
The case $m=1$ is the original LV construction. Throughout
this article we use the term LVM also for this case; all
compactifications constructed here are in fact LV manifolds.

\subsection*{Moment-angle spaces and coordinate subspace arrangements}
\label{subsec:moment-angle-prelim}

We recall the notions from toric topology needed below, starting
with the geometry of intersections of real quadrics in $\C^n$.
For references we use Buchstaber and Panov \cite{BP,BParr};
see also \cite{BM,LdMbook,Verjovsky} for the relation with
intersections of quadrics and compact complex manifolds.

The torus $T^n=(S^1)^n$ acts on $\C^n$ by independent rotations
of the coordinates. Its orbit map (the moment map, up to a
constant factor) is
\[
 \mu:\C^n\longrightarrow\R^n_{\geq0},\qquad
 z\longmapsto (|z_1|^2,\ldots,|z_n|^2).
\]
Over a point $r$ with all coordinates positive the fibre is a
copy of $T^n$; when $r_i=0$, the $i$th circle collapses to a
point. More precisely, for any subset $Q$ of the closed positive
orthant, its inverse image is the space
\[
 X(Q)=\mu^{-1}(Q)\cong (Q\times T^n)/{\sim},
\]
where $(r,u)\sim(r,v)$ if $u_i=v_i$ for every $i$ with
$r_i>0$. In particular, equations and inequalities linear
in the squared moduli become linear equations and
inequalities on the orbit space. This is the reason why
polyhedra arise in the study of our Milnor fibres and in
the construction of LV manifolds above.

For a nonempty convex polyhedron $Q\subset\R^n_{\geq0}$,
the incidence of its coordinate faces is encoded by
\[
 K(Q)=\{\sigma\subset[n]:Q\cap\{r_i=0\ (i\in\sigma)\}
                                  \ne\varnothing\},
 \qquad [n]=\{1,\ldots,n\}.
\]
This is a simplicial complex: it contains the empty set and,
together with any simplex $\sigma$, contains all its subsets.
We regard $[n]$ as a fixed ground set, allowing indices $i$
for which $\{i\}\notin K(Q)$. These are called
\emph{ghost vertices}. Geometrically they correspond to
coordinates which never vanish on $X(Q)$; the corresponding
circle factors never collapse. More generally, a minimal
nonface of a simplicial complex $\mathcal K$ is a subset
not in $\mathcal K$ all of whose proper subsets are in
$\mathcal K$. For a simple polytope whose nonempty coordinate faces
are precisely its distinct facets, $K(Q)$ on the non-ghost
indices is the boundary complex of the dual polytope. The definition of $K(Q)$
also makes sense for nonsimple polyhedra and redundant
coordinate inequalities.

\medskip
Given any simplicial complex $\mathcal K$ on $[n]$, its
\emph{moment-angle complex} is the following subspace of
the product of $n$ closed unit discs:
\[
 \mathcal Z_{\mathcal K}=(D^2,S^1)^{\mathcal K}
 =\bigcup_{\sigma\in\mathcal K}
     (D^2)^\sigma\times(S^1)^{[n]\setminus\sigma}.
\]
The superscripts indicate the coordinate factors. Thus a point
belongs to $\mathcal Z_{\mathcal K}$ precisely when the indices
of its coordinates lying in the open disc form a simplex
of $\mathcal K$. This construction is a particular instance
of a \emph{polyhedral product}: one may replace $(D^2,S^1)$
by any pair of spaces $(Y,A)$. The orbit space of
$\mathcal Z_{\mathcal K}$ under $T^n$, in squared moduli, is
the cubical complex
\[
 B_{\mathcal K}=\bigcup_{\sigma\in\mathcal K}
       [0,1]^\sigma\times\{1\}^{[n]\setminus\sigma},
 \qquad \mathcal Z_{\mathcal K}=\mu^{-1}(B_{\mathcal K}).
\]
For a nonempty compact convex $Q$, we shall prove a natural
$T^n$-equivariant homotopy equivalence
$X(Q)\simeq\mathcal Z_{K(Q)}$
(Lemma~\ref{lem:convex-ma}); for the general theory of
moment-angle spaces of polytopes see \cite{AB,BP}.

For example, if $\mathcal K$ is the full simplex on $[n]$,
then $\mathcal Z_{\mathcal K}=(D^2)^n$. If it is the boundary
of that simplex, then $\mathcal Z_{\mathcal K}$ is the
boundary of $(D^2)^n$, hence homeomorphic to $S^{2n-1}$.
A ghost vertex contributes a direct factor $S^1$. In
particular, the complex $\{\varnothing,\{3\}\}$ on $[3]$
gives $T^2\times D^2$. For complexes on disjoint ground sets,
their simplicial join $\mathcal K*\mathcal L$ consists of the
unions $\sigma\cup\tau$ with $\sigma\in\mathcal K$ and
$\tau\in\mathcal L$; the corresponding moment-angle complex
is the product $\mathcal Z_{\mathcal K}\times\mathcal Z_{\mathcal L}$.
For example, the join of the boundaries of simplices on
$p$ and $q$ indices gives $S^{2p-1}\times S^{2q-1}$.

\medskip
A closely related space is the open coordinate-subspace
complement
\[
 U(\mathcal K)=(\C,\C^*)^{\mathcal K}
 =\bigcup_{\sigma\in\mathcal K}
     \C^\sigma\times(\C^*)^{[n]\setminus\sigma}.
\]
Equivalently, it consists of those $z$ for which the set of
zero coordinates belongs to $\mathcal K$, or, in terms of
the minimal nonfaces,
\[
 U(\mathcal K)=\C^n\setminus
     \bigcup_{J\text{ a minimal nonface of }\mathcal K}
                   \{z_i=0\ (i\in J)\}.
\]
Each ghost vertex contributes a direct factor $\C^*$.
A fundamental fact is that $\mathcal Z_{\mathcal K}$ is a
$T^n$-equivariant strong deformation retract of
$U(\mathcal K)$ \cite{BP,BParr}. We give an explicit retraction
in the proof of Theorem~\ref{thm:moment-angle}, where
$U(\mathcal K)$ will be precisely the saturated open set
of leaves meeting a regular Milnor fibre.

\medskip
The usefulness of these constructions for computing homology
comes from Hochster's additive formula \cite{BP}. For
$J\subset[n]$, write
$\mathcal K_J=\{\sigma\in\mathcal K:\sigma\subset J\}$
for the full subcomplex on $J$. With coefficients in a ring
$R$, one has
\[
 \widetilde H_k(\mathcal Z_{\mathcal K};R)
 \cong\bigoplus_{\varnothing\ne J\subset[n]}
          \widetilde H_{k-|J|-1}(\mathcal K_J;R),
\]
Here we use augmented simplicial homology, so that
$\widetilde H_{-1}(\{\varnothing\};R)=R$.
The corresponding formula holds for reduced cohomology.
Thus the homology of the space is obtained from that of
its full subcomplexes; for example, the singleton subcomplex
associated with a ghost vertex contributes a generator in
degree one. The decomposition is natural for inclusions
of complexes on the same ground set. We shall recall the
cellular argument for this naturality when computing the
specialization maps across the discriminant
(Corollary~\ref{cor:hom-wall}).

\section{The Milnor fibre as a leaf space}

\begin{lemma}\label{lem:convexity}
Let $z\in\C^n\setminus\{0\}$, $I=\supp z$, and $t\in\C\setminus\Delta$. The leaf of $\cF_X$ through $z$ meets $V_t$ if and only if $I\in\cA_t$, and in that case it meets $V_t$ in exactly one point.
\end{lemma}

\begin{proof}
If $\lambda_I$ does not span $\R^2$, weak hyperbolicity places all $\lambda_i$, $i\in I$, on a single ray of $\Delta$; then $\Phi$ takes values on that ray along the leaf, so the leaf misses $V_t$, and $I\notin\cA_t$. Assume that $\lambda_I$ spans $\R^2$. Then $\tau\mapsto e^{\tau\lambda}z$ is injective: if $e^{(\tau-\tau')\lambda_i}=1$ for two $\R$-independent $\lambda_i$, then $(\tau-\tau')\lambda_i\in2\pi i\Z$ for both, which forces $\tau=\tau'$.

\medskip
Identify $\C$ with $\R^2$ through the real inner product $\langle a,b\rangle=\operatorname{Re}(a\bar b)$, so that $\operatorname{Re}(\tau\lambda_j)=\langle\tau,\bar\lambda_j\rangle$, and put $c_j=|z_j|^2$. Along the leaf,
\[
f(\tau)=\Phi(e^{\tau\lambda}z)=\sum_{j\in I}\lambda_j\,c_j\,e^{2\langle\tau,\bar\lambda_j\rangle}.
\]
Consider
\[
F(\tau)=\frac12\sum_{j\in I}c_j\,e^{2\langle\tau,\bar\lambda_j\rangle}.
\]
Its gradient, written as a complex number, is $2\partial_{\bar\tau}F=\sum_jc_j\bar\lambda_je^{2\langle\tau,\bar\lambda_j\rangle}=\overline{f(\tau)}$. Its Hessian is $2\sum_jc_je^{2\langle\tau,\bar\lambda_j\rangle}\,\bar\lambda_j\otimes\bar\lambda_j$, which is positive definite because the $\bar\lambda_j$ span $\R^2$. Thus $F$ is a smooth strictly convex function on $\R^2$, essentially smooth since its domain is all of $\R^2$, and by \cite[Theorem~26.5]{Rock} its gradient is a diffeomorphism of $\R^2$ onto the interior of the domain of the conjugate function $F^*(p)=\sup_\tau(\langle p,\tau\rangle-F(\tau))$.

\medskip
This interior is $\cone^\circ(\bar\lambda_I)$. If $p$ is not in the closed cone generated by the $\bar\lambda_j$, there is $u$ with $\langle p,u\rangle>0$ and $\langle\bar\lambda_j,u\rangle\le0$ for all $j$, and $F^*(p)\ge\sup_{s>0}(s\langle p,u\rangle-F(su))=\infty$, since $F$ is bounded on the ray $\R_+u$. If $p$ is in $\cone^\circ(\bar\lambda_I)$, write $p=\sum_ja_j\bar\lambda_j$ with all $a_j>0$; then
\[
\langle p,\tau\rangle-F(\tau)=\sum_j\Bigl(a_js_j-\tfrac12c_je^{2s_j}\Bigr),\qquad s_j=\langle\tau,\bar\lambda_j\rangle,
\]
and each summand is bounded above, so $F^*(p)<\infty$. Hence $f=\overline{\nabla F}$ maps $\C$ diffeomorphically onto $\cone^\circ(\lambda_I)$, and $f^{-1}(t)$ is one point if $t\in\cone^\circ(\lambda_I)$ and empty otherwise.
\end{proof}

\begin{remark}\label{rem:tilted}
In the proof, $2F(\tau)=\|e^{\tau\lambda}z\|^2$ is the squared norm along the leaf $L_z$ of $z$, and the gradient identity reads $\partial_\tau\|e^{\tau\lambda}z\|^2=\Phi(e^{\tau\lambda}z)$. Hence
\[
V_t\cap L_z=\operatorname{Crit}\bigl(\|e^{\tau\lambda}z\|^2-2\operatorname{Re}(t\tau)\bigr),
\]
the critical points, in the leaf coordinate $\tau$, of the squared norm tilted by the harmonic function $2\operatorname{Re}(t\tau)$. For $t=0$ these are the points of minimal distance on the leaves studied by Camacho, Kuiper and Palis \cite{CKP}. The tilt does not change the Hessian. Hence transversality of $V_t$ to $\cF_X$ is the leafwise Morse condition, and strict convexity gives a unique non-degenerate minimum on each leaf whose cone of weights contains $t$ in its interior. On a Siegel leaf, where $0\in\conv^\circ(\lambda_I)$, this cone is $\C$, and the tilt only moves the minimum of Camacho, Kuiper and Palis. On a Poincar\'e leaf, where $\lambda_I$ lies in an open half-plane, the squared norm has no critical point, and the tilt creates one exactly when $t\in\cone^\circ(\lambda_I)$. These are the points of the cycles $Z_I$ of Theorem~\ref{thm:cycles}. With $B(z)=\sum_j\lambda_j^2|z_j|^2$ and $G(z)=\sum_j|\lambda_j|^2|z_j|^2$, the real Jacobian of $\Phi$ along the leaf is $|B|^2-G^2=-\tfrac14\det\operatorname{Hess}$, which is negative.
\end{remark}

\begin{theorem}\label{thm:leaf-space}
Let $C$ be a sector of $\C\setminus\Delta$ and $t\in C$. The map
\[
\C\times V_t\longrightarrow U_C,\qquad(\tau,z)\longmapsto e^{\tau\lambda}z,
\]
is a diffeomorphism. Consequently the flow of $X$ acts freely and properly on $U_C$, the quotient $U_C/\C_X$ is a complex manifold, and the inclusion $V_t\subset U_C$ induces a biholomorphism
\[
(V_t,J_X)\;\cong\;U_C/\C_X .
\]
In particular:
\begin{enumerate}
\item for $t,t'$ in the same sector, $(V_t,J_X)$ and $(V_{t'},J_X)$ are canonically biholomorphic, by transport along the leaves;
\item the complex torus $(\C^*)^n$ acts holomorphically on $(V_t,J_X)$ through the quotient group $G=(\C^*)^n/\exp(\C\lambda)$, which is also the open dense orbit; the compact torus $T^n$ acts effectively, and the action is maximal in the sense of Ishida \cite{Ishida}.
\end{enumerate}
\end{theorem}

\begin{proof}
By Lemma~\ref{lem:convexity} the map is a bijection onto $U_C$. By the proof of that lemma, the restriction of $\Phi$ to each leaf in $U_C$ is a diffeomorphism onto an open cone. Hence $V_t$ is transverse to $\cF_X$, and the map is a local diffeomorphism. The Haefliger charts of $V_t$ are the local leaf space charts of $\cF_X$, which are the charts of the quotient $U_C/\C_X$; this gives the biholomorphism. The flow commutes with $(\C^*)^n$, which preserves $U_C$, so $(\C^*)^n$ acts on the leaf space, and $\exp(\C\lambda)$ acts trivially. Since $\lambda$ spans $\R^2$, $\tau\mapsto e^{\tau\lambda}$ is a proper embedding, and $\exp(\C\lambda)$ is a closed subgroup. The orbit of a point of $(\C^*)^n$ is open and dense. The stabilizer in $T^n$ of a point whose support is a pair $\{i,j\}\in\cA_C$ is the torus on the remaining coordinates, of dimension $n-2$; with $\dim_\R V_t=2n-2$ this gives maximality.
\end{proof}

\begin{remark}
Theorem~\ref{thm:leaf-space} realizes $V_t$ as a non-compact
space of leaves, a quotient by $\C$ alone rather than by
$\C\times\C^*$ as in the LV construction. The compact manifolds
with maximal torus actions are classified in \cite{Ishida}; see also
\cite[Section~4.7]{Verjovsky} for the equivariant compactification viewpoint.
Here the open manifolds arise canonically as Milnor fibres of a
Hermitian tangency map.
\end{remark}

\section{The LVM closure of the Milnor fibre}

Recall that a spectral configuration
$\Gamma=(\gamma_1,\ldots,\gamma_N)$ in $\C$ is
\emph{admissible} if it satisfies the following two conditions:
\[
\begin{array}{ll}
\text{(Siegel)} & 0\in\conv^\circ(\gamma_1,\ldots,\gamma_N),\\
\text{(weak hyperbolicity)} & 0\notin[\gamma_i,\gamma_j]
                      \quad\text{for all }i,j.
\end{array}
\]
Here the indices may coincide, so in particular no weight
vanishes. These are the conditions for the LV construction
recalled in Section~\ref{sec:setting}.

Let $\delta>0$ be smaller than the distance from $0$ to every segment $[\lambda_i,\lambda_j]$; this is possible by weak hyperbolicity. For a sector $C$ and $a\in C$ with $|a|<\delta$ put
\[
\Lambda_a=(\lambda_1-a,\ldots,\lambda_n-a,\,-a)\in\C^{n+1}.
\]
The theorem below shows that $\Lambda_a$ is admissible.
Let $N_{\Lambda_a}$ denote the corresponding LVM manifold:
the quotient of the Siegel domain
\[
S_a=\{(z,w)\in\C^{n+1}:\ 0\in\conv^\circ\{\text{entries of }\Lambda_a\text{ indexed by }\supp(z,w)\}\}
\]
by the action $(\tau,s)\cdot(z,w)=\bigl(s\,e^{\tau(\lambda_j-a)}z_j,\ s\,e^{-\tau a}w\bigr)$ of $\C\times\C^*$.

\begin{theorem}\label{thm:closure}
The configuration $\Lambda_a$ is admissible, and $N_C:=N_{\Lambda_a}$ is a compact complex manifold of dimension $n-1$ which does not depend on $a$. It is the disjoint union
\[
N_C=V_t\ \sqcup\ N_\Lambda ,
\]
where $V_t$, $t\in C$, is an open dense subset with its Haefliger structure $J_X$, and $N_\Lambda$, the LVM manifold of $\Lambda$, is a compact complex hypersurface, the image of $\{w=0\}$.
\end{theorem}

\begin{proof}
The Siegel condition for $\Lambda_a$ reads $a\in\conv^\circ(\lambda_1,\ldots,\lambda_n,0)=\conv^\circ(\Lambda)$, which holds for $a$ small. Weak hyperbolicity reads $a\notin[\lambda_i,\lambda_j]$, which holds by the choice of $\delta$, and $a\notin[0,\lambda_i]$, which holds because $a$ lies on no ray of $\Delta$.

\medskip
Let $(z,w)\in\C^{n+1}$ and $I=\supp z$. If $w\ne0$, the condition $(z,w)\in S_a$ reads $0\in\conv^\circ(\{\lambda_i-a\}_{i\in I}\cup\{-a\})$, that is, $a\in\conv^\circ(\lambda_I\cup\{0\})$. Near $0$, the set $\conv(\lambda_I\cup\{0\})$ coincides with the cone generated by $\lambda_I$, because $0$ is either an interior point of $\conv(\lambda_I)$ or not in it, and never on its boundary, which is a union of segments $[\lambda_i,\lambda_j]$. Hence, after shrinking $\delta$ if necessary, the condition is $a\in\cone^\circ(\lambda_I)$, that is, $I\in\cA_C$. If $w=0$, the condition reads $a\in\conv^\circ(\lambda_I)$, which for $a$ small is $0\in\conv^\circ(\lambda_I)$. Therefore
\[
S_a\cap\{w\ne0\}=U_C\times\C^*,\qquad S_a\cap\{w=0\}=S_\Lambda\times\{0\},
\]
where $S_\Lambda$ is the Siegel domain of $\Lambda$. These sets do not depend on $a$, and for two admissible values $a,a'$ the actions differ by the automorphism $(\tau,s)\mapsto(\tau,se^{\tau(a'-a)})$ of $\C\times\C^*$, so they have the same orbits; this is Bosio's observation \cite[Proposition~1.3]{Bosio}. Hence $N_C$ does not depend on $a$.

\medskip
On $\{w\ne0\}$ every orbit meets $\{w=1\}$, and the elements of $\C\times\C^*$ preserving $w=1$ are those with $s=e^{\tau a}$, acting by $z_j\mapsto e^{\tau\lambda_j}z_j$. Thus the open set $\{w\ne0\}$ of $N_C$ is $U_C/\C_X$, which is $(V_t,J_X)$ by Theorem~\ref{thm:leaf-space}. It is dense because $(\C^*)^{n+1}\subset S_a$ is dense. On $\{w=0\}$ the action is that of the configuration $\Lambda-a$, which gives $N_{\Lambda-a}=N_\Lambda$ by affine invariance \cite{Meersseman}; it is the image of the invariant hypersurface $\{w=0\}$, hence a compact complex hypersurface of $N_C$.
\end{proof}

\begin{proposition}\label{prop:gluing}
For $t$ sufficiently small, $N_C$ is obtained by gluing
the compact Milnor fibre $F_t$ and a tubular disc bundle
of $N_\Lambda$ along their common boundary $K$.
The boundary circle bundle of the normal bundle is, up to
the choice of circle-action convention, the LVM circle
bundle $K\to N_\Lambda$.
\end{proposition}

\begin{proof}
By rescaling the ambient ball, we may use radius one.
Take $a$ sufficiently small in $C$. The LVM construction
realizes $N_C$ as the quotient by the diagonal circle of
\[
 M_a=\{(z,w):\ \Phi(z)=a,\quad \|z\|^2+|w|^2=1\}.
\]
The submanifold $w=0$ is
$K_a=\{\Phi(z)=a,\ \|z\|=1\}$. For small $a$ the
restriction of $\Phi$ to the unit sphere is a submersion
near the inverse image of the segment from $0$ to $a$:
a support whose weights have affine span of dimension at
most one has convex hull at positive distance from $0$,
by weak hyperbolicity. Thus $K_a$ is equivariantly
diffeomorphic to $K=K_0$, by a circle-invariant
trivialization of this proper submersion. Its circle
quotient is $N_\Lambda$.

Near $K_a$, the squared norm on $V_a$ is a submersion,
so a circle-equivariant collar trivializes its levels
$\|z\|^2=1-|w|^2$. Consequently, for small $\eta>0$,
$M_a\cap\{|w|\leq\eta\}$ is equivariantly diffeomorphic
to $K_a\times\overline{D}_\eta$, with the diagonal circle
action. Its quotient is the associated normal disc bundle
of $N_\Lambda$. On the complementary part $|w|\geq\eta$,
each circle orbit has a unique representative with $w$
real and positive. The quotient is therefore diffeomorphic to
\[
 \{z:\Phi(z)=a,\ \|z\|^2\leq1-\eta^2\}.
\]
For $a$ sufficiently small and $\eta$ small this is the
compact Milnor fibre (changing the radius in this range
does not change its diffeomorphism type). The circle
bundle at $|w|=\eta$ is identified with $K_a$, hence with
$K$, as claimed.
\end{proof}

This is the analogue of the projective closure of the
affine Milnor fibre of a homogeneous polynomial, with the
LVM manifold $N_\Lambda$ in the role of the hyperplane
section at infinity. Different sectors give, in general,
different compact manifolds $N_C$ containing the same
hypersurface $N_\Lambda$, related by a change of chamber of the admissible configuration. See \cite{BM} for the elementary surgeries associated to such wall crossings.

\begin{remark}\label{rem:augmented}
The augmented configuration $\Lambda_a$ has a direct meaning in terms
of vector fields. Let $R=\sum_jz_j\partial_{z_j}$ be the radial field
and consider on $\C^{n+1}$ the linear field
\[
 X_a=(X-aR)\oplus(-a\,w\,\partial_w)
    =\sum_j(\lambda_j-a)z_j\partial_{z_j}-a\,w\,\partial_w ,
\]
whose weights are the entries of $\Lambda_a$. Its Hermitian tangency
map is
\[
 \Phi_{X_a}(z,w)=\Phi(z)-a\bigl(\|z\|^2+|w|^2\bigr),
\]
so the tangency locus of $\cF_{X_a}$ with the unit sphere is the
manifold $M_a=\{\Phi(z)=a,\ \|z\|^2+|w|^2=1\}$ of
Proposition~\ref{prop:gluing}, and $N_C$ is its quotient by the
diagonal circle. The part of $M_a$ where $w$ is real and positive is
the graph of $w=\sqrt{1-\|z\|^2}$ over $V_a\cap B_1$. Thus the open
Milnor fibre is an affine chart of the tangency locus of the
augmented field, and $w$ is the homogenizing coordinate, as $x_0$ is
for the half-intersection $\widehat V_t^+$ of
Section~\ref{sec:moment}.

The distinction between Siegel and Poincar\'e leaves refers to $X$,
not to $X_a$. If $w\neq0$ and $I=\supp z$, the active weights of
$(z,w)$ are $\{\lambda_i-a\}_{i\in I}\cup\{-a\}$, and $0$ lies in the
interior of their convex hull exactly when $a\in\cone^\circ(\lambda_I)$,
that is, when $I\in\cA_C$. This holds in particular when $\lambda_I$
lies in an open half-plane. Hence every Poincar\'e leaf of $X$ which
meets $V_t$ becomes, after adjoining the coordinate $w$, a Siegel leaf
of $X_a$: the weight $-a$ is exactly what is needed to surround the
origin. The orbits of $\C\times\C^*$ in $\{w\neq0\}$ correspond to the
leaves of $\cF_X$ in $U_C$, since the elements preserving $w=1$ act by
the flow of $X$. In $\{w=0\}$ the flow of $X_a$ differs from that of
$X$ by a dilation, and the orbits correspond to the Siegel leaves of
$X$; they give $N_\Lambda$.

The factor $e^{-\tau a}$ on $w$ is also the tilt of
Remark~\ref{rem:tilted}. Along the orbit of $(z,1)$ under the flow of
$X_a$ the squared norm is
$e^{-2\operatorname{Re}(a\tau)}\bigl(1+\|e^{\tau\lambda}z\|^2\bigr)$.
Its critical points, which are the points of tangency with the
spheres, are those of
\[
 \log\bigl(1+\|e^{\tau\lambda}z\|^2\bigr)-2\operatorname{Re}(a\tau),
\]
the same harmonic tilt applied to a logarithmic version of the squared
norm.

This explains why $N_C$ is an LVM manifold, and also what the LVM
description does not see: the splitting of the leaves of $X$ into
Siegel and Poincar\'e leaves, which produces the part
$\operatorname{Tot}(\mathcal L_\Lambda)$ common to all sectors and the
sector-dependent spine $\Sigma_C$ (Theorem~\ref{thm:common-open}).
For a non-linear field $Y=X+O(|z|^2)$ the augmented field
$Y_a=(Y-aR)\oplus(-a\,w\,\partial_w)$ is still defined, its linear part
has the weights $\Lambda_a$, and its tangency locus with the unit
sphere is $\{\Phi_Y(z)=a,\ \|z\|^2+|w|^2=1\}$. What is lost is the
action of $\C^*$ by dilations, which commutes with linear fields but
not with $Y_a$; it is this action which makes the LVM leaf space
compact.
\end{remark}

\section{Loeb--Nicolau cycles in the Milnor fibre}

\begin{theorem}\label{thm:cycles}
Let $t\in C$ and let $I\in\cA_C$ be such that $\lambda_I$ lies in an open half-plane. Let $I=I_+\sqcup I_-$ be the partition according to the side of the ray $\R_+t$, and $p=|I_+|$, $q=|I_-|$. Then $p,q\ge1$ and
\[
Z_I=V_t\cap\C^I
\]
is a compact complex submanifold of $(V_t,J_X)$, biholomorphic to the Loeb--Nicolau manifold
\[
\bigl((\C^{I_+}\setminus0)\times(\C^{I_-}\setminus0)\bigr)/\C_X\;\cong_{\mathrm{diff}}\;S^{2p-1}\times S^{2q-1}
\]
of the linear field $X|_{\C^I}$ \cite{LN}. It is an elliptic curve if $p=q=1$, a Hopf manifold if $\min(p,q)=1<\max(p,q)$, and of Calabi--Eckmann type if $p,q\ge2$.
\end{theorem}

\begin{proof}
Since $\lambda_I$ lies in an open half-plane, for $J\subset I$ the cone $\cone(\lambda_J)$ is a sector of angle less than $\pi$, and since $t$ lies on no ray of $\Delta$, $t\in\cone^\circ(\lambda_J)$ if and only if $J$ meets both $I_+$ and $I_-$. In particular $p,q\ge1$, and
\[
U_C\cap\C^I=(\C^{I_+}\setminus0)\times(\C^{I_-}\setminus0).
\]
This is the set $V^{m,n}$ of Loeb and Nicolau for the linear field $X|_{\C^I}$, after a rotation putting $\lambda_I$ in the upper half-plane \cite{LN}. The subspace $\C^I$ is closed and invariant under the flow, so $(U_C\cap\C^I)/\C_X=Z_I$ is a closed complex submanifold of $U_C/\C_X=V_t$, by Theorem~\ref{thm:leaf-space}. If $u$ is a unit vector with $\langle\lambda_i,u\rangle>0$ for $i\in I$, the equation $\Phi=t$ gives $\sum_{i\in I}\langle\lambda_i,u\rangle|z_i|^2=\langle t,u\rangle$ on $Z_I$, so $Z_I$ is bounded, hence compact.
\end{proof}

\begin{corollary}\label{cor:kahler}
The manifold $(V_t,J_X)$ is K\"ahler if and only if $\cA_C$ contains a
single pair $\{i,j\}$. In that case $V_t$ is the total space of a direct
sum of $n-2$ holomorphic line bundles of degree zero over the elliptic
curve $Z_{\{i,j\}}$.
\end{corollary}

\begin{proof}
On each side of the ray $\R_+t$ choose a weight forming the smallest
angle with it, say $\lambda_i$ and $\lambda_j$. If a pair
$\{i',j'\}\in\cA_C$, with $i'$ on the side of $i$, is different from
$\{i,j\}$, we may assume $i'\ne i$. The angle from $\lambda_{i'}$ to
$\lambda_j$ through $t$ is at most the one from $\lambda_{i'}$ to
$\lambda_{j'}$, hence less than $\pi$. Thus $\lambda_i$, $\lambda_{i'}$
and $\lambda_j$ lie in an open half-plane, and $Z_{\{i,i',j\}}$ is a Hopf
surface contained in $V_t$. Hopf surfaces are not K\"ahler, and a complex
submanifold of a K\"ahler manifold is K\"ahler.

If $\{i,j\}$ is the only pair in $\cA_C$, then $U_C=\{z_iz_j\ne0\}$.
Normalizing $z_i=1$, we get $V_t\cong(\C^*\times\C^{n-2})/\Z$, where the
generator multiplies $z_k$ by the constant $e^{2\pi i\lambda_k/\lambda_i}$,
$k\ne i$. This is the direct sum of $n-2$ line bundles over
$E=Z_{\{i,j\}}$ with constant multipliers, hence of degree zero. Each of
them has a flat Hermitian metric. If $\rho$ is the sum of the
corresponding squared norms and $\omega_E$ is a K\"ahler form on $E$, then
$\pi^*\omega_E+i\partial\bar\partial\rho$, with $\pi:V_t\to E$ the
projection, is a K\"ahler form: in local flat unitary frames
$\rho=\sum_k|v_k|^2$.
\end{proof}

\subsection*{The common open part of the compactifications}

Let $\Sigma_C=\bigcup_I Z_I$, where $I$ ranges over the bounded admissible supports of Theorem~\ref{thm:cycles}. This is a compact analytic subset of $V_t$, and hence of $N_C$, independent of the choice of $t\in C$ under the identification by the flow.

\begin{theorem}\label{thm:common-open}
There is a holomorphic line bundle $\mathcal L_\Lambda\to N_\Lambda$, independent of the sector $C$, and canonical equivariant biholomorphisms
\[
 N_C\setminus\Sigma_C\cong\operatorname{Tot}(\mathcal L_\Lambda),
 \qquad
 (V_t,J_X)\setminus\Sigma_C\cong\mathcal L_\Lambda^\times
       \cong(V_0\setminus\{0\},J_X).
\]
Here $\mathcal L_\Lambda^\times$ denotes the complement of the zero section, and the zero section corresponds to the hypersurface $N_\Lambda\subset N_C$. In particular $\mathcal L_\Lambda$ is the holomorphic normal bundle of this hypersurface in every $N_C$.
\end{theorem}

\begin{proof}
Recall the Siegel domain $S_\Lambda=\{z:0\in\conv^\circ\lambda_{\supp z}\}$ and the principal holomorphic $\C\times\C^*$-bundle
\[
 S_\Lambda\longrightarrow N_\Lambda,
 \qquad (\tau,c)z=(c e^{\tau\lambda_j}z_j)_j.
\]
Define the associated line bundle by
\[
 \operatorname{Tot}(\mathcal L_\Lambda)
   =(S_\Lambda\times\C)/(\C\times\C^*),
 \qquad (\tau,c)(z,w)=((c e^{\tau\lambda_j}z_j)_j,cw).
\]
We use the action displayed here to fix the associated-bundle convention.

In Theorem~\ref{thm:closure}, replace the scalar parameter $s$ by $c=s e^{-\tau a}$. The action then has exactly this form on $S_a$, independently of $a$. Moreover $S_\Lambda\times\C$ is an invariant open subset of $S_a$ for every sufficiently small $a$ in any sector: this follows directly from the two descriptions of $S_a$ in that theorem, since $S_\Lambda\subset U_C$. The quotient of this open set therefore embeds holomorphically in each $N_C$, with zero section the copy of $N_\Lambda$.

Its complement consists of points of $U_C/\C_X$ whose support $I$ does not satisfy the Siegel condition. By weak hyperbolicity, $0$ cannot belong to the boundary of $\conv(\lambda_I)$ (including a convex hull of dimension at most one). Thus the complement consists exactly of supports contained in an open half-plane, namely the union $\Sigma_C$ of Theorem~\ref{thm:cycles}. On $w\ne0$, fixing $w=1$ identifies the associated line bundle minus its zero section with $S_\Lambda/\C_X$.

Finally, the convexity argument of Lemma~\ref{lem:convexity} applies with $t=0$ on $S_\Lambda$: the interior of the cone of the active weights is all of $\C$, so each orbit meets $V_0\setminus\{0\}$ exactly once and transversally, with the complex structure induced by the quotient. Conversely every nonzero point with $\Phi(z)=0$ belongs to $S_\Lambda$ by weak hyperbolicity. This proves the last biholomorphism and the normal-bundle assertion.
\end{proof}

This result separates the part of the complex geometry common to all regular fibres from the part which varies with the sector. The $N_C$ are compactifications of one and the same holomorphic line bundle, by compact analytic sets $\Sigma_C$ which also carry the homotopy type of the regular fibres (Theorem~\ref{thm:retraction} below). Bosio and Meersseman interpret two LVM manifolds separated by an elementary wall as compactifications of the same open complex manifold \cite[Theorem~13.3 and Remark~13.4]{BM}. The additional point here is the identification of a common open part for \emph{all} sectors with the total space of the normal line bundle of $N_\Lambda$, and of its complement with the complex spine. See also \cite[Section~4.7]{Verjovsky}.

\medskip
In the intrinsic language of LV manifolds, the preceding results give
the following structure theorem. For a configuration
$\Gamma=(\gamma_0,\ldots,\gamma_n)$, call \emph{chamber of the origin}
the component of $\conv^\circ(\Gamma)\setminus\bigcup_{i,j}[\gamma_i,\gamma_j]$
which contains $0$; by Bosio's observation \cite[Proposition~1.3]{Bosio},
$N_\Gamma$ depends only on this chamber.

\begin{corollary}\label{cor:LV-structure}
Let $\Gamma=(\gamma_0,\gamma_1,\ldots,\gamma_n)$, $n\geq3$, be an
admissible configuration such that $\gamma_0$ lies in the interior of
$\conv(\gamma_1,\ldots,\gamma_n)$, on no segment $[\gamma_i,\gamma_j]$
with $i,j\geq1$, and in the closure of the chamber of the origin. Put
$\Lambda=(\gamma_1-\gamma_0,\ldots,\gamma_n-\gamma_0)$. Then $N_\Gamma$
contains the LV manifold $N_\Lambda$ as a compact complex hypersurface,
with holomorphic normal bundle $\mathcal L_\Lambda$, and
\[
 N_\Gamma\setminus\Sigma\cong\operatorname{Tot}(\mathcal L_\Lambda),
\]
where $\Sigma$ is a finite union of Loeb--Nicolau manifolds and a
strong deformation retract of $N_\Gamma\setminus N_\Lambda$. The
complement $N_\Gamma\setminus N_\Lambda$ is a Milnor fibre of the
tangency map of the diagonal field with eigenvalues $\Lambda$. Two such
manifolds with the same reduced configuration $\Lambda$ are related by
the holomorphic surgeries of Theorem~\ref{thm:holomorphic-surgery}.
\end{corollary}

\begin{proof}
Translating the configuration by a vector $b$ does not change the
orbits of $\C\times\C^*$, and replaces the condition defining the
Siegel domain by $b\in\conv^\circ(\gamma_{\supp z})$. Hence $N_{\Gamma}$
and $N_{\Gamma-b}$ coincide when $b$ lies in the chamber of the origin.
Choose such a $b$ close to $\gamma_0$, and put $a=b-\gamma_0$. Then
$\Gamma-b=(\lambda_1-a,\ldots,\lambda_n-a,-a)=\Lambda_a$, with
$\lambda_i=\gamma_i-\gamma_0$. The configuration $\Lambda$ satisfies the
Siegel condition because $\gamma_0\in\conv^\circ(\gamma_1,\ldots,\gamma_n)$,
and it is weakly hyperbolic because $\gamma_0$ lies on no segment
$[\gamma_i,\gamma_j]$. The point $a$ is small and lies on no ray of the
discriminant of $\Lambda$, since $b$ lies on no segment $[\gamma_0,\gamma_i]$.
Theorems~\ref{thm:closure}, \ref{thm:common-open}
and~\ref{thm:retraction} now apply to the sector containing $a$.
\end{proof}

\begin{corollary}\label{cor:invariant-cycles}
Every compact $T^n$-invariant analytic subset of $(V_t,J_X)$ is a finite union of Loeb--Nicolau cycles. In particular $\Sigma_C$ is the largest compact $T^n$-invariant analytic subset.
\end{corollary}
\begin{proof}
A $T^n$-invariant analytic subset is invariant under $(\C^*)^n$: for each coordinate action and each point of the subset, the inverse image of the subset under the holomorphic orbit map contains the unit circle and hence is all of $\C^*$. The complex torus has only finitely many orbits on $U_C/\C_X$, indexed by $I\in\cA_C$. The orbit with support $I$ has closure $V_t\cap\C^I$, since the full-support stratum in $U_C\cap\C^I$ is dense there. If $0\in\conv(\lambda_I)$, there is a nonzero $v\geq0$ supported in $I$ with $\sum_i\lambda_iv_i=0$. Starting from any point of $V_t$ with support $I$, adding nonnegative multiples of $v$ to its squared moduli shows that the orbit closure is unbounded. Otherwise $\lambda_I$ lies in an open half-plane and the closure is exactly $Z_I$. A compact invariant analytic subset is a union of finitely many such orbit closures, all compact.
\end{proof}

\begin{proposition}[Compact analytic subsets]\label{prop:rational-planes}
For a Siegel support $I$ (i.e., $0\in\conv^\circ(\lambda_I)$), put
\[
 E_I=\operatorname{span}_{\R}
       \{\operatorname{Re}\lambda_I,\operatorname{Im}\lambda_I\}
       \subset\R^I.
\]
Every compact irreducible analytic subset of positive dimension in
$V_t$ not contained in $\Sigma_C$ is an elliptic curve, contained in a
single Siegel stratum. Such curves exist if and only if some Siegel
support $I$ has $E_I$ rational with respect to $\Z^I$.
\end{proposition}
\begin{proof}
Let $m$ be the minimum-norm representative on a Siegel leaf, and
put $u(z)=\|m(z)\|^2$ there and $u(z)=0$ on $\Sigma_C$. This
function is continuous by the estimate in
Theorem~\ref{thm:collapse}(2), proved below. On the stratum of
support $I$, use logarithmic coordinates with real parts
$x_j=\log|z_j|$. The squared minimum norm is
\[
 q_I(x)=\min_{v\in E_I}\sum_{j\in I}e^{2(x_j+v_j)}.
\]
The minimum is attained uniquely, with smooth dependence on $x$:
the summand has positive definite Hessian and, restricted to
$E_I$, tends to infinity at infinity by the Siegel condition.
Partial minimization gives a convex function. More precisely, if
$v(x)$ is the minimizer, the Hessian quadratic form at $x$, on a
vector $h\in\R^I$, is
\[
 \min_{e\in E_I}\sum_{j\in I}4e^{2(x_j+v_j(x))}(h_j+e_j)^2.
\]
Indeed this is the Schur complement of the Hessian in the
minimized variables, or follows by differentiating the stationarity
condition. Its kernel is exactly $E_I$. Hence in holomorphic
logarithmic coordinates $q_I$ is plurisubharmonic. It descends
through the holomorphic quotient by $\C\lambda_I$, with Levi
kernel the complex line $(E_I\otimes_\R\C)/\C\lambda_I$.
On the open dense coordinate stratum of $V_t$ this proves
plurisubharmonicity of $u$, and continuity gives its
plurisubharmonic extension across the proper analytic subset
formed by the remaining coordinate strata. The calculation applies
also to the restriction to each Siegel stratum.

Let $A$ be a compact irreducible analytic subset of positive
dimension not contained in $\Sigma_C$. The maximum principle
makes $u|_A$ constant, and that constant is positive. At a smooth
point of $A$ in its generic support stratum $I$, the tangent space
is contained in the one-dimensional Levi kernel just computed.
Thus $A$ is a curve, and near such a point it is a plaque of the
holomorphic foliation by that complex line in logarithmic
coordinates. The whole leaf through the point is contained in $A$:
the inverse image of $A$ under the holomorphic leaf parametrization
is a closed analytic subset containing an open set.

In the minimum-norm representatives this leaf is obtained by
fixing all moduli and translating the arguments by $E_I$.
Indeed, in $(E_I\otimes_\R\C)/\C\lambda_I$ each class has a
unique purely imaginary representative in $iE_I$, since the
real-part map on $\C\lambda_I$ is an isomorphism onto $E_I$.
Consequently its closure is a translated subtorus of the torus
of arguments, with dimension equal to that of the smallest
rational subspace containing $E_I$. This closure is still in the
same stratum, since all the fixed moduli of the minimum-norm
representatives are positive. It is contained in $A$ by
compactness. As $A$ has real dimension two, the subtorus must have
dimension two, so $E_I$ is rational. Conversely, for rational $E_I$
each such leaf is a compact complex one-dimensional torus, hence
an elliptic curve. It is an embedded analytic submanifold of the
stratum and of $V_t$; compactness makes it closed in $V_t$.
Irreducibility and equality of dimension force $A$ to be that
elliptic curve.
\end{proof}

The existence of compact curves outside the spine is therefore
an arithmetic, rather than a combinatorial, phenomenon. For
example, with three weights $1,\omega,\omega^2$, where
$\omega=e^{2\pi i/3}$, the unique Siegel support has rational
plane $x_1+x_2+x_3=0$, and the punctured special fibre contains
elliptic curves of fixed moduli. In contrast, for generic weights
none of the finitely many Siegel supports has a rational plane,
and every compact positive-dimensional irreducible analytic
subset lies in the spine.

\section{The moment polyhedron and the topology of the fibres}\label{sec:moment}

\subsection*{The topology of half-intersections of quadrics}
For comparison with the results of L\'opez de Medrano, introduce a real homogenizing coordinate $x_0$ and consider
\[
 \widehat V_t=\left\{(x_0,z)\in\R\times\C^n:
  \sum_j\lambda_j|z_j|^2-tx_0^2=0,\quad
  x_0^2+\|z\|^2=1\right\}.
\]
In real coordinates this is a transverse intersection of three coaxial ellipsoids, after adding suitable multiples of the sphere equation to the first two real equations. Its coefficient configuration in the plane is
\[
 (-t,\lambda_1,\lambda_1,\ldots,\lambda_n,\lambda_n),
\]
where the first coefficient is distinguished. Transversality follows from the Siegel and weak hyperbolicity conditions for this configuration; the pair consisting of $-t$ and a weight cannot contain $0$ in its segment since $t$ is regular. Its equator $x_0=0$ is the link $K$ up to radial rescaling.

By \cite[Sections~2.4.3, 4.2.4 and~5.5.1]{LdMbook}, $V_t$ is diffeomorphic to the interior of the half-intersection
$\widehat V_t^+=\widehat V_t\cap\{x_0\geq0\}$, via
$z\mapsto (1,z)/\sqrt{1+\|z\|^2}$. In particular, $F_t$ is diffeomorphic to $\widehat V_t^+$ for sufficiently small $|t|$ (with the Milnor radius fixed). Indeed, the preceding map identifies $F_t$ with the truncation $x_0\geq(1+\varepsilon^2)^{-1/2}$, and for small $t$ the transversality of $\Phi$ to all spheres of radius at least $\varepsilon$ shows that this truncation removes only a collar of the equator.

This places the differential topology of the fibres within the classification in \cite[Theorem~7.11 and Section~7.6]{LdMbook}. The odd cyclic partition of the displayed real configuration, with its distinguished coordinate, gives the corresponding diffeomorphism types in the cases covered by that theorem. For a triangular normal form this applies without further connectivity hypotheses; for the other cases the theorem assumes simple connectedness of the closed intersection and its equator, and dimension at least six. The descriptions involve products of spheres and discs, boundary connected sums, and in one case an exterior of a standard product of spheres. In particular, if $K$ is simply connected, the connectivity hypothesis holds for every $\widehat V_t$: by \cite[Sections~5.1.4--5.1.5]{LdMbook}, simple connectedness of $K$ means that deleting any one complex weight leaves the origin in the convex hull. Deleting any two real coefficients from the displayed configuration deletes at most one original complex weight, so the same convex-hull criterion proves simple connectedness of $\widehat V_t$. Its dimension is $2n-2$, at least six for $n\geq4$ (the case $n=3$ has non-simply-connected link). We do not assume a classification beyond the hypotheses of the cited theorem. Our aim below is a different, explicit model for the homotopy type, by means of compact complex submanifolds of $V_t$.

\subsection*{The compact complex spine}

As in the polyhedral description of coaxial quadrics in \cite[Section~4.1]{LdMbook}, the compact torus $T^n$ preserves $V_t$, and the map $\mu(z)=(|z_1|^2,\ldots,|z_n|^2)$ identifies $V_t/T^n$ with the polyhedron
\[
P_t=\Bigl\{r\in\R^n_{\ge0}:\ \sum_j\lambda_jr_j=t\Bigr\}
\]
of dimension $n-2$. Thus $V_t=X(P_t)$ in the notation of Section~\ref{subsec:moment-angle-prelim}, the moment-angle space of the non-compact polyhedron $P_t$ \cite{BP}. By Lemma~\ref{lem:convexity}, the face $P_t\cap\R^I$ (all coordinates outside $I$ vanish) is nonempty exactly when $I\in\cA_t$, and its preimage is $V_t\cap\C^I$.

\medskip
The recession cone of $P_t$ is $\{r\ge0:\sum_j\lambda_jr_j=0\}$, the cone over the LVM polytope $P_\Lambda$, independently of $t$. This is why the boundary $K$ of the Milnor fibre is the same in all sectors. The face $P_t\cap\R^I$ is bounded exactly when no nonzero $r\ge0$ supported in $I$ satisfies $\sum\lambda_ir_i=0$, that is, when $0\notin\conv(\lambda_I)$, that is, when $\lambda_I$ lies in an open half-plane. Hence:

\begin{proposition}
The bounded faces of $P_t$ correspond to the sets $I$ of Theorem~\ref{thm:cycles}, and their preimages under $\mu$ are the Loeb--Nicolau cycles $Z_I$. The face poset of the bounded-face union $B_t$ depends only on the sector of $t$, and $\mu^{-1}(B_t)=\bigcup_IZ_I$.
\end{proposition}

The associated polytope of $N_C$, in the sense of \cite[Sections~4.11 and~4.16.1.1]{Verjovsky}, is particularly simple here. Using the sphere model $M_a$ of Proposition~\ref{prop:gluing}, it is
\[
 \{(r,r_0)\geq0:\ \sum_j\lambda_jr_j=a,\quad
                          \sum_jr_j+r_0=1\}.
\]
Eliminating $r_0$ identifies it with $P_a\cap\{\sum_jr_j\leq1\}$. The distinguished facet $r_0=0$ corresponds to $N_\Lambda$. For $|a|$ small, the bounded faces of $P_a$ lie strictly below the truncating hyperplane: this follows by separating their finitely many possible weight supports from $0$. Every unbounded face of $P_a$ contains a vertex (the polyhedron is pointed), and a ray starting at that vertex; hence it meets the truncating hyperplane. Thus the cycles in $\Sigma_C$ correspond precisely to the faces of the compact polytope disjoint from the distinguished facet. This is the compact polytope counterpart of the bounded-face description.

\begin{theorem}\label{thm:retraction}
The union of the Loeb--Nicolau cycles is a strong deformation
retract of $V_t$. For sufficiently small $|t|$ it is also
a strong deformation retract of the compact Milnor fibre $F_t$.
More precisely, there is a $T^n$-equivariant strong deformation
retraction
\[
 V_t\ \longrightarrow\ \mu^{-1}(B_t)=\bigcup_I Z_I
\]
which preserves every coordinate stratum closure and never
increases the modulus of any coordinate.
\end{theorem}

\begin{proof}
Write $Q=\{v\in\R^n_{\geq0}:\sum_i\lambda_iv_i=0\}$
for the recession cone of $P_t$. It is pointed and
polyhedral. Choose nonzero generators $v^{(1)},\ldots,v^{(N)}$
of its extremal rays. For each such generator define a continuous
map of $P_t$ to itself by
\[
 a_j(r)=\min_{i:v_i^{(j)}>0}\frac{r_i}{v_i^{(j)}},
 \qquad R_j(r)=r-a_j(r)v^{(j)} .
\]
Indeed, $R_j(r)$ is nonnegative and $\sum_i\lambda_iR_j(r)_i=t$.
It is coordinatewise at most $r$, and at least one coordinate
in the support of $v^{(j)}$ is zero at $R_j(r)$.
Put $R=R_N\circ\cdots\circ R_1$ (the identity if $N=0$).
No subsequent step restores a zero coordinate. Hence the support
of $R(r)$ contains the support of no extremal ray of $Q$.
Since every face of $P_t$ is given by some coordinates vanishing,
the recession cone of the smallest face containing $R(r)$
is zero: any nonzero direction in that recession cone would
be a nonnegative combination of the $v^{(j)}$ supported in
$\supp R(r)$. Thus $R(r)\in B_t$.

For $r\in B_t$ the support of $r$ contains no extremal-ray
support, so every $a_j$ vanishes at $r$ and $R(r)=r$.
The homotopy
\[
 H_s(r)=(1-s)r+sR(r),\qquad 0\leq s\leq1,
\]
is a strong deformation retraction of $P_t$ onto $B_t$;
it preserves every face and satisfies $0\leq H_s(r)_i\leq r_i$.

It lifts to the desired homotopy on $V_t$ by retaining the
arguments of all nonzero coordinates:
\[
 \widetilde H_s(z)_i=
 \begin{cases}
 z_i\sqrt{H_s(\mu(z))_i/|z_i|^2},& z_i\ne0,\\
 0,&z_i=0.
 \end{cases}
\]
The factor in the first line lies in $[0,1]$, so the formula
is jointly continuous even as a coordinate tends to zero.
Moreover $\mu(\widetilde H_s(z))=H_s(\mu(z))$.
It follows that $\widetilde H_s$ stays in $V_t$, fixes
$\mu^{-1}(B_t)$ and ends there. This homotopy is torus-equivariant
and preserves every coordinate subspace. Since it never
increases the norm, it also preserves $F_t$. All the bounded
cycles lie in the interior of the Milnor ball for $|t|$
sufficiently small: for each eligible $I$, choose a unit vector
$u_I$ with $c_I=\min_{i\in I}\langle\lambda_i,u_I\rangle>0$.
Then on $Z_I$, $\|z\|^2\leq |t|/c_I$. There are finitely
many such $I$, giving the asserted uniform smallness.
\end{proof}

The spine is a finite union of products of odd-dimensional spheres. In fact, for two bounded admissible supports
$I,J$ we have
\[
 Z_I\cap Z_J=
 \begin{cases}
 Z_{I\cap J},&I\cap J\in\cA_C,\\
 \varnothing,&\text{otherwise}.
 \end{cases}
\]
Thus it suffices to glue the cycles of maximal bounded supports
along the cycles indexed by their admissible intersections.

\subsection*{The collapsing map}

The complement of the spine is canonically the punctured special
fibre (Theorem~\ref{thm:common-open}), and the spine shrinks to the
origin with $t$: on $Z_I$ one has $\|z\|^2\leq|t|/c_I$. These two
facts combine into a collapsing map, a holomorphic counterpart of the
collapsing map of the vanishing polyhedron of L\^e
\cite{Le,Le-Menegon}.

Let $m:S_\Lambda\to V_0^*$ send a point to the point of minimal
distance to the origin on its leaf. By Lemma~\ref{lem:convexity}
with $t=0$ and Remark~\ref{rem:tilted}, the map
$\C\times V_0^*\to S_\Lambda$, $(\tau,x)\mapsto e^{\tau\lambda}x$, is a
diffeomorphism; hence $m$ is smooth, constant on the leaves, equal to
the identity on $V_0^*$, $T^n$-equivariant, and $m(cz)=c\,m(z)$ for
$c\in\C^*$. The proof of Theorem~\ref{thm:common-open} shows that
$V_t\setminus\Sigma_C=V_t\cap S_\Lambda$. For $t\in C$ put
\[
 c_t(z)=
 \begin{cases}
 m(z),& z\in V_t\setminus\Sigma_C,\\
 0,& z\in\Sigma_C .
 \end{cases}
\]

\begin{theorem}[The collapsing map]\label{thm:collapse}
Let $t\in C$.
\begin{enumerate}
\item The map $c_t:V_t\to V_0$ is continuous, proper, surjective and
$T^n$-equivariant, with $c_t^{-1}(0)=\Sigma_C$. It restricts to a
biholomorphism
\[
 (V_t\setminus\Sigma_C,J_X)\longrightarrow(V_0^*,J_X).
\]
\item For every bounded admissible support $I$ there are constants
$A_I>0$ and $0<\kappa_I<1$, depending only on $I$ and the weights,
such that for all $z\in V_t\setminus\Sigma_C$
\[
 \|c_t(z)\|^2\leq A_I\,\|z\|^{2(1-\kappa_I)}\,\delta_I(z)^{\kappa_I},
 \qquad \delta_I(z)=\max_{j\notin I}|z_j|^2 .
\]
\item For $s>0$, $c_{s^2t}(sz)=s\,c_t(z)$; and $c_{t'}\circ T=c_t$ for
$t'\in C$, where $T:V_t\to V_{t'}$ is the transport along the leaves
of Theorem~\ref{thm:leaf-space}.
\item $\|c_t(z)-z\|=o(\|z\|)$ as $\|z\|\to\infty$ in $V_t$.
\item For $|t|$ sufficiently small, $c_t$ followed by a radial
homeomorphism of the cone $V_0$ gives a continuous map
$F_t\to F_0=V_0\cap\overline B_\varepsilon$ which collapses $\Sigma_C$
to the origin, maps $F_t\setminus\Sigma_C$ diffeomorphically onto
$F_0\setminus\{0\}$, and restricts to a diffeomorphism of
$\partial F_t$ onto $K$.
\end{enumerate}
\end{theorem}

\begin{proof}
The leaves through $V_t\setminus\Sigma_C$ are exactly the Siegel
leaves. Each meets $V_t$ once (Lemma~\ref{lem:convexity}) and $V_0^*$
once, so on $V_t\setminus\Sigma_C$ the map $c_t$ is the composite of
the biholomorphisms $V_t\cap S_\Lambda\cong S_\Lambda/\C_X\cong V_0^*$
of Theorems~\ref{thm:leaf-space} and~\ref{thm:common-open}, and it is
onto $V_0^*$. The spine is nonempty: an admissible pair $\{i,j\}$
consists of two weights which are neither collinear nor opposite,
hence lie in an open half-plane. This gives surjectivity and
$c_t^{-1}(0)=\Sigma_C$. Equivariance holds because $T^n$ commutes with
the flow and preserves the norm.

For (2), choose a unit $\eta$ with
$\operatorname{Re}(\eta\lambda_i)\geq c>0$ for $i\in I$, and let
$M=\max_j|\lambda_j|$. For $s\geq0$ the point $e^{-s\eta\lambda}z$ of
the leaf of $z$ satisfies
\[
 \|e^{-s\eta\lambda}z\|^2\leq
 \|z\|^2e^{-2sc}+n\,\delta_I(z)\,e^{2sM}.
\]
Since $\|m(z)\|^2$ is the minimum of the squared norm on the leaf,
the choice $e^{2s(c+M)}=\|z\|^2/(n\delta_I(z))$, possible when
$n\delta_I(z)<\|z\|^2$, gives the estimate with
$\kappa_I=c/(c+M)$ and $A_I=2n^{\kappa_I}$. When
$n\delta_I(z)\geq\|z\|^2$ it follows from $\|m(z)\|\leq\|z\|$.

Continuity holds on the open set $V_t\setminus\Sigma_C$, where $c_t=m$.
Let $z_k\to z\in\Sigma_C$ and put $I=\supp z$, a bounded admissible
support. Then $\delta_I(z_k)\to0$ and $\|z_k\|$ is bounded, so
$c_t(z_k)\to0$ by (2).

Assertion (3) follows from $m(sz)=s\,m(z)$, from
$sV_t=V_{s^2t}$, which carries the spine of $V_t$ onto that of $V_{s^2t}$, and
from the fact that $m$ is constant on leaves.

For (4), let $z_k\in V_t$ with $\|z_k\|\to\infty$ and put
$w_k=z_k/\|z_k\|$. Then $\Phi(w_k)=t/\|z_k\|^2\to0$, so every limit
point $w$ of $(w_k)$ is a unit vector of $V_0^*$. Since $S_\Lambda$ is
an open neighbourhood of $w$ on which $m$ is continuous and $m(w)=w$,
we get $m(w_k)-w_k\to0$ along the subsequence, that is,
$\|c_t(z_k)-z_k\|/\|z_k\|\to0$. Properness follows: if $c_t(z_k)$ is
bounded, so is $z_k$.

For (5), let $K_1$ be the unit link. By (3),
$c_t(z)/\varepsilon=m(z/\varepsilon)$ for $z\in\partial F_t$, and
$z/\varepsilon$ lies in $V_u\cap S^{2n-1}$, $u=t/\varepsilon^2$. By the
transversality property of Section~\ref{sec:setting}, these
intersections form, for $|u|$ small, a smooth family of compact
submanifolds with trivializations $\varphi_u:K_1\to V_u\cap S^{2n-1}$
depending smoothly on $u$, $\varphi_0=\mathrm{id}$. The maps
$\psi_u(w)=m(\varphi_u(w))/\|m(\varphi_u(w))\|$ of $K_1$ to itself
depend smoothly on $u$ and $\psi_0=\mathrm{id}$, so they are
diffeomorphisms for $|u|$ small. Hence $\Gamma=c_t(\partial F_t)$ is a
radial graph $\{\varepsilon g(\theta)\theta:\theta\in K_1\}$ in the
cone $V_0^*=\R_+K_1$, with $g$ smooth and positive.

The map $c_t$ is a homeomorphism of $V_t\setminus\Sigma_C$ onto $V_0^*$
taking $\partial F_t$ onto $\Gamma$. The exterior $V_t\setminus F_t$ is
a collar $\partial F_t\times(\varepsilon,\infty)$, by transversality to
the larger spheres, and the interior of $F_t$ minus $\Sigma_C$ is
connected, since $F_t\simeq V_t$ is connected and $\Sigma_C$ has real
codimension at least two. These two sets are carried onto the two
components of $V_0^*\setminus\Gamma$, and the interior goes to the
bounded one, since its image accumulates at $0$. Thus
$c_t(F_t)=\{0\}\cup\{x\in V_0^*:\|x\|\leq\varepsilon g(x/\|x\|)\}$.
The radial homeomorphism $h(x)=x/g(x/\|x\|)$, $h(0)=0$, of $V_0$ is a
diffeomorphism off the origin and maps $c_t(F_t)$ onto $F_0$. The
composite $h\circ c_t$ has the stated properties.
\end{proof}

\begin{remark}\label{rem:Le}
Let $f:(X,0)\to(\C,0)$ be a holomorphic germ on a reduced
equidimensional complex analytic space of dimension $n$, with an
isolated singularity in the stratified sense. L\^e and Menegon
\cite[Theorem~1]{Le-Menegon}, completing \cite{Le} and answering a
question of Thom for smooth $X$, prove that the Milnor fibre $X_t$
contains a polyhedron $P_t$ of real dimension $n-1$ such that $X_t$ is
homeomorphic to the mapping cylinder of a simplicial map
$\partial X_t\to P_t$, and that there is a continuous collapsing map
$X_t\to X_0$ sending $P_t$ to the origin and restricting to a
homeomorphism $X_t\setminus P_t\to X_0\setminus\{0\}$. Their
construction goes through the polar curve and the integration of
stratified vector fields, and the wings of $P_t$ correspond to
Lefschetz thimbles.

Theorem~\ref{thm:collapse} is the analogue for the real analytic map
$\Phi$, with several differences. The vanishing set is a compact
complex analytic subset, and both it and the collapsing map are
canonical, given by the dynamics: the Poincar\'e leaves represented
in the fibre collapse to the origin, and each Siegel leaf is carried to
its point of minimal distance. The collapse is a biholomorphism off the
spine for the transverse structures, not only a homeomorphism. The
spine is not of half dimension: its components have real dimension
$2|I|-2$, so it has real codimension at least two in the fibre. The analogous
mapping-cylinder description of the pair
$(F_t,\Sigma_C)$ is a separate question. In general the inverse
radial paths of the canonical collapse do not converge at the
spine, even though their moduli may converge. For instance, take
$\lambda=(1+i,1-i,-1)$, $t>0$, and $\theta=(1,1,\sqrt2)\in V_0^*$.
The unique point of $V_t$ on the leaf through $s\theta$ is
\[
 c_t^{-1}(s\theta)=
   (se^ue^{iu},se^ue^{-iu},\sqrt2\,se^{-u}),\qquad
     2s^2(e^{2u}-e^{-2u})=t,
\]
where $u=u(s)$ is real. As $s\to0$, $u\to+\infty$ and
$se^u\to\sqrt{t/2}$, but the two nonzero arguments wind
indefinitely, so the path has no limit. The same holds after
radial normalization of the target cone. In this example the
fibre is diffeomorphic to $T^2\times D^2$, and hence is a
mapping cylinder by a different construction.
\end{remark}

\subsection*{A bouquet theorem}

The planar character of the weight configuration gives a more explicit
description of the spine. Rotate the parameter to the positive real axis,
choosing its direction within $C$ so that no weight lies on the real
axis. Order the weights above and below the axis, respectively, by
increasing absolute argument, denoted by
\[
 0<\alpha_1\leq\cdots\leq\alpha_P<\pi,
 \qquad 0<\beta_1\leq\cdots\leq\beta_Q<\pi .
\]
Here $\alpha_i$ is the argument of an upper weight and $-\beta_j$ that
of a lower one. A pair, with one weight on each side, is admissible
precisely when $\alpha_i+\beta_j<\pi$. A support is admissible if and
only if it contains such a pair: this follows from the planar
cone description (or from conic Carath\'eodory).
An admissible support is bounded precisely when \emph{every} pair of
its upper and lower weights satisfies this inequality. Indeed, the
support then lies in an open half-plane containing the parameter;
conversely, a bounded admissible support has this property.

Mark the cell $(i,j)$ of a $P\times Q$ array whenever
$\alpha_i+\beta_j<\pi$. Since the angles are ordered, marking
$(i,j)$ also marks every $(u,v)$ with $u\leq i$ and $v\leq j$.
After omitting empty rows and columns, the marked cells form a
Ferrers diagram (or, equivalently, the edge set of a Ferrers
bipartite graph; see \cite{CorsoNagel}). Its maximal rectangular
subdiagrams are the rectangles anchored at the first row
and column whose last cells are the corners of the step-shaped
boundary. They correspond exactly to the maximal bounded supports,
which in the above ordering have the form
\[
 I_i=\{1,\ldots,p_i\}_+\cup\{1,\ldots,q_i\}_-,
 \qquad 1\leq i\leq k,
\]
where $1\leq p_1<\cdots<p_k$ and $q_1>\cdots>q_k\geq1$.
Both blocks of each $I_i$ are nonempty. Indices outside all these
supports play no role in the spine. Put
\[
 a_i=2p_i-1,\qquad b_i=2q_i-1.
\]
We call the ordered list of the corner indices
\begin{equation}\label{eq:sector-staircase}
 \bigl((p_1,q_1),\ldots,(p_k,q_k)\bigr)
\end{equation}
the \emph{staircase of the sector} $C$, up to interchanging the
two sides (and then reversing the order). For example, the
Ferrers diagram with row lengths $5,5,3,3,1,1$ has
staircase $((2,5),(4,3),(6,1))$. Thus the staircase records
the dimensions and incidence of the maximal Loeb--Nicolau
cycles, not the magnitudes of the weights. It is constant
throughout $C$, since the admissibility of each pair is.

\begin{theorem}[Homotopy type of the Milnor fibre]\label{thm:bouquet}
Let $C$ have staircase $(p_i,q_i)_{1\leq i\leq k}$ as in
\eqref{eq:sector-staircase}, and put $a_i=2p_i-1$, $b_i=2q_i-1$.
For $t\in C$
sufficiently small, if $k=1$ then
\[
 F_t\simeq S^{a_1}\times S^{b_1}.
\]
If $k\geq2$, then
\[
 F_t\simeq
 S^{b_1}\vee S^{a_k}
 \vee\bigvee_{i=1}^k S^{a_i+b_i}
 \vee\bigvee_{i=1}^{k-1}S^{a_i+b_{i+1}+1}.
\]
The same formulas hold for the open fibre $V_t$.
\end{theorem}

\begin{proof}
We first identify the spine, including its gluing maps. Write the
rotated weights as $u_j+iv_j$, and the parameter as $t>0$.
On the spine the positive and negative imaginary contributions
to $\Phi$ have a common positive value $h$:
\[
 h=\sum_{v_j>0}v_j|z_j|^2
   =\sum_{v_j<0}(-v_j)|z_j|^2.
\]
The coordinates $w_j=\sqrt{|v_j|/h}\,z_j$ on each side belong
to the corresponding unit sphere. Conversely, for such a pair of
unit vectors whose support is bounded and admissible, set
\[
 h=\frac{t}{\displaystyle\sum_j
                   (u_j/|v_j|)|w_j|^2}.
\]
The denominator is positive: it is a weighted average of
$\cot\alpha_i+\cot\beta_j
=\sin(\alpha_i+\beta_j)/(\sin\alpha_i\sin\beta_j)$ over the
active upper--lower pairs. Then $z_j=\sqrt{h/|v_j|}\,w_j$ gives
the inverse. Consequently the identification of the spine with
\[
 A=\bigcup_{i=1}^k X_i\times Y_i,
 \qquad X_i=S^{a_i},\quad Y_i=S^{b_i},
\]
uses the standard equatorial inclusions $X_i\subset X_{i+1}$ and
$Y_{i+1}\subset Y_i$. In particular it identifies the pieces
and all their intersections, not only their individual
diffeomorphism types. By Theorem~\ref{thm:retraction}, it suffices
to compute the homotopy type of $A$.

For $k=1$ there is nothing further to prove. Suppose $k\geq2$.
Write $A_i=X_i\times Y_i$ and $D_i=X_i\times Y_{i+1}$.
Since $A_{i+1}\cap(\bigcup_{j\leq i}A_j)=D_i$, the union is
the iterated pushout of the $A_i$ along the $D_i$; all the
inclusions are cofibrations. In the double mapping cylinder
model for these pushouts, the two maps out of $D_i$ can be
replaced, up to homotopy, by
\[
 (x,y)\longmapsto (x,* )\in A_i,
 \qquad
 (x,y)\longmapsto (*,y)\in A_{i+1}.
\]
Indeed, each of the strict equatorial inclusions appearing in
the original maps is null-homotopic. Choose compatible
basepoints throughout.

The double mapping cylinder of the two projections of
$X_i\times Y_{i+1}$ is the join $X_i*Y_{i+1}$.
Thus the new model consists of the $A_i$ joined by the
spaces $X_i*Y_{i+1}$, attached along the corresponding
coordinate factors in the $A_i$. Both factor inclusions
into a join are null-homotopic. Replacing these attaching
maps into the joins by constant maps in the homotopy
pushout model, and contracting the tree connecting the
basepoints, gives a wedge of the joins and the quotients
\[
 A_1/(X_1\times\{*\}),\qquad
 A_i/(X_i\vee Y_i)\ (1<i<k),\qquad
 A_k/(\{*\}\times Y_k).
\]
To see this directly one may insert mapping cylinders along
each factor: after the maps into the joins have become
constant, the cylinders are cones on the factors, with the
basepoint intervals forming a tree. Collapsing this tree
and using the cofibration of the union of the two factors
in each product gives the displayed quotients.

The join is $S^{a_i+b_{i+1}+1}$ and the middle quotient
is the smash product $S^{a_i+b_i}$. The two end quotients
are respectively $S^{b_1}\vee S^{a_1+b_1}$ and
$S^{a_k}\vee S^{a_k+b_k}$: in a product CW structure,
collapsing one factor leaves the other sphere and the
top cell, whose attaching map is null (the projection of
the product attaching map onto the remaining factor extends
over the product cell). This proves the formula.
\end{proof}

\begin{corollary}\label{cor:homotopy-classification}
The integral homology of every Milnor fibre is torsion-free.
Its Poincar\'e polynomial, with $s$ of degree one, is
\[
 1+s^{b_1}+s^{a_k}
   +\sum_{i=1}^k s^{a_i+b_i}
   +\sum_{i=1}^{k-1}s^{a_i+b_{i+1}+1},
\]
including $k=1$. In particular its Euler characteristic is zero
and the sum of its Betti numbers is $2k+2$. Two Milnor fibres
(of possibly different configurations) are homotopy equivalent
if and only if their Betti numbers agree.
\end{corollary}
\begin{proof}
For $k\geq2$ the two end spheres and the $k-1$ joins have odd
dimension, and the $k$ product top cells have even dimension.
For $k=1$ the product of two odd spheres gives the same polynomial.
The sum of the Betti numbers determines $k$. If $k\geq2$
the polynomial determines the dimensions and multiplicities
of all wedge summands; if $k=1$ it determines the unordered
pair of odd sphere dimensions. The converse is immediate.
\end{proof}

This is a direct counterpart of the bouquet theorem for
isolated holomorphic hypersurface singularities. Here the
sphere dimensions need not be equal, and the exceptional
case of a single maximal cycle gives a product rather than
a bouquet. The staircase gives a test for equality of the
homotopy types in all sectors, without connectivity hypotheses
or a classification of intersections of quadrics.

\begin{corollary}\label{cor:staircase-diffeo}
For fixed $n$, the staircase determines the diffeomorphism type
of the compact Milnor fibre. In the one-cycle case, writing
$g=n-p_1-q_1$, one has the more precise formula
\[
 F_t\cong_{\mathrm{diff}}
 S^{2p_1-1}\times S^{2q_1-1}\times D^{2g}.
\]
\end{corollary}
\begin{proof}
Every index outside the staircase is isolated in the admissible
pair array. Rotate its weight to the negative real direction
by increasing its absolute argument to $\pi$. This preserves
all strict cross-side inequalities, weak hyperbolicity and
the Siegel condition, since the gaps across the positive and
negative axes remain less than $\pi$ (gaps within either
open half-plane are less than $\pi$ as well). In particular
no weight becomes opposite to another: all cross-side sums involving isolated
weights are greater than $\pi$ and increase during the motion.
All remaining upper--lower inequalities are completely
specified by the staircase. For two configurations with the
same staircase, reorder their active coordinates, interpolate
their ordered arguments linearly on each side and their
positive magnitudes continuously, keeping isolated weights
on the negative real axis. Strict inequalities remain strict.
The Siegel condition persists: the gap across the positive
axis is less than $\pi$ since there is an admissible pair;
if there are no isolated weights, the gap across the negative
axis is less than $\pi$ since the array is not full (by the
Siegel condition); if there are isolated weights it is split
by the negative real direction. Gaps on either side are
automatically less than $\pi$.

Along the resulting compact path of configurations the positive
real parameter direction stays regular, and the sphere
transversality argument in Section~\ref{sec:setting} is uniform.
For sufficiently small $t>0$, the relative Ehresmann theorem
gives a diffeomorphism of the compact fibres. Interchanging
the sides corresponds to complex conjugation and has no effect
on the diffeomorphism type.

If $k=1$, after this deformation the active weights can all
be chosen equal within each of the two blocks, say $1+i$
and $1-i$, and the isolated weights equal to $-1$.
The Siegel condition implies $g\geq1$ in this case.
With coordinates $(z_+,z_-,w)$ in the three blocks,
the equations become
\[
 \|z_+\|^2=\|z_-\|^2=(t+\|w\|^2)/2,
 \qquad t+2\|w\|^2\leq\varepsilon^2.
\]
Normalizing the two nonzero vectors and rescaling the
$w$-ball gives the asserted diffeomorphism.
\end{proof}

The converse of Corollary~\ref{cor:staircase-diffeo} does not hold. This
follows from the next result, which determines the diffeomorphism type
when $n$ is large with respect to the staircase.

\begin{proposition}\label{prop:stable-range}
Let $k\geq2$, let $m=\max_i(p_i+q_i)$, and suppose that $n\geq2m$. Then
$F_t$ is diffeomorphic to the boundary connected sum of the products
$S^d\times D^{2n-2-d}$, where $S^d$ runs over the spheres in the bouquet
of Theorem~\ref{thm:bouquet}. Consequently, for fixed $n$, two compact
Milnor fibres whose staircases, with $k\geq1$ arbitrary, satisfy
$n\geq2m$ are diffeomorphic if and only if their Betti numbers agree.
\end{proposition}
\begin{proof}
Since $q_1>q_k\geq1$ and $p_k>p_1\geq1$, all the spheres in the bouquet
have dimension $d$ with $3\leq d\leq2m-2$. As $2(2m-2)<2n-2$, general
position represents them by disjoint embedded spheres in the interior of
$F_t$. The tangent bundle of $F_t$ is stably trivial, because $F_t$ is a
regular level of a map from an open subset of $\C^n$ to $\R^2$. The
normal bundles of these spheres are therefore stably trivial, and they
are trivial because their rank $2n-2-d$ is greater than $d$. Joining
tubular neighbourhoods by tubes we obtain a boundary connected sum
$H\subset\operatorname{int}F_t$ of the products in the statement. The
inclusion $H\subset F_t$ induces isomorphisms in homology, and both
spaces are simply connected.

The spine is a finite union of submanifolds of codimension at least
$2n-2m\geq3$, and $F_t\setminus\Sigma_C\cong K\times[0,1)$ by
Theorem~\ref{thm:collapse}, so $K=\partial F_t$ is simply connected.
Similarly, $W=F_t\setminus\operatorname{int}H$ and $\partial H$ are simply
connected, since the cores of $H$ have codimension at least three. By
excision $H_*(W,\partial H)=H_*(F_t,H)=0$. Thus $W$ is an
$h$-cobordism of dimension $2n-2\geq6$, hence a product
\cite{MilnorHcob}, and $F_t\cong H$.

For the last assertion, the Betti numbers determine $k$ and, by
Corollary~\ref{cor:homotopy-classification}, the dimensions of the
spheres. If $k=1$ they determine the pair $\{p_1,q_1\}$, and the
diffeomorphism type is given by Corollary~\ref{cor:staircase-diffeo}.
\end{proof}

\begin{example}\label{ex:two-staircases}
The staircases $((1,3),(2,2))$ and $((1,3),(3,1))$ are different, also
after interchanging the two sides, and both occur for every $n\geq6$. In
both cases
\[
 F_t\simeq S^3\vee S^5\vee S^5\vee S^6\vee S^6 .
\]
Here $m=4$, so for $n\geq8$ the two compact fibres are diffeomorphic. For
$n=6$ they are not. Indeed, by the classification of the links
\cite{LdMV,LdMbook}, the boundary $K$ is
$\#3(S^3\times S^6)\,\#\,2(S^4\times S^5)$ for the first staircase, whose
weights have cyclic partition $(1,1,1,1,2)$, and $S^3\times S^3\times S^3$
for the second one, with cyclic partition $(2,2,2)$. Thus the homotopy
type of $F_t$ does not determine its diffeomorphism type in general.
\end{example}

\subsection*{The moment-angle description}

The following independent model also describes the torus action
and relates the fibre to the standard cohomological tools for
moment-angle complexes.

\begin{theorem}\label{thm:moment-angle}
Let $K_C$ be the simplicial complex on $[n]$ defined by
\[
 K_C=\{\sigma\subset[n]:[n]\setminus\sigma\in\cA_C\},
\]
allowing ghost vertices. Then $V_t$, and hence $F_t$ for $|t|$
small, has the homotopy type of the moment-angle complex
\[
 \mathcal Z_{K_C}=(D^2,S^1)^{K_C}.
\]
Here $D^2$ is the closed unit disc.
\end{theorem}

In the terminology of Section~\ref{subsec:moment-angle-prelim},
the ghost vertices of $K_C$ are exactly the indices $j$ for which
$[n]\setminus\{j\}\notin\cA_C$, or equivalently the indices
belonging to every admissible support. These are the coordinates
which never vanish on $U_C$, or on $V_t$.

\begin{proof}
The leaf-space diffeomorphism gives $U_C\cong\C\times V_t$.
A point belongs to $U_C$ exactly when its set of zero
coordinates is a simplex of $K_C$, so
\[
 U_C=\bigcup_{\sigma\in K_C}
 \C^\sigma\times(\C^*)^{[n]\setminus\sigma}.
\]
This coordinate-subspace complement has the standard
moment-angle deformation retraction \cite{BP}. We give an
explicit version here. For $z\in U_C$, put
\[
 \delta(z)=\min_{J\text{ a minimal nonface of }K_C}
                  \max_{i\in J}|z_i|>0 .
\]
There is at least one minimal nonface, since the full set
$[n]$ is not a simplex. Define
\[
 b(z)_i=\frac{z_i}{\max\{\delta(z),|z_i|\}} .
\]
Every coordinate has modulus at most one, and the set of
coordinates of modulus strictly less than one is a simplex
of $K_C$: otherwise it would contain a minimal nonface,
contrary to the definition of $\delta$. Therefore
$b(z)\in\mathcal Z_{K_C}$. If $z\in\mathcal Z_{K_C}$, every
minimal nonface contains a coordinate of modulus one, so
$\delta(z)=1$ and $b(z)=z$. Linear interpolation from $z$ to
$b(z)$ multiplies each coordinate by a positive real number,
leaves its zero set unchanged, and fixes $\mathcal Z_{K_C}$.
This gives a strong deformation retraction of $U_C$ onto
$\mathcal Z_{K_C}$. The assertion for $F_t$ follows from
Theorem~\ref{thm:retraction}.
\end{proof}

In particular we can compute the Betti numbers in each sector
using Hochster's formula
\[
 \widetilde H^k(\mathcal Z_{K_C})
 \cong\bigoplus_{\varnothing\ne J\subset[n]}
       \widetilde H^{k-|J|-1}((K_C)_J)
 \qquad\text{(with field coefficients)}
\]
\cite{BP}.

\begin{remark}\label{rem:toric}
In the language of toric topology the complexes $K_C$ form an explicit
family. Let $G_C$ be the graph on $[n]$ whose edges are the admissible
pairs. It is bipartite, between the weights on the two sides of a
direction in $C$, and its adjacency matrix is the Ferrers diagram of
the sector. Since a support is admissible if and only if it contains
an admissible pair, $K_C$ is the Alexander dual of the independence
complex $\operatorname{Ind}(G_C)$: its minimal non-faces are the minimal
vertex covers of $G_C$, and its Stanley--Reisner ideal is the cover
ideal of $G_C$. The edge ideals of Ferrers graphs have linear
resolutions \cite{CorsoNagel}, so $K_C$ is Cohen--Macaulay by the
theorem of Eagon and Reiner \cite{EagonReiner}.

General sufficient criteria for a wedge decomposition of a
moment-angle complex include shiftedness and dual sequential
Cohen--Macaulayness over $\Z$ \cite{GrbicTheriault,IriyeKishimoto};
see also \cite{BebenGrbic,AmelotteBriggs}. Here the wedge
formula for $k\geq2$ is obtained directly from the geometric
spine, including the dimensions of all spheres. For $k=1$ the
two blocks are disjoint minimal nonfaces and the corresponding
moment-angle complex is a product of two spheres, rather than
a wedge. Thus Theorem~\ref{thm:bouquet} treats this entire
family uniformly.
\end{remark}

The following examples illustrate the sector dependence.

\begin{example}\label{ex:n3}
For $n=3$, each sector $C$ lies between two consecutive rays $\R_+\lambda_i$, $\R_+\lambda_j$, and $\cA_C$ consists of $\{i,j\}$ and $\{1,2,3\}$. Thus $U_C=\{z_iz_j\ne0\}$, and normalizing $z_i=1$,
\[
V_t\cong(\C^*\times\C)/\Z,\qquad 1\cdot(z_j,z_k)=\bigl(e^{2\pi i\lambda_j/\lambda_i}z_j,\ e^{2\pi i\lambda_k/\lambda_i}z_k\bigr),
\]
the total space of a flat line bundle of degree zero over the elliptic curve $Z_{\{i,j\}}=\C^*/e^{2\pi i\lambda_j/\lambda_i\Z}$. So $V_t\simeq T^2$ in every sector, although its complex
structure depends on the configuration and the sector. In fact, $F_t$ is diffeomorphic to $T^2\times D^2$: solving the two real equations for $|z_i|^2$ and $|z_j|^2$ gives positive affine functions of $|z_k|^2$. The constant terms are positive since $t$ is in the positive cone of $\lambda_i,\lambda_j$, and the slopes are positive since $-\lambda_k$ is in the interior of the same cone. The ball condition gives an upper bound on $|z_k|$, while the two nonzero coordinate arguments are free.
The compactification is a diagonal Hopf surface. Indeed,
the Siegel domain $S_a$ is
\[
 \{z_i z_j\ne0,\ (z_k,w)\ne(0,0)\}.
\]
Normalize $z_i=z_j=1$ in the $\C\times\C^*$ action.
The residual cyclic group acts on $(z_k,w)\in\C^2\setminus0$ by
\[
 (z_k,w)\longmapsto
 \left(e^{2\pi i(\lambda_k-\lambda_i)/(\lambda_i-\lambda_j)}z_k,
       e^{-2\pi i\lambda_i/(\lambda_i-\lambda_j)}w\right).
\]
Since $0$ lies in the interior of the triangle of the weights,
$0$ and $\lambda_k$ lie on the same side of the line through
$\lambda_i,\lambda_j$. Both multipliers therefore have modulus
less than one after possibly reversing the generator.
The images of the two coordinate axes are precisely
$N_\Lambda$ ($w=0$) and the elliptic cycle
$Z_{\{i,j\}}$ ($z_k=0$).

In particular, the link is $T^3$, which, by its triple cup
product, cannot be the link of a normal surface singularity
\cite{Sullivan,Neumann}. The complex completion of the punctured
tangency locus in this construction adds an elliptic curve of
self-intersection zero rather than a point.
\end{example}

\begin{example}\label{ex:n4}
For $n=4$ and $\lambda_j=e^{i\theta_j}$ with $(\theta_j)=(0^\circ,40^\circ,150^\circ,200^\circ)$, which satisfies the Siegel and weak hyperbolicity conditions, the four sectors give:
\[
\begin{array}{llll}
\text{sector} & \text{bounded } I & b_0,\ldots,b_4 & \text{cycles}\\[2pt]
(200^\circ,360^\circ) & \{200,0\} & 1,2,1,0,0 & \text{elliptic curve}\\
(0^\circ,40^\circ) & \{0,40,150\} & 1,1,0,1,1 & \text{Hopf surface}\\
(40^\circ,150^\circ) & \{0,40,150\},\{40,150,200\} & 1,0,0,3,2 & \text{Hopf}\cup_{T^2}\text{Hopf}\\
(150^\circ,200^\circ) & \{40,150,200\} & 1,1,0,1,1 & \text{Hopf surface}
\end{array}
\]
where only the maximal bounded $I$ are listed, by their angles. Higher Betti numbers vanish. In the third row, the two Hopf surfaces $Z_{\{0,40,150\}}$ and $Z_{\{40,150,200\}}$ meet in the elliptic curve $Z_{\{40,150\}}$, and the Mayer--Vietoris sequence of this union gives exactly $1,0,0,3,2$. In every row the Betti numbers of $V_t$ agree with those of the union of the cycles. So the topology of the Milnor fibre changes from sector to sector, with three different homotopy types.
\end{example}

\begin{example}
For $n=5$ and $(\theta_j)=(0^\circ,60^\circ,120^\circ,200^\circ,290^\circ)$, Theorem~\ref{thm:bouquet} gives $F_t\simeq S^3\vee S^3\vee S^3\vee S^4\vee S^4$ in all five sectors. In fact, their compact fibres are diffeomorphic. Deform the angles linearly to $(0^\circ,72^\circ,144^\circ,216^\circ,288^\circ)$, keeping $t$ in the corresponding sector, with sufficiently small constant modulus. The cyclic order is unchanged, no pair becomes antipodal, and the Siegel condition persists. Transversality of the fibres and their boundaries holds uniformly along this compact parameter interval, so the relative Ehresmann theorem preserves their diffeomorphism types. For the final regular pentagon a cyclic coordinate permutation identifies the five sectors. Choose $t$ along the midpoint direction of a sector. Then $-t$ is on one of the five weight rays and the distinguished cyclic partition for $\widehat V_t$ is $(3,2,2,2,2)$, while that for $K$ is $(2,2,2,2,2)$. Both closed intersections are simply connected by \cite[Theorem~7.1]{LdMbook}. Formula (b) of \cite[Theorem~7.11]{LdMbook} now gives
\[
 F_t\cong\mathop{\natural}_{3}(S^3\times D^5)
       \ \natural\ \mathop{\natural}_{2}(S^4\times D^4),
\]
where $\natural$ denotes boundary connected sum. Thus the change of topology depends on the configuration, not merely on the number of sectors.
\end{example}

\section{Wall crossing of the Milnor fibres}\label{sec:wall}

The variation of the topology across the discriminant is discussed in \cite[Sections~5.5.1 and~5.5.5]{LdMbook}; see also the study of singular intersections in \cite{LdM2017}. It motivates a question in \cite[Introduction]{CMMS}. Bosio and Meersseman establish a topological wall-crossing theorem \cite[Theorem~5.4 and Corollary~5.5]{BM} and its holomorphic counterpart \cite[Theorem~13.3]{BM} for elementary walls. Here we make both descriptions explicit for the tangency fibres, allowing several weights on the same ray, which is compatible with weak hyperbolicity.

\subsection*{Holomorphic surgery and its centres}

Fix a ray of $\Delta$, rotate the weights so that the ray is $\R_+$, and partition the indices as $J_0,J_+,J_-$ according as $\lambda_j$ is positive real, has positive imaginary part, or has negative imaginary part. There is no weight on the opposite ray by weak hyperbolicity. Write $r=|J_0|$, $p=|J_+|$, $q=|J_-|$; all three are positive by the Siegel condition and the choice of ray. Let $C_-,C_+$ be the adjacent sectors, with parameters $t_-=a-is$, $t_+=a+is$ for $a>0$ small and $s>0$ sufficiently small relative to $a$. Denote $V_{t_\pm}$ by $V_\pm$. The centres of the surgery are
\[
 Z_-=V_-\cap\C^{J_0\cup J_-},
 \qquad
 Z_+=V_+\cap\C^{J_0\cup J_+}.
\]
The two weight sets in these supports each lie in a strict open half-plane. By Theorem~\ref{thm:cycles}, these are compact complex Loeb--Nicolau manifolds, diffeomorphic to $S^{2r-1}\times S^{2q-1}$ and $S^{2r-1}\times S^{2p-1}$, respectively.

\begin{theorem}\label{thm:holomorphic-surgery}
The identity on the common flow domain induces canonical equivariant biholomorphisms
\[
 V_-\setminus Z_-\ \cong\ V_+\setminus Z_+,
 \qquad
 N_{C_-}\setminus Z_-\ \cong\ N_{C_+}\setminus Z_+.
\]
The second restricts to the identity on the common open line bundle
$\operatorname{Tot}(\mathcal L_\Lambda)$ of Theorem~\ref{thm:common-open}.

Moreover, $Z_-$ and $Z_+$ have open neighbourhoods $E_-\subset V_-$ and $E_+\subset V_+$ biholomorphic to the total spaces of their holomorphic normal bundles of ranks $p$ and $q$, respectively. Their complements of the zero sections are identified by the same biholomorphism. The holomorphic surgery is thus along the two explicit Loeb--Nicolau cycles, in the sense of \cite[Definition~13.2]{BM}, with normal-bundle neighbourhoods.
\end{theorem}

\begin{proof}
For a support $I$, membership of $t_\pm$ in $\cone^\circ(\lambda_I)$ can change across the ray only if $a$ is on the boundary of the cone of its weights. (All the cones are fixed and there are only finitely many supports.) A boundary ray of a two-dimensional cone generated by finitely many planar vectors is generated by at least one of those vectors. In particular $I$ must contain an element of $J_0$. If it also contains weights of both signs of the imaginary part, $a$ is an interior point of the cone, so membership does not change. If it contains only weights on the ray, neither $t_-$ nor $t_+$ is in the interior. It follows that
\[
 \begin{aligned}
 U_{C_-}\setminus U_{C_+}
    &=U_{C_-}\cap\C^{J_0\cup J_-},\\
 U_{C_+}\setminus U_{C_-}
    &=U_{C_+}\cap\C^{J_0\cup J_+}.
 \end{aligned}
\]
Indeed, with $s/a$ sufficiently small, every pair consisting of a weight of $J_0$ and a weight of $J_-$ spans a cone containing $t_-$ in its interior, and similarly for $J_+$ and $t_+$. The first biholomorphism follows by taking the quotient of $U_{C_-}\cap U_{C_+}$ by the common $\C_X$-action (Theorem~\ref{thm:leaf-space}). The second follows from the description of $S_a$ in Theorem~\ref{thm:closure}: on the sets with $w\ne0$ it is the first biholomorphism, and the domains with $w=0$ agree. After the reparametrization of the scalar action in Theorem~\ref{thm:common-open}, these identifications are induced by the identity on an open common domain, so they glue holomorphically and fix the entire common line bundle.

To identify the local surgery with the model of
Section~\ref{sec:setting}, use the sets $P_0$ and $P_\pm$
defined there. The previous pair-cone observation implies that
$P_0\times P_-\times\C^{J_+}\subset U_{C_-}$ and
$P_0\times\C^{J_-}\times P_+\subset U_{C_+}$ are invariant open subsets. Their quotients (with the coordinates placed in the original order) are
\[
 E_-= (P_0\times P_-\times\C^{J_+})/\C_X,
 \qquad
 E_+= (P_0\times\C^{J_-}\times P_+)/\C_X .
\]
These are the holomorphic vector bundles associated to the principal $\C_X$-bundles $P_0\times P_\pm\to Z_\pm$ by the diagonal representations on the complementary coordinate blocks. Their zero sections are the indicated cycles; therefore the bundles themselves are their holomorphic normal bundles. They are smoothly trivial, since the principal bundles admit the smooth global sections given by the corresponding Milnor fibres, or simply since $\C$ is contractible.

Removing the zero sections from both total spaces gives the same quotient
\[
 (P_0\times P_-\times P_+)/\C_X.
\]
The identification is exactly the restriction of the biholomorphism of the full complements above. Thus it gives a holomorphic surgery with explicit normal-bundle neighbourhoods.
\end{proof}

When $r=1$, the crossed wall of the augmented configuration contains just $0$ and one weight. For a generic small $a$, this is a single wall crossing of type $(q,p)$ in the sense of \cite[Definition~5.3]{BM}, from $C_-$ to $C_+$. Theorem~\ref{thm:holomorphic-surgery} then makes the centres and gluing in the holomorphic wall-crossing theorem of \cite[Theorem~13.3 and Remark~13.4]{BM} explicit for the open Milnor fibres and their compactifications. When $r>1$, the wall contains $r+1$ weights; it is not an elementary wall as defined in \cite[Definition~5.2]{BM}, but the proof above still applies without splitting the crossing into elementary ones.

\subsection*{The relative smooth surgery}

\begin{theorem}\label{thm:wall-surgery}
Fix a ray $\R_+e^{i\theta}$ of $\Delta$, and partition the
indices into $J_0,J_+,J_-$ according as
$e^{-i\theta}\lambda_j$ is positive real, has positive
imaginary part, or has negative imaginary part. Put
$r=|J_0|$, $p=|J_+|$, $q=|J_-|$. For $a>0$ sufficiently
small, and $s>0$ sufficiently small relative to $a$, let
$t_\pm=e^{i\theta}(a\pm is)$ be on opposite sides of this
ray. Then the compact Milnor fibre $F_{t_+}$ is obtained
from $F_{t_-}$ by replacing
\[
 S^{2r-1}\times D^{2p}\times S^{2q-1}
 \quad\text{by}\quad
 S^{2r-1}\times S^{2p-1}\times D^{2q},
\]
along their common boundary
$S^{2r-1}\times S^{2p-1}\times S^{2q-1}$,
with the product identification described below.
The change is local in the interior of the Milnor fibres.
Here $p,q\geq1$. In particular, for a single weight on the
crossed ray the factor $S^{2r-1}$ is a circle.
\end{theorem}

\begin{proof}
Rotate the weights and the parameter, so that $\theta=0$,
and write $\lambda_j=\alpha_j+i\beta_j$.
Weak hyperbolicity excludes weights on the opposite ray,
and the Siegel condition implies that both positive and
negative $\beta_j$ occur. Work, for small values of $|h|$, on the smooth manifold with
boundary
\[
 M=\{z\in\overline B_\varepsilon:
                         \operatorname{Re}\Phi(z)=a\}
\]
and consider $h=\operatorname{Im}\Phi|_M$. The hypersurface is
smooth in the interior because $a>0$. On the sphere the
map $\Phi$ is a submersion over a fixed sufficiently small
disc around $0$ by the affine-span argument in
Proposition~\ref{prop:gluing}; hence the boundary presents
no critical points of $h$ for small $a$ and $|h|$.
Restrict to a sufficiently short interval of values of $h$
so that the line segment $a+ih$ meets no other discriminant
ray. A critical point of $h$ in the interior must have its
nonzero coordinates on weights satisfying
$\beta_j=c\alpha_j$ for one real number $c$. By weak
hyperbolicity these weights lie on a single ray. In this
interval the critical set is exactly
\[
 L=\left\{ z_j=0\ (j\notin J_0),\quad
                 \sum_{j\in J_0}\alpha_j|z_j|^2=a\right\},
\]
an ellipsoid diffeomorphic to $S^{2r-1}$ at critical value
zero. It lies in the interior of the Milnor ball for small $a$.

There are explicit product coordinates in a neighbourhood of
$L$ in $M$. For given $u\in L$ and small coordinates
$z_j$, $j\notin J_0$, take
\[
 (z_j)_{j\in J_0}=
 \sqrt{\frac{a-\sum_{j\notin J_0}\alpha_j|z_j|^2}{a}}\,u .
\]
On these coordinates, setting
$x=(\sqrt{\beta_j}z_j)_{j\in J_+}$ and
$y=(\sqrt{-\beta_j}z_j)_{j\in J_-}$ gives
\[
 h(u,x,y)=\|x\|^2-\|y\|^2.
\]
This is a Morse--Bott critical manifold with negative
and positive normal bundles trivial of ranks $2q$ and $2p$.

Take a small product neighbourhood of $L$ defined by
$\|x\|^2+\|y\|^2\leq b^2$. For $0<s<b^2$, the levels
$h=-s$ and $h=s$ in this neighbourhood are respectively
$L\times D^{2p}\times S^{2q-1}$ and
$L\times S^{2p-1}\times D^{2q}$:
the norm of the spherical factor is uniquely determined
by the norm of the disc factor. On the boundary of this
neighbourhood both norms are nonzero and uniquely determined
by the value of $h$, so the boundary levels are identified
by retaining $u$ and the unit directions of $x,y$.
Outside the product neighbourhood, $h$ is a proper
submersion, including on the boundary faces for $|h|$ small.
A vector field lifting the parameter, chosen on the local
boundary to preserve these unit directions and tangent to
the outer Milnor boundary, gives a product trivialization
there. Gluing the two model levels to this common exterior
proves the surgery assertion with the stated boundary
identification.
\end{proof}

\medskip
The two pieces in Theorem~\ref{thm:wall-surgery} are smooth tubular neighbourhoods of the centres $Z_-$ and $Z_+$ of Theorem~\ref{thm:holomorphic-surgery}. Indeed, in the local coordinates of the proof, $Z_-$ is the submanifold $x=0$ in the level $h=-s$ and $Z_+$ the submanifold $y=0$ in $h=s$. Their dimensions and the trivial normal bundles also follow from the explicit holomorphic bundle models above.

For the compactifications, use the unit-sphere model $M_a$ of Proposition~\ref{prop:gluing}, and take the Morse--Bott surgery neighbourhood inside the open ball of radius less than one. On it $w\ne0$ and $|w|=\sqrt{1-\|z\|^2}$. The local surgery on the moment-angle manifolds $M_{t_-}\leadsto M_{t_+}$ is therefore the surgery in Theorem~\ref{thm:wall-surgery} multiplied by the circle parametrizing the phase of $w$. Outside the surgery neighbourhood this family is a proper submersion, also on the equator $w=0$, and can be trivialized equivariantly with respect to the diagonal circle by an invariant horizontal lift tangent to the equator. Passing to the quotient by the diagonal circle gives the relative smooth surgery on $N_{C_-}\leadsto N_{C_+}$, away from $N_\Lambda$. For $r=1$ the lifted surgery has the $T^2$ factor of the elementary surgery of type $(q,p)$ in \cite[Definition~3.2 and Corollary~5.5]{BM}; see also \cite[Theorem~4.20]{Verjovsky}. For $r>1$, one of the two circle factors is replaced by $S^{2r-1}$.

\subsection*{Singular fibres and specialization}

The surgery describes the two regular fibres adjacent to a ray
of the discriminant. We now include the singular fibre itself,
and give a common combinatorial model for the specialization
maps. L\'opez de Medrano studied the homology of singular
intersections of quadrics in \cite{LdM2017}; see
\cite[Sections~5.5 and~5.6]{LdMbook}. The moment-angle description of nonsimple polytopes is due to
Ayzenberg and Buchstaber \cite{AB}; see also the discussion following
Theorem~5.21 in \cite{LdMbook}. We give an elementary version
which includes redundant coordinate faces and is natural for the
inclusions into the wall-crossing cobordism.

For any nonzero $t$ (regular or not), set
\[
 \widehat K_t=\{\sigma\subset[n]:
       t\in\cone(\lambda_{[n]\setminus\sigma})\},
\]
where $\cone$ denotes the closed cone of nonnegative combinations.
If $t\notin\Delta$, then $\widehat K_t=K_C$ for the sector
$C$ containing $t$: the boundary of any proper two-dimensional
cone is contained in $\Delta$, as is any cone of smaller dimension.

\begin{lemma}[A natural moment-angle model]\label{lem:convex-ma}
Let $Q$ be a nonempty compact convex subset of $\R^n_{\geq0}$,
write
\[
 K(Q)=\{\sigma\subset[n]:Q\cap\{r_i=0\ (i\in\sigma)\}
                          \ne\varnothing\},
\]
and set $X(Q)=(Q\times T^n)/{\sim}$, where at $r\in Q$ the
circle factors with $r_i=0$ are collapsed. There is a
$T^n$-equivariant homotopy equivalence
\[
 b_Q:X(Q)\longrightarrow\mathcal Z_{K(Q)}.
\]
Its equivariant homotopy class is natural under inclusions of
such convex sets, with the simplicial maps given by inclusions
$K(Q)\subset K(Q')$.
\end{lemma}

\begin{proof}
For a simplicial complex $K$ on $[n]$, let
\[
 B_K=\bigcup_{\sigma\in K}[0,1]^\sigma
                  \times\{1\}^{[n]\setminus\sigma}.
\]
The quotient of $B_K\times T^n$ by the same rule is
$\mathcal Z_K$, using squared moduli as coordinates on $B_K$.
Put $K=K(Q)$. For every minimal nonface $J$ of $K$, the
continuous function $\max_{i\in J}r_i$ has strictly positive
minimum on $Q$. Choose $d>0$ no larger than all these
minima (any $d>0$ if there are no nonfaces). The map
\[
 b:Q\longrightarrow B_K,\qquad
 b(r)_i=\min\{r_i/d,1\}
\]
is well-defined: the set of indices on which $b(r)_i<1$
cannot contain a minimal nonface. It preserves zero
coordinates exactly.

Conversely, for $\tau\in K$ choose $r_\tau\in Q$ with
$(r_\tau)_i=0$ for $i\in\tau$. The vertices of $B_K$ are
the vectors $v_\tau$ with zero coordinates indexed by
$\tau$ and ones elsewhere. Triangulate each cube by the
chains of its vertices, consistently on its faces.
The map $g:B_K\to Q$ sending $v_\tau$ to $r_\tau$ and
extended affinely on these simplices is well-defined by
convexity. Whenever $x_i=0$, every vertex occurring with
positive barycentric coefficient in $x$ has $i$ in its
zero set, and hence $g(x)_i=0$.

The straight-line homotopy from $g b$ to the identity of $Q$
preserves the zero coordinates of its input. For $x\in B_K$,
put $y=b g(x)$ and $m=\max(x,y)$ coordinatewise. The segments
from $x$ to $m$ and from $m$ to $y$ lie in $B_K$: a point
coordinatewise greater than a point of $B_K$, and at most
one in each coordinate, is again in $B_K$. Since $y_i=0$
whenever $x_i=0$, this homotopy from the identity to $b g$
also preserves the zero coordinates of its input. Thus the
maps and homotopies lift to the torus quotients, leaving the
angular coordinates unchanged. This proves the equivariant
homotopy equivalence.

For $Q\subset Q'$ one can use the same $d$ in the constructions
for both sets. The resulting diagram commutes at the level
of the quotient maps. Changing $d$ within the permissible
range gives a homotopy by the same formula for $b$.
This proves naturality in the equivariant homotopy category.
\end{proof}

\begin{theorem}[Singular Milnor fibres]\label{thm:singular-ma}
For fixed $\varepsilon>0$ and all sufficiently small
nonzero $t\in\C$, there is a $T^n$-equivariant homotopy
equivalence
\[
 F_t\simeq\mathcal Z_{\widehat K_t}.
\]
In particular this applies on the rays of the discriminant,
without any hyperbolicity assumption stronger than weak
hyperbolicity.
\end{theorem}

\begin{proof}
Let
\[
 Q_t=P_t\cap\Big\{\sum_j r_j\leq\varepsilon^2\Big\},
 \qquad P_t=\{r\geq0:\sum_j\lambda_jr_j=t\}.
\]
The squared-modulus map identifies $F_t$ with $X(Q_t)$
via $[r,\theta]\mapsto(\sqrt{r_j}\theta_j)_j$.
We claim $K(Q_t)=\widehat K_t$ uniformly for $t$ sufficiently
small. One inclusion is immediate. For the other, any
nonzero $t$ in the cone of a subset of the weights can be
written as a nonnegative combination of at most two
real-linearly independent weights, or as a positive multiple
of one weight. Indeed, in a representation of minimal
support, a linear relation among the active weights permits
a change of the coefficients until one vanishes. For each
of the finitely many independent pairs and single weights
the sum of the coefficients in such a representation is
bounded by $A|t|$, for a common constant $A$ depending
only on the weights. Thus $A|t|<\varepsilon^2$ suffices for
every coordinate-face intersection in the definition of
$\widehat K_t$ to meet $Q_t$.
Now apply Lemma~\ref{lem:convex-ma}.
\end{proof}

Return to the notation of Theorem~\ref{thm:wall-surgery}, with
the crossed ray rotated to $\R_+$, $t_-=a-is$, $t_0=a$ and
$t_+=a+is$. Let
\[
 W=\Phi^{-1}([t_-,t_+])\cap\overline B_\varepsilon,
 \qquad K_-=K_{C_-},\quad K_0=\widehat K_{t_0},
 \quad K_+=K_{C_+}.
\]
Here $K_0$ refers to a nonzero parameter on the discriminant,
not to the parameter at the origin.

\begin{theorem}[Specialization across a ray]\label{thm:specialization}
For $a>0$ small and $s>0$ sufficiently small relative to $a$,
the inclusion $F_{t_0}\hookrightarrow W$ is a
$T^n$-equivariant homotopy equivalence. Consequently the
wall-crossing cobordism determines specialization maps
$\operatorname{sp}_\pm:F_{t_\pm}\to F_{t_0}$ in the equivariant
homotopy category. Under the equivalences of
Theorem~\ref{thm:singular-ma}, these are the inclusions
\[
 \mathcal Z_{K_-}\longrightarrow\mathcal Z_{K_0}
                 \longleftarrow\mathcal Z_{K_+}.
\]
Moreover, if $L\cong S^{2r-1}$ is the critical manifold of
Theorem~\ref{thm:wall-surgery}, a neighbourhood of $L$ in the
singular fibre is
\[
 L\times\operatorname{Cone}(S^{2p-1}\times S^{2q-1}),
\]
where the cone is truncated. The maps $\operatorname{sp}_\pm$
can be represented by quotient maps which collapse the
sphere fibres of the respective projections $Z_\pm\to L$,
and are homeomorphisms off $Z_\pm$ onto $F_{t_0}\setminus L$.
\end{theorem}

\begin{proof}
The moment image $Q_W$ of $W$ is the compact convex set
\[
 \{r\geq0:\sum_j\alpha_jr_j=a,\ |\sum_j\beta_jr_j|\leq s,\ \sum_jr_j\leq\varepsilon^2\},
\]
where $\lambda_j=\alpha_j+i\beta_j$. The argument in
Theorem~\ref{thm:singular-ma} gives
$K(Q_W)=\bigcup_{t\in[t_-,t_+]}\widehat K_t$. There are
only finitely many cones of subsets of the weights and
each is closed. By taking $s$ sufficiently small, every
one meeting the segment contains $a$. Thus
$K(Q_W)=K_0$, in particular $K_\pm\subset K_0$.
By the naturality of Lemma~\ref{lem:convex-ma}, the diagram
of inclusions $F_{t_-}\to W\leftarrow F_{t_+}$, together
with $F_{t_0}\to W$, is represented by the corresponding
moment-angle inclusions, with the middle-fibre inclusion
represented by the identity of $\mathcal Z_{K_0}$.
This proves the first assertion and characterizes
$\operatorname{sp}_\pm$ as the composites with the homotopy
inverse of the middle-fibre inclusion.

For the local assertion use the coordinates $(u,x,y)$ of
Theorem~\ref{thm:wall-surgery}, so that
$h=\|x\|^2-\|y\|^2$ and the local neighbourhood is
$\|x\|^2+\|y\|^2\leq b^2$. On the zero level,
$\|x\|=\|y\|$ gives precisely the asserted truncated cone.
For $-s\leq h\leq0$, transport a point $(u,x,y)$ of the
level $-s$ by replacing $x$ with
\[
 x_h=\sqrt{\frac{b^2+h}{b^2-s}}\,x
\]
and retaining the direction of $y$ while changing its norm
to $\sqrt{\|x_h\|^2-h}$. This formula is continuous at
$h=0$, also for $x=0$, because then the new $y$ has norm
zero. It preserves the boundary of the local neighbourhood,
and at $h=0$ it is a homeomorphism away from the centre
$x=0$, collapsing the sphere over each $u$ in that centre
to $u$. On the other side interchange $x$ and $y$ and
replace $h$ by $-h$. The exterior trivialization in the
proof of Theorem~\ref{thm:wall-surgery} can be chosen
$T^n$-equivariant by averaging its horizontal lift.
It matches these transports on the local boundary, since
there they fix $u$ and both spherical directions. Gluing
gives continuous homotopies in $W$ from the endpoint
inclusions to maps into $F_{t_0}$ with the stated quotient
description. Hence they represent precisely the two
specialization maps defined above.
\end{proof}

There is a simple rule for the extra simplices at a wall.
If $\sigma\in K_0\setminus(K_-\cup K_+)$, its complementary
support must be a nonempty subset of $J_0$, and conversely
every such support gives an extra simplex. Indeed a cone
containing $a$ but neither adjacent parameter must be
contained in the wall ray: if it has a weight off the ray,
either $a$ is interior or the cone contains one adjacent
direction. In particular
\[
 K_0=K_-\cup K_+\cup
   \big(\partial\Delta^{J_0}*\Delta^{J_+\cup J_-}\big),
\]
where $\Delta^I$ is the full simplex on $I$ (not the
discriminant), $\partial\Delta^I$ its boundary complex,
and $*$ denotes simplicial join.

\begin{corollary}[Homological wall crossing]\label{cor:hom-wall}
For a coefficient ring $R$, put $(K)_J=\{\sigma\in K:\sigma\subset J\}$.
The specialization maps on reduced homology are the direct
sums, over $\varnothing\ne J\subset[n]$, of the simplicial maps
\[
 \widetilde H_{k-|J|-1}((K_-)_J;R)
 \longrightarrow
 \widetilde H_{k-|J|-1}((K_0)_J;R)
 \longleftarrow
 \widetilde H_{k-|J|-1}((K_+)_J;R).
\]
We use the augmented convention $\widetilde H_{-1}(\{\varnothing\};R)=R$.
In degree $k>0$ this holds for ordinary homology as well.
Thus the entire zigzag of homology groups and specialization
maps obtained by following the rays and sectors around the
origin can be computed from the directions of
the weights, with multiplicities.
\end{corollary}

\begin{proof}
Use the cellular decomposition of the moment-angle complex
with the three cells of $(D^2,S^1)$, of dimensions $0,1,2$.
The cellular chain complex splits by the set $J$ of indices
carrying a cell of positive dimension. With $J$ fixed, a
cell of dimension $|J|+|\sigma|$ is specified by the set
$\sigma\subset J$ of factors carrying the two-cell, and
exists exactly when $\sigma\in (K)_J$. The cellular
differential, replacing a two-cell by a one-cell, is the
augmented simplicial boundary of $(K)_J$, shifted by
$|J|+1$ (with the usual product orientation signs, which
can be absorbed into the basis). The inclusions of
moment-angle complexes preserve this splitting and act on
each summand by simplicial inclusion. The empty-$J$ summand
contributes the degree-zero basepoint class in ordinary
homology. Theorem~\ref{thm:specialization} now gives the
assertion, including the natural homology maps over $\Z$.
Within one sector the complex is constant; the same
convex-set argument on short segments there gives identity
maps in this model. These identifications assemble the
cyclic zigzag. No identification of the homology groups in different sectors
is assumed.
\end{proof}

\begin{example}
For the configuration of Example~\ref{ex:n4}, cross the ray
at $40^\circ$ from the sector $(0^\circ,40^\circ)$ to
$(40^\circ,150^\circ)$. Writing the indices as $1,2,3,4$
in increasing angular order, the maximal simplices of the
three complexes are
\[
\begin{array}{c|l}
K_-&\{3,4\},\{2,4\}\\
K_0&\{1,3,4\},\{2,4\}\\
K_+&\{1,3\},\{1,4\},\{2,4\}.
\end{array}
\]
Their positive-degree integral homology groups and the ranks
of the specialization maps are
\[
\begin{array}{c|ccc|cc}
 k & b_k(F_{t_-})&b_k(F_{t_0})&b_k(F_{t_+})
 &\operatorname{rank}(\operatorname{sp}_-)_*
 &\operatorname{rank}(\operatorname{sp}_+)_*\\ \hline
 1&1&0&0&0&0\\
 3&1&2&3&1&2\\
 4&1&1&2&1&1
\end{array}
\]
with all other positive-degree groups zero. All displayed
groups are free. For instance in degree three the nonzero
summands for $K_0$ are $J=\{1,2\}$ and $J=\{2,3\}$.
The map from $K_-$ identifies its degree-three generator
with the latter summand, while the map from $K_+$ kills
exactly the summand indexed by $\{3,4\}$. In degree four
the surviving summand is indexed by $\{1,2,3\}$.
Thus the wall describes not just the changes of Betti numbers
but the survival of specific classes.
\end{example}

\subsection*{Partial holonomy around the origin}

In the suggestion of Artal recorded in
\cite[Section~5.5.1]{LdMbook}, one seeks a partial holonomy around
the origin. In the present setting the holomorphic foliation supplies
such a map, with an exact description of its domain.

\begin{theorem}[Partial holonomy]\label{thm:partial-holonomy}
Let $t\in C$ be regular and let $\gamma$ be a loop in $\C^*$
based at $t$ of nonzero winding number about the origin. Transport
along the leaves of $\cF_X$ admits a lift of the whole loop from a
point of $V_t$ exactly when that point belongs to
$V_t\setminus\Sigma_C$. The return map on this maximal domain is
the identity. More generally, for any two regular values $t,t'$
the transport on the complements of the spines is the canonical
biholomorphism
\[
 c_{t'}^{-1}\circ c_t:\ V_t\setminus\Sigma_C\longrightarrow
 V_{t'}\setminus\Sigma_{C'},
\]
independent of the path between them.
\end{theorem}
\begin{proof}
On every Siegel leaf the restriction of $\Phi$ is a diffeomorphism
onto $\C$, by Lemma~\ref{lem:convexity} and its proof. Thus any
path has a unique lift in that leaf, including through the
nonzero critical values of the ambient map, and a loop returns to
its starting point. Transport is precisely the identification by
the common minimum-norm representative. On a Poincar\'e leaf
represented in $V_t$, the image under $\Phi$ is an open cone
contained in an open half-plane. No loop of nonzero winding
number about $0$ can be contained in this cone. A lift by
leafwise transport cannot change leaves, so it cannot lift the
whole loop from such a point. These points are exactly the
spine $\Sigma_C$.
\end{proof}

The theorem concerns the open fibres: transport along leaves need
not preserve a fixed Milnor ball. On the compact fibres, the
radial adjustment of Theorem~\ref{thm:collapse} identifies the
complements of the spines with the common punctured cone.
Independently, the boundary fibration over a sufficiently small
full disc $D_\delta$ is a proper submersion, including at all
critical values of the interior map and at the origin
(Section~\ref{sec:setting}). It is therefore smoothly trivial over
this disc. The exterior trivializations in the specialization
construction can be chosen to restrict to this fixed trivialization
on the outer boundary, by choosing the lift of the parameter
there first and extending it. Thus the composition of homological
relations around the origin contains the diagonal on the image
of $H_k(K)\to H_k(F_t)$.

We next give a combinatorial rule for the full homological
relation, including the classes not carried by the boundary.
Use integral homology. At each crossed ray impose the relation
$u\sim v$ if $(\operatorname{sp}_-)_*u=(\operatorname{sp}_+)_*v$,
and compose these relations in the chosen order around the origin.
We use reduced homology; in ordinary degree zero each map is
the identity.

\begin{lemma}\label{lem:wall-blocks}
Fix a nonempty $J\subset[n]$, with $m=|J|$, and put $I=[n]\setminus J$.
For a regular or nonzero singular parameter $t$, the $J$-summand
of the Hochster decomposition in Corollary~\ref{cor:hom-wall}
is zero or infinite cyclic. The only possible nonzero degrees
are $2m-1$ and $2m-2$ (ignoring degree zero in reduced homology). Each specialization map on such a summand
is zero or an isomorphism. All these groups and maps admit the
following interval description.

In the affine real line of linear forms $\ell:\C\to\R$ with
$\ell(t)=1$, put
\[
 A=\{\ell:\ell(\lambda_i)\leq0\ (i\in I)\},\qquad
 A_j=A\cap\{\ell:\ell(\lambda_j)\leq0\}\quad(j\in J).
\]
If $A$ is empty all the summands vanish. Otherwise the group in
degree $2m-1$ is $\Z$ if all $A_j$ are empty, and the group in
degree $2m-2$ is $\Z$ if $\bigcup_{j\in J}A_j$ has two
connected components. In all other cases the summands vanish.
\end{lemma}
\begin{proof}
The Alexander dual on the ground set $J$ of $(\widehat K_t)_J$
is
\[
 D_t(J)=\{\tau\subset J:\ t\notin\cone(\lambda_{I\cup\tau})\}.
\]
By separation of a point from a closed finitely generated cone,
this is exactly the nerve of the family $(A_j)_{j\in J}$ in
$A$, with the empty face present if and only if $A\ne\varnothing$.
When $A$ is empty, $(\widehat K_t)_J$ is a full simplex. Otherwise
$A$ is an interval (possibly unbounded or a point), and each $A_j$
is an intersection with a half-line, or is empty or all of $A$.
The union of these intervals has at most two components; the
nonempty intersections are convex. The nerve has the homotopy type
of the union when the union is nonempty. This is the elementary
nerve lemma for a finite family of intervals; unbounded intervals
can be truncated without changing the nerve, by keeping one point
in every nonempty intersection. If the union is empty, the nerve
consists only of the empty face.

Combinatorial Alexander duality gives
\[
 \widetilde H_l((\widehat K_t)_J;\Z)
 \cong \widetilde H^{m-l-3}(D_t(J);\Z).
\]
It follows directly by taking complementary faces in the
relative chain complex of the full simplex on $J$ modulo
$(\widehat K_t)_J$ and is natural, with inclusions reversed
on the dual side. With the shift $k=l+m+1$ of Hochster's
formula, the two possibilities are therefore precisely those
in the statement. For a specialization, $D_{t_0}(J)$ is a
subcomplex of $D_{t_\pm}(J)$, and the map on the dual side
is cohomology restriction. In degree $-1$ it is the identity
when both nerves consist only of the empty face. In degree zero,
when both nerves have two connected components, the restriction
is zero if both components of the smaller nerve lie in one
component of the larger, and an isomorphism otherwise. This
also specifies the maps, up to a choice of generators.
\end{proof}

\begin{corollary}[The cyclic homological relation]\label{cor:cyclic-relation}
On a fixed positive-degree Hochster summand $H_J$ of the initial
regular fibre the relation after a turn around the origin is
one of
\[
 \{0\}\times\{0\},\quad H_J\times\{0\},\quad
 \{0\}\times H_J,\quad H_J\times H_J.
\]
The full relation is the direct sum of these relations. To decide
which occurs, follow the $J$-summand from the initial sector in
each of the two directions in turn. Continue across a wall if
both specialization maps are isomorphisms. At the first wall
where this fails, the initial value is unrestricted if its
transported summand maps to zero at that wall, and is forced to
be zero otherwise. The two tests determine, respectively, the
first and second factors of the relation (for the chosen sense
of traversal and its reverse). In particular, the classes related
to themselves are the direct sum of exactly those $J$-summands
for which both tests leave the value unrestricted.
\end{corollary}
\begin{proof}
By Lemma~\ref{lem:wall-blocks} each relevant group is $0$ or
$\Z$, and the relation at a wall is determined by two maps, each
zero or an isomorphism. When both are isomorphisms the two
values are identified. Otherwise there is no equality relating
the two values: either both maps are zero or the value on the
isomorphism side is forced to be zero. Thus following the
isomorphisms until the first break gives exactly the stated test.
There must be a break in each direction. Indeed, if $I$ is
nonempty, choose the wall of any weight indexed by $I$. On that
wall the parameter belongs to $\cone(\lambda_I)$, so the
$J$-summand vanishes by Lemma~\ref{lem:wall-blocks}. If $I$ is
empty, the summand vanishes everywhere: the Siegel condition
implies that for every $\ell$ some $\ell(\lambda_j)<0$, so the
union of the intervals $A_j$ is the entire affine line and is
connected. Hence for a nonzero initial summand the isomorphism
chain cannot extend around the whole loop. The initial and final
values, considered as separate variables in the composition, are
therefore independent, subject only to their respective tests;
all intermediate components not constrained by these values can
be set to zero. Corollary~\ref{cor:hom-wall} gives the direct sum
assertion. The same description holds with field coefficients.
\end{proof}

The full relation is thus computable from the labelled circular
configuration, including multiplicities, without making choices of
identifications of the regular fibres. It need not be the graph of
a partially defined isomorphism. For example, for $n=3$ the
regular fibre in the sector of two weights $i,j$ has the
homotopy type of $T^2$, with degree-one classes indexed by
$\{i\},\{j\}$ and its degree-two class by $\{i,j\}$. At a
wall the singular fibre has the homotopy type of $S^1$, with
its degree-one class indexed by the weight on that wall. Across
it, the class of that weight is preserved, while the other
classes specialize to zero. Following the three walls shows that
the entire positive-degree homological relation is the product
of the homology group with itself. This contrasts with the
identity return map on the common open complex part.

The relation can also be asymmetric. For Example~\ref{ex:n4},
start in the sector $(40^\circ,150^\circ)$ and traverse the rays
in order of increasing argument. Its three degree-three summands
are indexed by $J=\{1,2\},\{2,3\},\{3,4\}$. The rule of
Corollary~\ref{cor:cyclic-relation} gives, respectively,
\[
 \Z\times\{0\},\qquad \Z\times\Z,\qquad \{0\}\times\Z.
\]
For example, the $\{1,2\}$ summand specializes to zero at
$150^\circ$, whereas at $40^\circ$ it maps isomorphically to
the wall summand and the adjacent sector has no such summand.
Thus among the degree-three summands only the middle one has
nonzero classes related to themselves. Both degree-four summands, indexed
by $\{1,2,3\}$ and $\{2,3,4\}$, give $\Z\times\Z$.

\section{Non-linear perturbations: stability and wall unfolding}\label{sec:nonlinear}

\subsection*{Stability on subsectors}

Let $Y$ be a holomorphic vector field near $0\in\C^n$ with linear part $X$, that is,
\[
Y(z)=X(z)+O(|z|^2),\qquad X(z)=\sum_j\lambda_jz_j\partial_{z_j},
\]
with $\lambda$ as in Section~\ref{sec:setting}, and let $\Phi_Y(z)=\langle Y(z),z\rangle$ be its tangency map for the standard Hermitian metric, so that $\Phi_Y=\Phi+O(|z|^3)$. No condition is imposed on the non-linear terms: they may be resonant, and $Y$ need not be linearizable. By a closed subcone of a sector $C$ we mean a set $\{t\neq0:\arg t\in I\}$, where $I$ is a compact subinterval of the open arc of directions of $C$.

\begin{proposition}\label{prop:nonlinear}
Let $C'$ be a closed subcone of a sector $C$. There is $\varepsilon_0>0$ such that for every $0<\varepsilon\le\varepsilon_0$ there is $\delta>0$ with the following properties, for every $t\in C'$ with $|t|<\delta$:
\begin{enumerate}
\item $t$ is a regular value of $\Phi_Y$ on $\overline B_\varepsilon$, and $\Phi_Y^{-1}(t)$ is transverse to $S_\varepsilon$;
\item $F_t(Y)=\Phi_Y^{-1}(t)\cap\overline B_\varepsilon$ is diffeomorphic to $F_t=F_t(X)$, with boundary diffeomorphic to $K$;
\item $\Phi_Y^{-1}(t)\cap B_\varepsilon$ is transverse to the foliation $\cF_Y$, and therefore carries the Haefliger complex structure of $\cF_Y$.
\end{enumerate}
\end{proposition}

\begin{proof}
For $0<s\le1$ put $Y_s(z)=s^{-1}Y(sz)$, and $Y_0=X$. Then $Y_s(z)=X(z)+sQ_s(z)$, where $Q_s$ and its derivatives satisfy $|Q_s(z)|\le c|z|^2$ and $|DQ_s(z)|\le c|z|$ on a fixed ball, uniformly in $s\in[0,1]$. Hence $\Phi_s=\Phi_{Y_s}$ satisfies $\Phi_s(z)=s^{-2}\Phi_Y(sz)$ and $\Phi_s=\Phi+O(s|z|^3)$, with the corresponding bound on the first derivatives. We prove the three properties for the whole family $\Phi_s$, $s\in[0,1]$, with constants independent of $s$.

First, there is $\varepsilon_0$ such that, for $0<\varepsilon\le\varepsilon_0$ and every $s$, there are no critical points of $\Phi_s$ in $\overline B_\varepsilon\setminus\{0\}$ with value in $C'\cup\{0\}$. Otherwise there are $s_k\in[0,1]$ and critical points $z_k\to0$, $z_k\neq0$, with $\Phi_{s_k}(z_k)\in C'\cup\{0\}$. Write $z_k=r_kw_k$ with $r_k=|z_k|$ and $|w_k|=1$, and pass to a subsequence with $w_k\to w$. The rescaled functions $r_k^{-2}\Phi_{s_k}(r_kw)$ are critical at $w_k$ and converge in $C^1$ to $\Phi$ on a neighbourhood of the unit sphere, by homogeneity of $\Phi$ and the bounds above. Hence $w$ is a critical point of $\Phi$, so $\Phi(w)\in\Delta$. On the other hand $\Phi(w)$ is a limit of $r_k^{-2}\Phi_{s_k}(z_k)$, which lies in the closed cone $C'\cup\{0\}$, and this cone meets $\Delta$ only at $0$. Thus $w\neq0$ is a critical point of $\Phi$ with $\Phi(w)=0$, which contradicts weak hyperbolicity. In particular $\Phi_s^{-1}(0)\setminus\{0\}$ is smooth near $0$.

The same rescaling shows that $\Phi_s^{-1}(0)\setminus\{0\}$ is transverse to the spheres $S_\varepsilon$, $\varepsilon\le\varepsilon_0$, after shrinking $\varepsilon_0$: a sequence of points of non-transversality would converge, after rescaling, to a point of $V_0\cap S^{2n-1}$ at which $\Phi|_{S^{2n-1}}$ is not a submersion, which is excluded by the transversality property of Section~\ref{sec:setting}. Fix $\varepsilon\le\varepsilon_0$. By compactness of $[0,1]\times S_\varepsilon$, there is $\delta>0$ such that, for every $s$ and $|t|<\delta$, $\Phi_s|_{S_\varepsilon}$ is a submersion along $\Phi_s^{-1}(t)\cap S_\varepsilon$. This proves (1) for the whole family.

The map $(s,z)\mapsto(s,\Phi_s(z))$ from $\{(s,z):s\in[0,1],\ z\in\overline B_\varepsilon,\ \Phi_s(z)\in C'\cap D_\delta\}$ to $[0,1]\times(C'\cap D_\delta)$ is proper, and by (1) it is a submersion whose restriction to the boundary $[0,1]\times S_\varepsilon$ is also a submersion. Ehresmann's theorem for manifolds with boundary shows that all its fibres are diffeomorphic. The fibre over $(0,t)$ is $F_t$ and the fibre over $(1,t)$ is $F_t(Y)$. This proves (2); the boundary is identified with $K$ as in Section~\ref{sec:setting}.

For (3), put $B_s=\langle DY_s(z)Y_s(z),z\rangle$ and $G_s=\|Y_s(z)\|^2$. Since $Y_s$ is holomorphic, differentiating $\langle Y_s(z),z\rangle$ gives
\[
 d\Phi_s(z)(\xi Y_s(z))=\langle DY_s(z)\,\xi Y_s(z),z\rangle+\langle Y_s(z),\xi Y_s(z)\rangle=B_s(z)\xi+G_s(z)\bar\xi .
\]
This real linear map of $\xi\in\C$ has determinant $|B_s|^2-G_s^2$. Thus $\Phi_s^{-1}(t)$ fails to be transverse to $\cF_{Y_s}$ at a point $z$ with $Y_s(z)\neq0$ exactly when $|B_s(z)|=G_s(z)$. Since $\lambda_j\neq0$, the origin is the only zero of $Y_s$ near $0$. Suppose there are points $z_k\to0$, $z_k\ne0$, with $\Phi_{s_k}(z_k)\in C'$ and $|B_{s_k}(z_k)|=G_{s_k}(z_k)$. With $z_k=r_kw_k$ as before, $r_k^{-2}B_{s_k}(z_k)$ and $r_k^{-2}G_{s_k}(z_k)$ converge to $B(w)=\sum_j\lambda_j^2|w_j|^2$ and $G(w)=\sum_j|\lambda_j|^2|w_j|^2$. Hence $|B(w)|=G(w)$, so the active weights of $w$ lie on a line through the origin, and $w$ is a critical point of $\Phi$. As above, $\Phi(w)$ lies in $(C'\cup\{0\})\cap\Delta=\{0\}$, which contradicts weak hyperbolicity. Thus, after shrinking $\varepsilon_0$, the fibres over $C'$ are transverse to the foliation in $B_\varepsilon$, and the Haefliger construction applies.
\end{proof}

\subsection*{Persistence of the compact complex spine}

The maximality of the supports in the staircase description has a dynamical
consequence which removes any need for non-resonance assumptions.

\begin{lemma}\label{lem:stable-support}
For every maximal bounded admissible support $I$, there is
$\eta\in\C^*$ such that
\[
 \operatorname{Re}(\eta\lambda_j)>0\quad(j\in I),
 \qquad
 \operatorname{Re}(\eta\lambda_j)<0\quad(j\notin I).
\]
\end{lemma}
\begin{proof}
Separate $\lambda_I$ from $0$ by an open half-plane $H$.
Any additional weight in $H$ could be added to $I$,
preserving boundedness and admissibility, contrary to
maximality. The weights on the boundary line of $H$ lie on
a single ray, by weak hyperbolicity; rotating $H$ slightly
moves this ray to the outside while keeping $\lambda_I$
inside. A weight on that ray which entered the rotated
half-plane would again contradict maximality.
\end{proof}

\begin{theorem}[Persistence of the complex spine]\label{thm:persistence}
Let $I_1,\ldots,I_k$ be the maximal bounded supports in a
sector $C$, and let $C'$ be a closed subcone of $C$.
For every holomorphic field $Y=X+O(|z|^2)$ there exist
smooth $Y$-invariant complex analytic germs $W_i$ at $0$,
tangent to $\C^{I_i}$, with the following properties.

For $\varepsilon$ and $t\in C'$ sufficiently small,
\[
 Z_i(Y,t)=W_i\cap F_t(Y)
\]
are compact complex submanifolds of the interior of $F_t(Y)$
with its transverse complex structure. Their intersections
are smooth and have the same incidence and individual
diffeomorphism types as the intersections of the linear
cycles $Z_{I_i}$. Moreover there is a homeomorphism of pairs
\[
 \left(F_t(X),\,\bigcup_i Z_{I_i}\right)
 \ \cong\
 \left(F_t(Y),\,\bigcup_i Z_i(Y,t)\right)
\]
taking each indicated cycle to its corresponding cycle.
Consequently $\bigcup_i Z_i(Y,t)$ is a strong deformation
retract of $F_t(Y)$. No non-resonance or linearizability
hypothesis is required.
\end{theorem}

\begin{proof}
By Lemma~\ref{lem:stable-support}, choose $\eta_i$ for
$I_i$ and let $W_i$ be the local stable manifold of the
real-time holomorphic flow of $-\eta_iY$. The equilibrium
is hyperbolic for this rotated field. The holomorphic stable
manifold theorem (see \cite[Chapter~I, Section~6]{IY}, applied to a
local time map) gives an embedded complex analytic manifold
tangent to $\C^{I_i}$. It is invariant under the complex
foliation of $Y$, since the flows of $Y$ and $-\eta_iY$ commute.
It does not depend on the choice of $\eta_i$: for another
admissible $\eta'$, the field $-\eta'Y$ restricted to $W_i$
has all its eigenvalues with negative real part, so $W_i$ is
contained in the local stable manifold of $-\eta'Y$, and the
two coincide since they have the same dimension.

We first examine all intersections of these germs. Suppose
an intersection $W$ is a smooth invariant germ tangent to
$\C^J$. The restriction of $-\eta_iY$ to $W$ is hyperbolic,
and its local stable manifold in $W$ is tangent to
$\C^{J\cap I_i}$. By the characterization of the stable
manifold as the germ of points whose forward trajectories stay
near $0$ and converge to it, this is precisely $W\cap W_i$:
a small stable trajectory starting in $W$ stays in $W$ by
invariance. Induction proves that all intersections are
smooth, with tangent space at $0$ the corresponding
coordinate intersection. If two collections have the same
coordinate intersection, their germs agree, since their
common intersection is smooth of the same dimension.
Thus the intersection poset is exactly the coordinate one;
all assertions here concern sufficiently small representatives.

Use the rescaling family $Y_s=s^{-1}Y(sz)$, $Y_0=X$,
as in Proposition~\ref{prop:nonlinear}.
For $s>0$ the invariant germs are obtained by the same
rescaling $W_i(s)=s^{-1}W_i$, and extend smoothly to
$W_i(0)=\C^{I_i}$: in graph coordinates $w\mapsto w+g_i(w)$
with $g_i=O(|w|^2)$, the graph is
$w\mapsto w+s^{-1}g_i(sw)$. The same holds for every
intersection, giving a finite family of smooth
submanifolds in the product of the parameter interval and
a sufficiently small ball.

For any nonempty coordinate intersection $J\subset I_i$,
its weights lie in an open half-plane. On the associated
graph, uniformly in $s$, the rotated real part of
$\Phi_{Y_s}$ is bounded below by $c\|z\|^2$ for some $c>0$,
by the corresponding strict inequality for the diagonal
quadratic part and the $O(\|z\|^3)$ remainder. Thus the
traces over $t$ are compact and contained strictly inside
the Milnor ball for $|t|$ small enough. They are regular:
on these graphs, in the graph coordinates, the tangency
map has quadratic part $\sum_{j\in J}\lambda_j|z_j|^2$.
If a sequence of critical points approaching $0$ mapped
into $C'$, the rescaling argument of
Proposition~\ref{prop:nonlinear} would produce a nonzero
critical point of this restricted quadratic map with
value in $\overline{C'}$; its critical values are on
the original weight rays and never zero away from $0$,
a contradiction. A zero-dimensional coordinate
intersection contributes no points for $t\ne0$.
The same regularity assertion holds for all $s$.
The family of traces of each intersection is therefore
a proper submersion to the $s$-interval. By Ehresmann,
it is empty throughout if the corresponding linear
intersection is empty, and otherwise has diffeomorphic
fibres throughout.

By Proposition~\ref{prop:nonlinear} the ambient fibres
are transverse to $\mathcal F_{Y_s}$. In local holomorphic
leaf-space charts, a saturated complex submanifold $W_i(s)$
projects to a complex submanifold: its trace is consequently
complex for the transverse structure. The preceding argument
also applies to the traces of the invariant intersections.

Finally, consider the compact family of Milnor fibres over
$s\in[0,1]$, with the subfamilies of traces just constructed.
Stratify it by the boundary and the successive differences
of all nonempty intersection subfamilies, removing
duplicates. Each intersection is a smooth submanifold,
and the strata are open subsets thereof. Each strict
inclusion of interior intersection subfamilies has real
codimension at least two: their fibre dimensions are
$2|J|-2$, with $J$ the corresponding coordinate support.
The fibres of the intersections are connected (at $s=0$
they are products of spheres, and we have proved
diffeomorphic persistence); deleting finitely many
positive-codimension complex submanifolds of real
codimension at least two preserves connectedness.
The ambient interior is also connected. Hence the strata
in the interior have their expected closures, namely the
intersection subfamilies. Whitney's conditions follow
because each such closure is smooth, and every lower
stratum in its closure is a smooth submanifold of it.
The boundary is disjoint from the traces and has an
ordinary smooth collar. All strata project submersively
to the interval, by the regularity and properness
arguments above. Applying Thom's first isotopy lemma \cite{GM}
(or first extending the family slightly past the endpoints
and doubling along its boundary) gives a stratified
trivialization over the interval. This yields the
homeomorphism of pairs. Transporting the strong deformation
retraction in Theorem~\ref{thm:retraction} proves the last
assertion.
\end{proof}

The invariant manifolds here arise from spectral separation,
not from a simultaneous holomorphic linearization of the field.
The complex structures of their traces may change under
perturbation; no biholomorphic equivalence with the linear
Loeb--Nicolau cycles is asserted.

\subsection*{The discriminant and the unfolding of a wall}

Away from the limiting discriminant the stability is in fact
uniform on a shrinking region, rather than merely on closed
subcones.

\begin{proposition}\label{prop:horn}
There is a constant $M>0$ such that every critical value $t$
of $\Phi_Y$ sufficiently near $0$ arising from a point near
$0$, and every value at which the tangency fibre fails to be
transverse to the foliation near $0$, satisfies
\[
 \operatorname{dist}(t,\Delta)\leq M |t|^{3/2}.
\]
The constant can be chosen uniformly for the rescaling
family $Y_s$. The conclusions of
Proposition~\ref{prop:nonlinear} hold, for $|t|$ small,
throughout the region $\operatorname{dist}(t,\Delta)>
M|t|^{3/2}$, in the corresponding sector.
\end{proposition}

\begin{proof}
Use the notation $B_s,G_s$ of the proof of
Proposition~\ref{prop:nonlinear}. At a critical point of the
map, or a point of leafwise non-transversality other than
the origin, $|B_s|=G_s$. Writing $r=\|z\|$, the uniform
expansions of $B_s,G_s$ give $G-|B|=O(r^3)$, where
$B=\sum\lambda_j^2|z_j|^2$ and
$G=\sum|\lambda_j|^2|z_j|^2$. Hence
\[
 G^2-|B|^2
   =2\sum_{j<l}|\lambda_j|^2|\lambda_l|^2
       |z_j|^2|z_l|^2
       (1-\cos(2\arg(\lambda_j/\lambda_l)))=O(r^5).
\]
Choose $j$ with $|z_j|^2\geq r^2/n$. By weak hyperbolicity
all weights not on its positive ray have strictly positive
cosine-defect factors in this formula. Thus $|z_l|^2=O(r^3)$
for each such $l$. The contribution of the weights on the
ray of $\lambda_j$ is a positive multiple of its unit
direction of size comparable to $r^2$. All the other
contributions, including the non-linear remainder, are
$O(r^3)$. Therefore $|\Phi_{Y_s}(z)|\geq c r^2$ and
$\operatorname{dist}(\Phi_{Y_s}(z),\Delta)=O(r^3)$.
This proves the estimate. Uniform boundary transversality
for $|t|$ small was already proved in
Proposition~\ref{prop:nonlinear}; using the same relative
Ehresmann argument outside the indicated region gives the
last assertion.
\end{proof}

We now describe what happens inside this region near an
individual ray. Fix a ray and rotate it to the positive
real axis, using the partition $J_0,J_+,J_-$ and the
integers $r,p,q$ of Section~\ref{sec:wall}.
Write $\lambda_j=u_j+iv_j$ for the rotated weights,
and use the same rotation for $\Phi_Y$.
For $a>0$ small put
\[
 L=\left\{w\in\C^{J_0}:\sum_{j\in J_0}u_j|w_j|^2=1\right\}
   \cong S^{2r-1}.
\]

\begin{theorem}[Reduction to the wall sphere]\label{thm:wall-unfolding}
For $a=\rho^2>0$ sufficiently small, near the part of the
critical locus of $\Phi_Y$ over the line $a+i\R$ with
direction close to the chosen ray, there are smooth
coordinates on $\{\operatorname{Re}\Phi_Y=a\}$ of the form
$(w,x,y)$, $w\in L$, $x\in\C^p$, $y\in\C^q$, in which
\[
 \frac{\operatorname{Im}\Phi_Y}{a}
       =g_\rho(w)+\|x\|^2-\|y\|^2,
\]
where $g_\rho:L\to\R$ is a smooth family,
$g_0=0$ and $\|g_\rho\|_{C^m}=O(\rho)$ for every fixed $m$.
All critical points over this part of the line are given
by $x=y=0$, $w\in\operatorname{Crit}(g_\rho)$, and the
critical values are $a+ia\,g_\rho(w)$. If $g_\rho$ is Morse,
each critical point of the restricted imaginary part has
Morse index $2q+\operatorname{ind}_w(g_\rho)$.
\end{theorem}

\begin{proof}
Rescale $z=\rho\zeta$ and set
$\Psi_\rho(\zeta)=\rho^{-2}\Phi_Y(\rho\zeta)$,
with the chosen target rotation understood. This extends
smoothly to $\rho=0$, with $\Psi_0$ the rotated quadratic map.
On $\{\operatorname{Re}\Psi_0=1\}$ the critical manifold of the
imaginary part over the wall is $L$, with trivial normal
bundles and normal form $\|x\|^2-\|y\|^2$, by the explicit
coordinates in the proof of Theorem~\ref{thm:wall-surgery}.
The same coordinates with a variable radial scale in the
$J_0$-block identify a fixed neighbourhood of the zero
section in $L\times\C^p\times\C^q$ with a neighbourhood
in $\{\operatorname{Re}\Psi_\rho=1\}$, by the implicit
function theorem. The imaginary part in these coordinates
is a smooth perturbation of the quadratic normal form,
uniformly over the compact $L$.

By the implicit function theorem there is a unique small
critical point in the normal variables for each $(\rho,w)$.
Translate it to the zero section and apply the Morse lemma
with parameters in the normal variables. The positive
and negative bundles are trivial, since they are small
perturbations of the fixed trivial bundles of the linear
model. This gives the asserted form on a neighbourhood of
the whole zero section. The value there is $g_\rho(w)$,
so $g_0=0$ and the stated bounds follow from smooth
dependence on $\rho$.

It remains to verify that no critical points over this
part of the line are missed. Take a fixed narrow cone
about the chosen ray containing no other ray of $\Delta$.
By Proposition~\ref{prop:horn} and its proof, a sequence
of critical points with values on these lines and
$a\to0^+$ has norms comparable to $\sqrt a$; their rescaled
points are bounded and bounded away from zero. Every limit
of the rescaled points is a critical point of the quadratic
map over the line $\operatorname{Re}t=1$ in that cone,
hence belongs to $L$. Compactness then places all such
critical points in the above neighbourhood for $a$ small.
The critical point and index statements follow directly
from the normal form.
\end{proof}

\begin{example}[Splitting of a simple ray]\label{ex:split-ray}
If $r=1$, let $J_0=\{j\}$ and write $u_j>0$.
Let $c$ be the coefficient of $z_j^2\partial_{z_j}$ in the
quadratic part of $Y$, multiplied by the same unit complex
number used to rotate the target. On the wall circle
$w_j=u_j^{-1/2}e^{i\varphi}$ the first-order term is
\[
 g_\rho(w)=\rho\,u_j^{-3/2}\operatorname{Im}(c e^{i\varphi})
                      +O(\rho^2)
\]
in every fixed $C^m$ norm. To obtain it, restrict the cubic
term of $\Psi_\rho$ to $L$; the first-order change of the
radial constraint and the shift in the normal variables
give no contribution to the imaginary part at the critical
manifold of the linear model. If $c\ne0$, the first-order
function on the circle has two non-degenerate critical
points, so for all small $\rho>0$ the function $g_\rho$
has exactly two critical points, a minimum and a maximum.
The single linear discriminant ray splits locally into
two arcs
\[
 a\longmapsto a+i\left(\pm |c|u_j^{-3/2}a^{3/2}
                           +O(a^2)\right).
\]
At fixed $a$, the Morse--Bott surgery of
Theorem~\ref{thm:wall-surgery} has split into two ordinary
Morse surgeries with indices $2q$ and $2q+1$ in the
real-part level. There are no boundary critical points,
by uniform sphere transversality, so these surgeries
take place in the interior of the Milnor ball.
\end{example}

The hypothesis that the linear part be diagonal in an orthonormal basis is essential. For a linear field $Az$ with $A$ diagonalizable but not normal, the tangency map $\langle Az,z\rangle$ depends on the numerical range of $A$, and leafwise saddles, hence points of non-transversality, may already occur; see \cite{Book}.

\section{Questions}

\begin{question}
By Proposition~\ref{prop:stable-range}, for $n\geq2m$ the Betti
numbers determine the diffeomorphism type of the compact fibres, and
Example~\ref{ex:two-staircases} shows that this fails in general.
Can one characterize, directly in terms of the staircase data, when
two different staircases give the same diffeomorphism type for
$n<2m$? The half-intersection description
and \cite[Theorem~7.11]{LdMbook} provide a route to this
finer question in the cases covered by that classification.
\end{question}

\begin{question}\label{q:compact}
Do the transverse complex structures of the non-linear fibres
admit compactifications with a distinguished hypersurface,
in a sense extending Theorem~\ref{thm:closure}? If so,
can their compactifications lie outside the LVM class? Theorem~\ref{thm:persistence} supplies a compact
analytic spine in each closed subsector even without
linearizability, but does not imply the existence of a
complex compactification at the other end. As explained in
Remark~\ref{rem:augmented}, the augmented field still exists; what
is missing is a substitute for the action of $\C^*$ by dilations.
\end{question}

\begin{question}
Compute the Dolbeault cohomology of $(V_t,J_X)$ and of $N_C$,
using \cite{LN,PU} and the common open line bundle. Describe the
compact analytic subsets contained in $\Sigma_C$ which are not
torus-invariant, complementing Corollary~\ref{cor:invariant-cycles}
and Proposition~\ref{prop:rational-planes}.
\end{question}

\begin{question}
Does the pair $(F_t,\Sigma_C)$ admit a mapping-cylinder description
in every sector? Remark~\ref{rem:Le} shows that the radial paths
of the canonical dynamical collapse do not in general give such
a description.
\end{question}

\section*{Acknowledgements}

It is a pleasure to express my deep gratitude to Santiago L\'opez de
Medrano and Alberto Verjovsky: friends, colleagues, teachers and
examples, from whom I have learnt so much of the mathematics in this
work.

This research was partially supported by UNAM-PAPIIT, grant IN101424.

\section*{Declaration on the use of AI}
AI tools were used to assist with the writing of this paper, with
computer checks of examples, and with the development of some of the
arguments. The author takes full responsibility for the mathematical
content and the final text.


\begin{thebibliography}{99}

\bibitem{AB} A.~A.~Ayzenberg and V.~M.~Buchstaber, \emph{Nerve complexes and moment-angle spaces of convex polytopes}, Proc. Steklov Inst. Math. \textbf{275} (2011), 15--46; arXiv:1010.1922.

\bibitem{Bosio} F.~Bosio, \emph{Vari\'et\'es complexes compactes: une g\'en\'eralisation de la construction de Meersseman et L\'opez de Medrano--Verjovsky}, Ann. Inst. Fourier (Grenoble) \textbf{51} (2001), 1259--1297.

\bibitem{BM} F.~Bosio and L.~Meersseman, \emph{Real quadrics in $\C^n$, complex manifolds and convex polytopes}, Acta Math. \textbf{197} (2006), 53--127.

\bibitem{BP} V.~M.~Buchstaber and T.~E.~Panov, \emph{Toric Topology}, Mathematical Surveys and Monographs \textbf{204}, Amer. Math. Soc., 2015.

\bibitem{BParr} V.~M.~Buchstaber and T.~E.~Panov, \emph{Torus actions, equivariant moment-angle complexes, and coordinate subspace arrangements}, J. Math. Sci. (N. Y.) \textbf{113} (2003), 558--568.

\bibitem{CKP} C.~Camacho, N.~H.~Kuiper and J.~Palis, \emph{The topology of holomorphic flows with singularity}, Publ. Math. IH\'ES \textbf{48} (1978), 5--38.

\bibitem{CMMS} J.~L.~Cisneros-Molina, A.~Menegon, J.~Seade and J.~Snoussi, \emph{Fibration theorems à la Milnor for analytic maps with non-isolated singularities}, São Paulo J. Math. Sci. \textbf{18} (2024), 1--22.

\bibitem{ChurchLamotke} P.~T.~Church and K.~Lamotke, \emph{Non-trivial polynomial isolated singularities}, Indag. Math. \textbf{37} (1975), 149--154.

\bibitem{AmelotteBriggs} S.~Amelotte and B.~Briggs, \emph{Homotopy types of moment-angle complexes associated to almost linear resolutions}, arXiv:2506.15457.

\bibitem{BebenGrbic} P.~Beben and J.~Grbi\'c, \emph{LS-category of moment-angle manifolds and higher order Massey products}, Forum Math. (2021), doi:10.1515/forum-2021-0015; arXiv:1601.06297.

\bibitem{EagonReiner} J.~A.~Eagon and V.~Reiner, \emph{Resolutions of Stanley--Reisner rings and Alexander duality}, J. Pure Appl. Algebra \textbf{130} (1998), 265--275.

\bibitem{GrbicTheriault} J.~Grbi\'c and S.~Theriault, \emph{The homotopy type of the polyhedral product for shifted complexes}, Adv. Math. \textbf{245} (2013), 690--715.

\bibitem{IriyeKishimoto} K.~Iriye and D.~Kishimoto, \emph{Fat-wedge filtration and decomposition of polyhedral products}, Kyoto J. Math. \textbf{59} (2019), 1--51; arXiv:1412.4866.

\bibitem{CorsoNagel} A.~Corso and U.~Nagel, \emph{Monomial and toric ideals associated to Ferrers graphs}, Trans. Amer. Math. Soc. \textbf{361} (2009), 1371--1395.

\bibitem{GuilleminSternberg} V.~Guillemin and S.~Sternberg, \emph{Birational equivalence in the symplectic category}, Invent. Math. \textbf{97} (1989), 485--522.

\bibitem{GM} M.~Goresky and R.~MacPherson, \emph{Stratified Morse Theory}, Springer, Berlin, 1988.

\bibitem{Haefliger}  A.~Haefliger,
\emph{Structures feuillet\'ees et cohomologie \`a valeur dans un faisceau de groupo\"ides},
Comment. Math. Helv. \textbf{32} (1958), 248--329.

\bibitem{Ishida} H.~Ishida, \emph{Complex manifolds with maximal torus actions}, J. reine angew. Math. (2019); arXiv:1302.0633.

\bibitem{IY} Y.~Ilyashenko and S.~Yakovenko, \emph{Lectures on Analytic Differential Equations}, Graduate Studies in Mathematics \textbf{86}, Amer. Math. Soc., 2008.

\bibitem{Le} D.~T.~L\^e, \emph{Poly\`edres \'evanescents et effondrements}, in \emph{A F\^ete of Topology}, Academic Press, Boston, MA, 1988, 293--329.

\bibitem{Le-Menegon} D.~T.~L\^e and A.~Menegon, \emph{Vanishing polyhedron and collapsing map}, Math. Z. \textbf{286} (2017), 1003--1040.

\bibitem{LN} J.-J.~Loeb and M.~Nicolau, \emph{Holomorphic flows and complex structures on products of odd-dimensional spheres}, Math. Ann. \textbf{306} (1996), 781--818.

\bibitem{LdM2014} S.~L\'opez de Medrano, \emph{Singularities of homogeneous quadratic mappings}, Rev. R. Acad. Cienc. Exactas F\'is. Nat. Ser. A Mat. RACSAM \textbf{108} (2014), 95--112.

\bibitem{LdM2017} S.~L\'opez de Medrano, \emph{Singular intersections of quadrics I}, in \emph{Singularities in Geometry, Topology, Foliations and Dynamics}, J.-L.~Cisneros-Molina, D.~T.~L\^e, M.~Oka and J.~Snoussi, eds., Trends in Mathematics, Birkh\"auser, Cham, 2017, 155--170.

\bibitem{LdMbook} S.~L\'opez de Medrano, \emph{Topology and Geometry of Intersections of Ellipsoids in $\R^n$}, Grundlehren Math. Wiss. \textbf{361}, Springer, Cham, 2023.

\bibitem{LdMV} S.~L\'opez de Medrano and A.~Verjovsky, \emph{A new family of complex, compact, non-symplectic manifolds}, Bol. Soc. Brasil. Mat. \textbf{28} (1997), 253--269.

\bibitem{Looijenga} E.~Looijenga, \emph{A note on polynomial isolated singularities}, Indag. Math. \textbf{33} (1971), 418--421.

\bibitem{Meersseman} L.~Meersseman, \emph{A new geometric construction of compact complex manifolds in any dimension}, Math. Ann. \textbf{317} (2000), 79--115.

\bibitem{Milnor} J.~Milnor, \emph{Singular Points of Complex Hypersurfaces}, Ann. of Math. Stud. \textbf{61}, Princeton Univ. Press, 1968.

\bibitem{MilnorHcob} J.~Milnor, \emph{Lectures on the $h$-Cobordism Theorem}, Princeton Univ. Press, 1965.

\bibitem{Neumann} W.~D.~Neumann, \emph{A calculus for plumbing applied to the topology of complex surface singularities and degenerating complex curves}, Trans. Amer. Math. Soc. \textbf{268} (1981), 299--344.

\bibitem{OkaPolar} M.~Oka, \emph{Topology of polar weighted homogeneous hypersurfaces}, Kodai Math. J. \textbf{31} (2008), 163--182.

\bibitem{OkaND} M.~Oka, \emph{Non-degenerate mixed functions}, Kodai Math. J. \textbf{33} (2010), 1--62.

\bibitem{OkaThom} M.~Oka, \emph{On Milnor fibrations of mixed functions, $a_f$-condition and boundary stability}, Kodai Math. J. \textbf{38} (2015), 581--603.

\bibitem{Pichon} A.~Pichon, \emph{Real analytic germs $f\bar g$ and open-book decompositions of the 3-sphere}, Internat. J. Math. \textbf{16} (2005), 1--12.

\bibitem{PS2008} A.~Pichon and J.~Seade, \emph{Fibred multilinks and singularities $f\bar g$}, Math. Ann. \textbf{342} (2008), 487--514.

\bibitem{PS2011} A.~Pichon and J.~Seade, \emph{Milnor fibrations and the Thom property for maps $f\bar g$}, J. Singul. \textbf{3} (2011), 144--150.

\bibitem{PSerratum} A.~Pichon and J.~Seade, \emph{Erratum to Milnor fibrations and the Thom property for maps $f\bar g$}, J. Singul. \textbf{7} (2013), 21--22.

\bibitem{PU} T.~Panov and Yu.~Ustinovsky, \emph{Complex-analytic structures on moment-angle manifolds}, Mosc. Math. J. \textbf{12} (2012), 149--172.

\bibitem{Rock} R.~T.~Rockafellar, \emph{Convex Analysis}, Princeton University Press, 1970.

\bibitem{RSV} M.~A.~S.~Ruas, J.~Seade and A.~Verjovsky, \emph{On real singularities with a Milnor fibration}, in \emph{Trends in Singularities}, Trends Math., Birkh\"auser, 2002, 191--213.

\bibitem{Seade96} J.~Seade, \emph{Fibred links and a construction of real singularities via complex geometry}, Bol. Soc. Brasil. Mat. (N.S.) \textbf{27} (1996), 199--215.

\bibitem{Seade97} J.~Seade, \emph{Open book decompositions associated to holomorphic vector fields}, Bol. Soc. Mat. Mexicana (3) \textbf{3} (1997), 323--335.

\bibitem{SeadeBook} J.~Seade, \emph{On the Topology of Isolated Singularities in Analytic Spaces}, Progress in Mathematics \textbf{241}, Birkh\"auser, Basel, 2006.

\bibitem{Book} J.~Seade, \emph{Tangency Geometry of Holomorphic Foliations}, book manuscript, 2026.

\bibitem{Sullivan} D.~Sullivan, \emph{On the intersection ring of compact three manifolds}, Topology \textbf{14} (1975), 275--277.

\bibitem{Thaddeus} M.~Thaddeus, \emph{Geometric invariant theory and flips}, J. Amer. Math. Soc. \textbf{9} (1996), 691--723.

\bibitem{Thom} R.~Thom, \emph{G\'en\'eralisation de la th\'eorie de Morse aux vari\'et\'es feuillet\'ees}, Ann. Inst. Fourier (Grenoble) \textbf{14} (1964), no.~1, 173--189.

\bibitem{Verjovsky} A.~Verjovsky, \emph{Intersection of quadrics in $\C^n$, moment-angle manifolds, complex manifolds and convex polytopes}, in \emph{Complex Non-K\"ahler 
Geometry}, Lecture Notes in Math. \textbf{2246}, Springer, Cham, 2019, 163--240.

\bibitem{Wall} C.~T.~C.~Wall, \emph{Finite determinacy of smooth map-germs}, Bull. London Math. Soc. \textbf{13} (1981), 481--539.

\end{thebibliography}
\end{document}